\documentclass[11pt,reqno]{amsart}

\usepackage[T1]{fontenc}
\usepackage[utf8]{inputenc}
\usepackage{lmodern}
\usepackage[expansion=false]{microtype}
\usepackage[margin=1.05in]{geometry}
\usepackage{amsmath,amssymb,amsthm,mathtools,mathrsfs}
\usepackage{enumitem}
\usepackage{booktabs}
\usepackage{array}
\usepackage{longtable}
\usepackage{hyperref}
\usepackage{aliascnt}
\usepackage[capitalise,nameinlink]{cleveref}
\usepackage{xcolor}
\usepackage{url}
\usepackage{embedfile}

\hypersetup{
  colorlinks=true,
  linkcolor=blue!50!black,
  citecolor=green!38!black,
  urlcolor=blue!55!black,
  pdftitle={Hilbert Modularity of Rank-2 Finite-Field Hypergeometric Functions with Odd Prime-Power Denominators},
  pdfauthor={Mohit Tripathi}
}

\numberwithin{equation}{section}
\numberwithin{table}{section}

\theoremstyle{plain}
\newtheorem{theorem}{Theorem}[section]
\newaliascnt{proposition}{theorem}
\newtheorem{proposition}[proposition]{Proposition}
\aliascntresetthe{proposition}
\crefname{proposition}{Proposition}{Propositions}
\Crefname{proposition}{Proposition}{Propositions}
\newaliascnt{lemma}{theorem}
\newtheorem{lemma}[lemma]{Lemma}
\aliascntresetthe{lemma}
\crefname{lemma}{Lemma}{Lemmas}
\Crefname{lemma}{Lemma}{Lemmas}
\newaliascnt{corollary}{theorem}
\newtheorem{corollary}[corollary]{Corollary}
\aliascntresetthe{corollary}
\crefname{corollary}{Corollary}{Corollaries}
\Crefname{corollary}{Corollary}{Corollaries}
\newaliascnt{claim}{theorem}

\aliascntresetthe{claim}
\crefname{claim}{Claim}{Claims}
\Crefname{claim}{Claim}{Claims}
\theoremstyle{definition}
\newaliascnt{definition}{theorem}
\newtheorem{definition}[definition]{Definition}
\aliascntresetthe{definition}
\crefname{definition}{Definition}{Definitions}
\Crefname{definition}{Definition}{Definitions}
\newaliascnt{notation}{theorem}

\aliascntresetthe{notation}
\crefname{notation}{Notation}{Notations}
\Crefname{notation}{Notation}{Notations}
\theoremstyle{remark}
\newaliascnt{remark}{theorem}
\newtheorem{remark}[remark]{Remark}
\aliascntresetthe{remark}
\crefname{remark}{Remark}{Remarks}
\Crefname{remark}{Remark}{Remarks}

\newcommand{\Q}{\mathbf Q}
\newcommand{\Z}{\mathbf Z}
\newcommand{\F}{\mathbf F}
\newcommand{\A}{\mathbf A}

\newcommand{\Gal}{\operatorname{Gal}}
\newcommand{\Frob}{\operatorname{Frob}}
\newcommand{\HT}{\operatorname{HT}}
\newcommand{\DO}{\mathrm{DO}}
\newcommand{\eps}{\varepsilon}

\newcommand{\ssr}{\mathrm{ss}}

\newcommand{\GL}{\mathrm{GL}}
\newcommand{\End}{\operatorname{End}}
\newcommand{\Jac}{\operatorname{Jac}}
\newcommand{\Tr}{\operatorname{Tr}}
\newcommand{\Nm}{\operatorname{Nm}}
\newcommand{\rank}{\operatorname{rank}}

\newcommand{\Hom}{\operatorname{Hom}}

\newcommand{\Spec}{\operatorname{Spec}}

\newcommand{\eff}{\mathrm{eff}}
\newcommand{\effK}{\mathrm{eff},K}
\newcommand{\coh}{\mathrm{coh}}
\newcommand{\geom}{\mathrm{geom}}
\newcommand{\art}{\mathrm{Art}}

\title[Hilbert modularity of finite-field hypergeometric functions]
{Hilbert Modularity of Rank-2 Finite-Field Hypergeometric
Functions with Odd Prime-Power Denominators}
\author{Mohit Tripathi}
\address{Department of Mathematics and Statistics, Texas Tech University, Lubbock, Texas 79409, USA}
\email{mohit.tripathi@ttu.edu}
\email{mohittripathi411@gmail.com}
\date{}

\allowdisplaybreaks[2]
\begin{document}

\begin{abstract}
Let $N=p^a$, where $p$ is an odd prime and $a\ge1$, and choose
$1\le m<N$ with $p\nmid m$. We express the
McCarthy-normalized finite-field hypergeometric values attached to
$HD_{N,m}=(\{m/N,1-m/N\};\{1,1\})$ in terms of the Hecke eigenvalues
of a parallel-weight-two cuspidal Hilbert form over $K_N=\Q(\zeta_N)^+$.
For each rational $\xi\ne0,1$ satisfying the depth conditions below,
a single form gives the values at all primes $\mathfrak P\nmid p$
of $\Q(\zeta_N)$ where $\xi$ and $1-\xi$ are units. If
$\mathfrak q$ is the prime below $\mathfrak P$ and $a_{\mathfrak q}$
is the Hecke eigenvalue at $\mathfrak q$, the value is
$a_{\mathfrak q}$ at a split prime and $a_{\mathfrak q}^2-2\Nm\mathfrak q$
at an inert prime.
The depth conditions are
$\max\{v_p(\xi),v_p(1-\xi)\}\ge2a+1$ for $p\ge5$ and
$\max\{v_3(\xi),v_3(1-\xi)\}\ge2a+2$ for $p=3$, $a\ge2$.
We determine the residual semisimplification for all rational
$\xi\ne0,1$. Potentially totally toric reduction of the Jacobian
of a Dickson-polynomial quotient gives the ordinary filtration
used in the Skinner--Wiles theorem.
\end{abstract}

\maketitle

\section{Introduction}\label{sec:introduction}

Fix a rational number $\xi\ne0,1$. We ask when the values of a
finite-field hypergeometric function at $\xi$, as the prime varies,
are determined by the Hecke eigenvalues of a single Hilbert modular
form. We consider the rank-two datum
\begin{equation}\label{eq:intro-datum}
 HD_{N,m}=\left(\left\{\frac mN,1-\frac mN\right\};\{1,1\}\right),
 \qquad N=p^a,\quad a\ge1,\quad 1\le m<N,\quad p\nmid m,
\end{equation}
where $p$ is an odd prime. The desired form is over the maximal real
subfield $K_N=F_N^+$ of $F_N=\Q(\zeta_N)$.
For a prime $\mathfrak P\nmid p$ of $F_N$ at which
$\xi$ and $1-\xi$ are units, let $\mathcal F_{\mathfrak P}(HD_{N,m};\xi)$
denote the value of McCarthy's \({}_2F_1^\star\) over the residue field
at $\mathfrak P$, in the normalization of \eqref{eq:finitefield-def}
\cite[Definition~1.4]{McCarthyFF}.

For a rational member of the Legendre family, the analogous question
has a classical answer. Its Frobenius traces are given by quadratic
character sums \cite{Greene,OnoGaussian}, and at good primes they are the Fourier
coefficients of a weight-two newform \cite{BCDT}.
Katz realized finite-field hypergeometric sums as Frobenius traces of
$\ell$-adic sheaves \cite[Chapter~8]{KatzESDE}, the analogues of the
local systems of the classical hypergeometric equation
\cite[Chapter~2]{AndrewsAskeyRoy}, \cite{BeukersHeckman,KatzRigid}.
For the relation with hypergeometric motives see \cite{BCM,RobertsRV}.
Other hypergeometric data give explicit formulas for Hecke eigenvalues
of classical modular forms \cite{AGLT1,AGLT2,AGLT3,MaityBarman}
and of a Siegel eigenform \cite{McCarthyPapanikolas}.
Dawsey and McCarthy survey these modular identities
\cite{DawseyMcCarthy}. For related finite-field identities, see
\cite{McCarthyTripathi,TripathiMeher}.
The $p$-adic hypergeometric $G$-function also occurs in formulas
for elliptic Frobenius traces \cite{McCarthyTrace},
hyperelliptic point counts
\cite[Theorem~3.6]{BarmanSaikiaMcCarthy},
and a weight-four supercongruence \cite{FuselierMcCarthy}.
For the datum \eqref{eq:intro-datum}, Golfieri Madriaga, Pacetti, and
Rodriguez-Villegas construct a motive over $F_N$ and prove its descent
to $K_N$ \cite[Theorems~8.15 and~9.2]{GPRV}.

The local monodromies at $0$ and $1$ are unipotent, and the eigenvalues
at $\infty$ are $\zeta_N^{\pm m}$ \cite[Proposition~3.12]{GPRV}.
The semisimple parts thus have orders $1,1,N$. Since $N$ is odd,
Darmon's theorem on rigid local systems gives Hilbert modularity over
$K_N$ for every nonsingular rational fibre under his lifting conjecture
\cite[Conjecture~1.1 and Theorem~1.2]{DarmonFibres}.

At prime denominator, Darmon proved modularity of the plus Jacobian
for the Fermat specializations satisfying $r\mid ab$ in his notation
\cite[Theorem~2.9(1)]{DarmonRigid}. Azon obtained a valuation criterion
for modularity of a quadratic twist of this Jacobian
\cite[Definition~4.1 and Theorem~5.6]{AzonDarmon}. In Paper~I,
Goswami and the author proved the trace formula for $p\ge5$ when
$v_p(\xi)\ge3$ or $v_p(1-\xi)\ge3$
\cite{TripathiPrime}. When $a>1$, the Jacobian of the hyperelliptic
quotient used in \cite[Proposition~9.5]{GPRV} has a factor inherited
from level $p^{a-1}$. Its complement up to isogeny is the primitive
factor, of dimension $\varphi(p^a)/2$. Theorem~\ref{thm:intro-finitefield}
gives an unconditional modularity criterion for this factor in terms of
$v_p(\xi)$ and $v_p(1-\xi)$.

Write $\{\rho^{\eff}_{N,m,\xi,\lambda}\}_\lambda$ for the effective
rank-two system over $F_N$. By a $K_N$-descent we mean a semisimple
compatible system $\{\rho^{\effK}_{N,m,\xi,\lambda}\}_\lambda$ on
$G_{K_N}$ whose restriction to $G_{F_N}$ agrees with this system
after extension of coefficients.

\begin{theorem}\label{thm:intro-finitefield}
Let $p$ be an odd prime, $N=p^a$ with $a\ge1$, $1\le m<N$ with
$p\nmid m$, and $\xi\in\Q\setminus\{0,1\}$. Normalize $v_p$ by
$v_p(p)=1$.
Suppose that either of the following bounds holds.
\begin{align}
p\ge5,\qquad
  &\max\{v_p(\xi),v_p(1-\xi)\}\ge2a+1,\label{eq:intro-deep-cusp}\\
p=3,\quad a\ge2,\qquad
  &\max\{v_3(\xi),v_3(1-\xi)\}\ge2a+2.\label{eq:ternary-cusp}
\end{align}
For each $K_N$-descent of the effective compatible system there is
a parallel-weight-two cuspidal Hilbert automorphic
representation $\Pi=\Pi_{N,m,\xi}$ of $\GL_2(\A_{K_N})$ with the
following properties.
\begin{enumerate}[label=\textup{(\roman*)}]
\item \emph{Hecke traces.}
Let $\mathfrak P\nmid p$ be a prime of $F_N$ at which $\xi$ and
$1-\xi$ are units, let $\mathfrak q$ be the prime of $K_N$ below
$\mathfrak P$, and put $f=f(\mathfrak P/\mathfrak q)\in\{1,2\}$.
The representation $\Pi$ is unramified at $\mathfrak q$.
Write $a_{\mathfrak q}(\Pi)$ for its Hecke eigenvalue in the
cohomological normalization of \eqref{eq:automorphic-frob-normalization}.
Let $\alpha_{\mathfrak q},\beta_{\mathfrak q}$ be the roots of
$X^2-a_{\mathfrak q}(\Pi)X+\Nm\mathfrak q$. Under the chosen algebraic
coefficient-field embeddings,
\begin{equation}\label{eq:intro-trace}
\mathcal F_{\mathfrak P}(HD_{N,m};\xi)
=\alpha_{\mathfrak q}^{f}+\beta_{\mathfrak q}^{f}
=
\begin{cases}
a_{\mathfrak q}(\Pi), & f=1\ \text{(split)},\\
a_{\mathfrak q}(\Pi)^2-2\Nm\mathfrak q, & f=2\ \text{(inert)}.
\end{cases}
\end{equation}

\item \emph{Compatible-system modularity.}
There is a common coefficient field $E$ containing the chosen images
of $K_N$, the coefficient field of the descent, and the Hecke field
of $\Pi$. After extending scalars through these embeddings, for every
coefficient prime $\lambda$ of $E$ one has
\begin{equation}\label{eq:intro-autoeq}
\rho^{\effK}_{N,m,\xi,\lambda}
\simeq r^{\coh}_{\Pi,\lambda}.
\end{equation}
\end{enumerate}
\end{theorem}

Thus at a split prime the finite-field value gives the Hecke eigenvalue
itself. At an inert prime it determines its square, and twisting by
the quadratic character of $F_N/K_N$ changes the sign of the eigenvalue.
The elliptic case $N=3$ is treated separately in
\cref{rem:elliptic-three}.

The residual representation admits a uniform description for every
nonsingular rational specialization. In the following statement,
$\DO_{N,m}(\xi)$ means that at the place above $p$ the labelled
covariant Tate module has a one-dimensional quotient of Hodge--Tate
weight zero at every embedding (Definition~\ref{def:DO}).

\begin{theorem}\label{thm:intro-residual}
Let $p$ be an odd prime, $a\ge1$, $N=p^a$, $(m,p)=1$, and
$\xi\in\Q\setminus\{0,1\}$. Write $\delta_N:G_{K_N}\to\{\pm1\}$ for
the quadratic character of $F_N/K_N$ and $\bar\delta_N$ for its
reduction modulo $p$. After scalar extension the residual
semisimplification of every $K_N$-descent of the symmetric rank-two
compatible system is given by
\begin{equation}\label{eq:intro-residual}
\overline\rho^{\effK,\ssr}_{N,m,\xi,p}
\simeq
\mathbf1\oplus\bar\delta_N,\qquad
\bar\delta_N=\overline\eps_p|_{G_{K_N}}=\bar\delta_N^{-1}.
\end{equation}
Here $\bar\delta_N$ is the unique nontrivial character of
$\Gal(F_N/K_N)$ with values in $\overline{\F}_p^\times$. As a
character of $G_{K_N}$, it cuts out $K_N(\zeta_p)=F_N$.
When $\DO_{N,m}(\xi)$ holds, the ordering attached to the nearly
ordinary quotient at the place above $p$ is given in \cref{prop:SWcheck}.
\end{theorem}

For an example of the inert case of \eqref{eq:intro-trace}, take
$N=9$, $m=1$, and $\xi=3^6$. Since $17\equiv-1\pmod9$, each prime
$\mathfrak q$ of $K_9$ above $17$ has norm $17$ and is inert in
$F_9/K_9$. The value over $\F_{17^2}$ is therefore
$a_{\mathfrak q}(\Pi)^2-34$.

At $N=25$ the bound in \eqref{eq:intro-deep-cusp} is five. For $\xi=5^5$,
Theorem~\ref{thm:intro-finitefield} applies to every $m$ prime
to~$5$. For $\xi=5^4$, the primitive factor has potentially good
supersingular reduction, and $\DO_{25,m}(5^4)$ fails for every such
$m$ (Appendix~\ref{app:N25}). Section~\ref{sec:N25-depths} compares
this failure of ordinarity one step below the bound with Darmon's
closing remark on ordinary fibres \cite[p.~1085]{DarmonFibres}.

The proof uses a hyperelliptic quotient of the Euler curve
$U^N=x(1-\xi x)/(1-x)$ \cite[Proposition~9.5]{GPRV}. Its primitive
Jacobian factor has real multiplication by $K_N$. On the eigenspace
indexed by $m$, the Frobenius trace is an Euler character sum.
Reducing this sum modulo $p$ gives trace $2$ on $G_{F_N}$, and the
determinant at complex conjugation distinguishes the two residual
characters over $K_N$. To obtain the local filtration at
$p$, we compute the distances between the branch points of the
quotient curve. Under either depth bound, the cluster criterion
\cite[Theorem~1.9(8)]{DDMM} gives potentially totally toric reduction.
Raynaud uniformization supplies the ordinary quotient
\cite{SGA7I,BoschLutkebohmert}, and the
residually reducible lifting theorem of Skinner and Wiles gives
modularity \cite[Theorem~A]{SkinnerWiles}.

Section~\ref{sec:notation} fixes the character-sum and Frobenius
conventions. Section~\ref{sec:quotient-residual} treats the quotient
curve and the residual representation. The local calculation occupies
Section~\ref{sec:deep-cusp}, and Section~\ref{sec:modularity} proves
the Hecke trace formula. Section~\ref{sec:examples} gives examples at
$N=9$ and $25$. The appendices give the auxiliary results and the
root and reduction calculations used in these examples.

\section{Notation and Preliminaries}\label{sec:notation}

\subsection{Notation and conventions}

Write $N$ for the
denominator and $N=p^a$ with $a\ge1$ for a prime power. The letter
$\ell$ denotes a rational coefficient or lowering prime, and
$\lambda\mid\ell$ is a place of a coefficient field $E$.
The variable is $t$. A nonsingular rational specialization is written
$\xi=A/B\in\Q\setminus\{0,1\}$ in lowest terms. We write
$F_N=\Q(\zeta_N)$, $K_N=F_N^+$, and
$\rho^{\eff}_{N,m,\xi,\lambda}$ for the effective cohomological system
over $F_N$, and $\rho^{\effK}_{N,m,\xi,\lambda}$ for a chosen descent.
For a prime $\mathfrak P$ of $F_N$ above $\mathfrak q$ of $K_N$,
$f=f(\mathfrak P/\mathfrak q)\in\{1,2\}$ is the relative residue degree.
The finite-field value is denoted $\mathcal F_{\mathfrak P}$, in
McCarthy's normalization, and the cohomological Hecke polynomial is
$X^2-a_{\mathfrak q}(\Pi)X+\delta_{\mathfrak q}(\Pi)$.
We write $H_q$ for the normalized sum of GPRV and
$H_q^{\mathrm{BCM}}$ for that of Beukers, Cohen, and Mellit.
The letters $\nu$ and $\eta$ denote corresponding
Galois and Hecke characters under geometric reciprocity. The prime-level change of coordinates is given in
Remark~\ref{rem:prime-level-geometry}.

For $N=p^a$ we put
\[
F_N=\Q(\zeta_N),\qquad K_N=\Q(\zeta_N)^+.
\]
The extension $F_N/K_N$ is quadratic. We write
$\delta_N=\delta_{F_N/K_N}:G_{K_N}\to\{\pm1\}$ for its
characteristic-zero character and $\bar\delta_N$ for its reduction
at a coefficient prime above $p$.
The prime $p$ is totally ramified in $F_N$ and in $K_N$. Thus $K_N$
has a unique prime $v$ above $p$, and
\begin{equation}\label{eq:degree-Kv}
[K_{N,v}:\Q_p]=[K_N:\Q]=\frac{\varphi(N)}2
=\frac{p^{a-1}(p-1)}2.
\end{equation}
We normalize the rational $p$-adic absolute value by $|p|_p=p^{-1}$ and write $v_p(p)=1$.

\begin{lemma}\label{lem:cyclotomic-local-facts}
Let $N=p^a$ with $p$ odd.  Then $F_N=\Q(\zeta_N)$ is ramified only above $p$, the prime $p$ is totally ramified in $F_N$, and $K_N=F_N^+$ has a unique prime above $p$ with
\[
[K_{N,v}:\Q_p]=\frac{\varphi(N)}2.
\]
If $s\ge1$ and $\zeta_{p^s}$ has exact order $p^s$, then
\begin{equation}\label{eq:root-unity-valuation}
v_p(1-\zeta_{p^s})=\frac1{p^{s-1}(p-1)}.
\end{equation}
At any prime above $p$, every $p$-power root of unity reduces to $1$.
If $\mathfrak P\nmid N$ is a prime of $F_N$ with residue cardinality
$q$, reduction preserves the order of $\zeta_N$, and hence $N\mid(q-1)$.
\end{lemma}

\begin{proof}
The identity $\Phi_{p^a}(X)(X^{p^{a-1}}-1)=X^{p^a}-1$ gives
$\Phi_{p^a}(1+T)\equiv T^{p^a-p^{a-1}}\pmod p$. Its constant term
is $\Phi_{p^a}(1)=p$. Thus the shifted polynomial is Eisenstein,
and adjoining $\zeta_{p^a}-1$ gives a totally ramified extension
of degree $p^a-p^{a-1}$ \cite[Chapter~I, \S6]{SerreLocalFields}.
This is the global degree of $F_N$ over $\Q$, so $F_N$ has exactly
one prime above $p$. The completion $K_{N,v}$ is the fixed field of
$\zeta_N\mapsto\zeta_N^{-1}$ in that local extension. It has half the
degree and is totally ramified because it lies in a totally ramified
extension. Moreover,
\[
N_{\Q_p(\zeta_{p^s})/\Q_p}(1-\zeta_{p^s})
=\Phi_{p^s}(1)=p.
\]
All $\varphi(p^s)$ factors of this norm have the same valuation
because the $p$-adic valuation is invariant under conjugation.
Equation \eqref{eq:root-unity-valuation} follows. In particular
$1-\zeta_{p^s}$ lies in the maximal ideal.

At a rational prime $r\nmid p$, the polynomial $X^N-1$ has $N$
distinct roots in a finite extension of $\F_r$. Hensel's lemma
lifts them to the corresponding finite unramified extension of
$\Q_r$ \cite[Chapter~I, \S6 and Chapter~II, Proposition~7]{SerreLocalFields}.
Thus $F_N$ is unramified above $r$, and reduction identifies the
$N$th roots of unity with a subgroup of order $N$ in the residue
field at $\mathfrak P$. Lagrange's theorem gives $N\mid(q-1)$.
\end{proof}

For a number field $L$, write $G_L=\Gal(\overline L/L)$. For a
place $w$ of $L$, choose a decomposition group $D_w\subseteq G_L$
and write $I_w$ for the kernel of its action on the residue field.
If $w$ is finite of norm $q$, arithmetic Frobenius acts by
$x\mapsto x^q$ on the algebraic closure of the residue field, and
geometric Frobenius is its inverse. At $\mathfrak q\nmid p$,
reduction of $p$-power roots of unity is injective. Arithmetic
Frobenius therefore raises them to the $\Nm\mathfrak q$th power,
so the $p$-adic cyclotomic character satisfies
\[
\eps_p(\Frob_{\mathfrak q}^{\geom})=(\Nm\mathfrak q)^{-1}.
\]
A \emph{nonsingular rational specialization} is a rational number
\[
\xi\in\Q\setminus\{0,1\}.
\]
For the Euler family of \cref{sec:gprv-geometry}, these are precisely
the finite rational parameters for which $0,1,\xi^{-1},\infty$ are
distinct.

For a parallel-weight-two Hilbert cuspidal representation $\Pi$ and a finite prime $\mathfrak q$ away from its level and the coefficient prime, we use the \emph{cohomological geometric-Frobenius normalization}
\begin{equation}\label{eq:automorphic-frob-normalization}
\det\!\left(X-r^{\coh}_{\Pi,\lambda}(\Frob_{\mathfrak q}^{\geom})\right)
=X^2-a_{\mathfrak q}(\Pi)X+\delta_{\mathfrak q}(\Pi).
\end{equation}
In the covariant realization $r^{\art}_{\Pi,\lambda}$, the
characteristic polynomial of arithmetic Frobenius is
\[
X^2-a_{\mathfrak q}(\Pi)X+\omega_\Pi(\mathfrak q)\Nm\mathfrak q,
\]
where $\omega_\Pi$ is the finite-order nebentype in parallel weight two.
We put
\begin{equation}\label{eq:coh-is-dual}
r^{\coh}_{\Pi,\lambda}:=(r^{\art}_{\Pi,\lambda})^\vee.
\end{equation}
If $M$ is the matrix of arithmetic Frobenius on
$r^{\art}_{\Pi,\lambda}$, then geometric Frobenius has matrix
$M^{-1}$ on that representation and matrix $M^{\mathsf t}$ on
its dual. The characteristic polynomial of $M^{\mathsf t}$ is
that of $M$. Hence
$\delta_{\mathfrak q}(\Pi)=\omega_\Pi(\mathfrak q)\Nm\mathfrak q$.
These conventions also fix the signs of the twists in
\cref{sec:promotion}.

With our Hodge--Tate convention, the weight-zero quotient in the
nearly ordinary filtration is the quotient used in applying
Skinner--Wiles \cite[Theorem~A, \S4.5]{SkinnerWiles}. For an abelian
variety $A$ write
\[
V_p(A):=T_p(A)\otimes_{\Z_p}\Q_p,
\qquad
W_p(A):=H^1_{\mathrm{\acute et}}(A_{\overline K},\Q_p)\simeq V_p(A)^\vee.
\]
We take the Hodge--Tate weight of $\Q_p(1)$ to be $-1$.
The comparison for $H^1$ gives Hodge--Tate weights $0$ and $1$,
coming from $H^1(A,\mathcal O_A)$ and $H^0(A,\Omega^1_A)$,
respectively \cite[Theorem~2.2.3]{BrinonConrad}. For each
two-dimensional cohomological factor $W$, Lemma~\ref{lem:B-det}
gives determinant $\eps_p^{-1}$. The two weights at each
embedding therefore sum to $1$, so they are $0,1$. Duality
changes their signs, and $V=W^\vee$ has weights $0,-1$.
In parallel weight two the covariant
determinant is $\psi\eps_p$ with $\psi$ of finite order. The
cohomological determinant is $\psi^{-1}\eps_p^{-1}$. For an
elliptic curve $E/K$, these conventions give
\[
\HT\bigl(V_p(E)\bigr)=\{0,-1\},\qquad \det V_p(E)=\eps_p,
\]
whereas
\[
W_p(E)=H^1_{\mathrm{\acute et}}(E_{\overline K},\Q_p)=V_p(E)^\vee,
\qquad
\HT\bigl(W_p(E)\bigr)=\{0,1\},\qquad \det W_p(E)=\eps_p^{-1}.
\]
The GPRV effective realization is compared with $W$.
Skinner--Wiles \cite[Theorem~A, \S4.5]{SkinnerWiles} is applied to $V$,
and its conclusion is dualized explicitly before any finite-order
twist is made.

\subsection{The symmetric datum}
Fix $(m,p)=1$.  We may and do choose $1\le m\le N-1$.  Set
\begin{equation}\label{eq:datum}
HD_{N,m}
=\left(\left\{\frac mN,1-\frac mN\right\};\{1,1\}\right).
\end{equation}
In GPRV's parameter tuple we write $a_{\mathrm{HG}}$ for their
parameter $a$, reserving the latter letter for the exponent in
$N=p^a$. The representatives used for descent are
\begin{equation}\label{eq:shifted-parameters}
(a_{\mathrm{HG}},b;c,d)
=\left(\frac mN,-\frac mN;0,0\right).
\end{equation}
They satisfy $a_{\mathrm{HG}}+b=c+d=0$.

\begin{remark}\label{rem:shifted-GPRV-parameters}
The shifted tuple
\[
(a_{\mathrm{HG}},b;c,d)
=\left(\frac{m}{N},-\frac{m}{N};0,0\right)
\]
represents the same finite-field hypergeometric character data as
\[
HD_{N,m}
=\left(\left\{\frac{m}{N},1-\frac{m}{N}\right\};\{1,1\}\right),
\]
since the corresponding parameters are congruent modulo integers.
For these representatives,
\[
a_{\mathrm{HG}}+b=c+d=0.
\]
The integrality of the two sums is used for descent, and
their vanishing for the quotient involution
\cite[Theorem~9.2 and Proposition~9.5]{GPRV}.
\end{remark}

\begin{lemma}\label{lem:GPRV-applicability}
For $N=p^a$ odd and $\gcd(m,N)=1$, the shifted parameters
$(a_{\mathrm{HG}},b;c,d)=(m/N,-m/N;0,0)$ are generic, satisfy
$a_{\mathrm{HG}}+b=c+d=0\in\Z$, and satisfy condition $(\mathbf{Irr})$ of
\cite[Lemma~8.5]{GPRV}. Their multiplicative stabilizer is exactly
$H=\{\pm1\}\subseteq(\Z/N\Z)^\times$, so that
$F_N^H=K_N$. Therefore the hypotheses on the parameter datum
in \cite[Theorem~9.2]{GPRV} are satisfied.
\end{lemma}
\begin{proof}
The top and bottom pairs have no common class in $\Q/\Z$, since
their differences are $\pm m/N$ and $N\nmid m$. This is the
genericity condition in \cite[\S8]{GPRV}. In the denominator
criterion of \cite[Lemma~8.5]{GPRV}, the three differences
$d-b$, $b-c$, and $a_{\mathrm{HG}}-d$ have respective values
$m/N,-m/N,m/N$. Each is already in lowest terms, so the least
common multiple of their denominators is $N$.
The sums of the two pairs are both zero.

Every $u\in(\Z/N\Z)^\times$ fixes the bottom pair. It fixes the top
pair if and only if it sends $m$ to $m$ or to $-m$ modulo $N$,
since it sends $-m$ to $-um$. Cancelling $m$ shows that this holds
exactly for $u=\pm1$. The element $-1$ acts by complex conjugation
on $F_N$, so $F_N^H=F_N^+=K_N$.
\end{proof}

\subsection{McCarthy's finite-field normalization}
Let $q$ be a prime power.  Write $\widehat{\F_q^\times}$ for the group of multiplicative characters of $\F_q^\times$, extend each character to $\F_q$ by setting its value at $0$ equal to $0$, and let $\varepsilon$ denote the trivial character.  Fix a nontrivial additive character $\theta$ and define
\[
g(\chi)=\sum_{x\in\F_q}\chi(x)\theta(x).
\]
The normalization of ${}_{n+1}F_n^{\star}$ is that of McCarthy
\cite[Definition~1.4]{McCarthyFF}, with subscript $_q$ denoting
evaluation over $\F_q$. For the summation character $\psi$, the
rank-two summand with lower character $\varepsilon$ contains
two factors $g(\overline\psi)$,
one from the lower parameter and one from McCarthy's additional
Gauss factor. The lower denominator is $g(\varepsilon)=-1$
because $\sum_{x\in\F_q}\theta(x)=0$. The factor $\psi(-1)^2$
equals $1$. Thus for
$\widehat{\F_q^\times}=\langle\omega\rangle$, $A=\omega^h$,
$B=\omega^k$, and $x\in\F_q^\times$, the rank-two formula becomes
\begin{equation}\label{eq:mccarthy-specialized-definition}
{}_2F_1^{\star}\!\left(
\begin{matrix}A,B\\ &\varepsilon\end{matrix}
\middle|x\right)_q
=-\frac1{q-1}\sum_{j=0}^{q-2}
\frac{g(\omega^{j+h})g(\omega^{j+k})g(\omega^{-j})^2}
{g(\omega^h)g(\omega^k)}\,\omega^j(x).
\end{equation}
Replacing $\theta(x)$ by $\theta(cx)$ for $c\in\F_q^\times$
multiplies $g(\chi)$ by $\chi(c)^{-1}$. The product of the four
characters in the numerator of
\eqref{eq:mccarthy-specialized-definition} is $AB$, the same as
the product of the two characters in the denominator. The value
is therefore independent of the nontrivial additive character.
Let $\mathfrak P\nmid N$ be a prime of $F_N$, with residue field $k_{\mathfrak P}$ of cardinality $q$.  Reduction of $\zeta_N$ gives a canonical order-$N$ character
\[
\chi_{\mathfrak P}:k_{\mathfrak P}^{\times}\longrightarrow\mu_N,
\qquad
\chi_{\mathfrak P}(x)\equiv x^{(q-1)/N}\pmod{\mathfrak P},
\]
after the fixed algebraic embedding.  Put
\[
A_{\mathfrak P,m}=\chi_{\mathfrak P}^{m}.
\]
For a good specialization $\overline\xi\in k_{\mathfrak P}\setminus\{0,1\}$ define
\begin{equation}\label{eq:finitefield-def}
\mathcal F_{\mathfrak P}(HD_{N,m};\xi)
:={}_2F_1^{\star}\!\left(
\begin{matrix}A_{\mathfrak P,m},A_{\mathfrak P,m}^{-1}\\ &\varepsilon\end{matrix}
\middle|\overline\xi\right)_q.
\end{equation}
\begin{proposition}\label{prop:normalization}
With the notation above,
\[
\mathcal F_{\mathfrak P}(HD_{N,m};\xi)
=
H_q\!\left(\left(\frac mN,1-\frac mN\right),(1,1)\mid\overline\xi\right),
\]
where $H_q$ is the normalized finite hypergeometric sum used by GPRV.  In particular, Theorem~\ref{thm:input-gprv}(G2) gives
\begin{equation}\label{eq:GPRV-trace}
\mathcal F_{\mathfrak P}(HD_{N,m};\xi)
=\Tr\!\left(\rho^{\eff}_{N,m,\xi,\lambda}(\Frob_{\mathfrak P}^{\geom})\right)
\end{equation}
at every prime of good reduction for each coefficient prime
$\lambda$ away from the residue characteristic. The trace on the
GPRV realization is taken on geometric Frobenius, as for
$r^{\coh}_{\Pi,\lambda}$ in \cref{eq:automorphic-frob-normalization}
and Sections~\ref{sec:promotion}--\ref{sec:trace}.
\end{proposition}

\begin{proof}
By Lemma~\ref{lem:cyclotomic-local-facts}, reduction preserves the
order of $\mu_N$, so $N\mid(q-1)$. The character group is cyclic
of order $q-1$, and $\chi_{\mathfrak P}$ generates its subgroup of
order $N$. Starting with any generator, we can change it by a
power prime to $q-1$ so that its $(q-1)/N$th power equals
$\chi_{\mathfrak P}$. This uses the surjectivity of
$(\Z/(q-1)\Z)^\times\to(\Z/N\Z)^\times$, obtained by lifting units
at each prime power dividing $q-1$. Write $\omega$ for the chosen
generator. Then
\[
A_{\mathfrak P,m}=\omega^{h},
\qquad
h=\frac{m(q-1)}N,
\qquad
k=\frac{(N-m)(q-1)}N,
\]
and write $g(t)=g(\omega^t)$ for $t\in\Z/(q-1)\Z$.
Formula \eqref{eq:mccarthy-specialized-definition} becomes
\begin{equation}\label{eq:McCarthy-expanded}
-\frac1{q-1}
\sum_{j=0}^{q-2}
\frac{g(j+h)g(j+k)g(-j)^2}{g(h)g(k)}\,
\omega(\overline\xi)^j.
\end{equation}
Substituting
\[
\boldsymbol\alpha=\left(\frac mN,1-\frac mN\right),
\qquad
\boldsymbol\beta=(1,1)
\]
into the GPRV finite-sum formula \cite[equation~(34)]{GPRV}
gives the prefactor $1/(1-q)$ and the two lower factors $g(-j)$,
with normalizing denominator $g(0)^2=1$ for these factors.
The generator used in \cite[Definition~6.3]{GPRV} has
$(q-1)/N$th power $\chi_{\mathfrak P}^{-1}$. Write it as
$\omega^u$ with
$u\in(\Z/(q-1)\Z)^\times$ and $u\equiv-1\bmod N$.
Reindex the sum by $j'=uj\bmod(q-1)$. Since $u\equiv-1\bmod N$,
one has $uh\equiv k$ and $uk\equiv h\bmod(q-1)$, while the two
lower exponents remain zero. Thus the Gauss factors with top
exponents $h$ and $k$ are interchanged in both numerator and
denominator, and $(\omega^u)^j(\overline\xi)=
\omega^{j'}(\overline\xi)$. This gives
\eqref{eq:McCarthy-expanded}. With a good specialization and
$\lambda$ away from the residue characteristic, the hypotheses in
Theorem~\ref{thm:input-gprv}(G2) hold and give \eqref{eq:GPRV-trace}.
The same normalization at prime level appears in \cite[Proposition~2.4]{TripathiPrime}.
\end{proof}

\subsection{The ordinary condition}

\begin{definition}[Local ordinary condition]\label{def:DO}
Let $v$ be the unique place of $K_N$ above $p$. The action of
$K_N$ on $B_{N,\xi}$ gives an action of
$K_N\otimes_\Q\Q_p=K_{N,v}$ on $V_p(B_{N,\xi})$
(Definition~\ref{def:B} and Proposition~\ref{prop:RM-algebraic}).
Write $V^B_{N,m,\xi}$ for the covariant representation obtained
through the coefficient embedding $\iota_m$ that sends
$\zeta_N+\zeta_N^{-1}$ to $\zeta_N^m+\zeta_N^{-m}$.
We write
\[
\DO_{N,m}(\xi)
\]
if there is a $D_v$-stable exact sequence
\begin{equation}\label{eq:DO-seq}
0\longrightarrow V^+
\longrightarrow V^B_{N,m,\xi}
\longrightarrow V^-
\longrightarrow0
\end{equation}
with
\[
\dim_{K_{N,v}}V^-=1,
\qquad
\HT_\tau(V^-)=0
\]
for every labelled embedding $\tau:K_{N,v}\hookrightarrow\overline\Q_p$.
Here $\tau$ labels the Hodge--Tate weights at embeddings of the
local base field, while $m$ specifies the coefficient embedding.
\end{definition}

The condition is imposed on the quotient realization. Its comparison
with the effective GPRV system is proved in Proposition~\ref{prop:B-GPRV}.

\subsection{Results used in the proof}\label{sec:inputs}

Appendix~\ref{app:classical-tools} collects the auxiliary results on
valued fields and Galois representations.

\subsubsection{Hypergeometric motives}

References to GPRV are to
\emph{On rank $2$ hypergeometric motives},
arXiv:2603.17978v1 (18 March 2026) \cite{GPRV}.
Proposition~\ref{prop:B-GPRV} proves the comparison over $F_N$ by
direct calculation of traces and Chebotarev--Brauer--Nesbitt. It also
determines the ambiguity in descent to $K_N$ up to quadratic twist.

\begin{theorem}\label{thm:input-gprv}
Let $N=p^a$ with $p$ odd, $(m,p)=1$, and
\[
(a_{\mathrm{HG}},b;c,d)=\left(\frac mN,-\frac mN;0,0\right),
\qquad
F_N=\Q(\zeta_N),\quad K_N=F_N^+.
\]
Then the following statements hold.
\begin{enumerate}[label=\textup{(G\arabic*)}]
\item \textbf{Euler curve and condition $(\mathbf{Irr})$.}
The Euler cover of \cite[Definition~8.2]{GPRV}, in the coordinates of
\cref{sec:gprv-geometry}, is given by
\[
U^N=\frac{x(1-\xi x)}{1-x}.
\]
For generic rank-two parameters, condition $(\mathbf{Irr})$ of
\cite[Lemma~8.5]{GPRV} is equivalent to
\[
N=\operatorname{lcm}\bigl(\operatorname{den}(d-b),\operatorname{den}(b-c),\operatorname{den}(a_{\mathrm{HG}}-d)\bigr).
\]
All three denominators are $N$ for the parameters above.

\item \textbf{Finite-field Frobenius trace.}
Let $L/F_N$ be finite, let $\xi\in L\setminus\{0,1\}$, and let
$\mathfrak P\nmid N$ be a prime of $L$ at which both $\xi$
and $1-\xi$ are units. This is the condition
$v_{\mathfrak P}(\xi(\xi-1))=0$ in
\cite[Theorem~8.15]{GPRV}. Indeed, when $v_{\mathfrak P}(\xi)<0$
the two factors have equal negative valuations, and when
$v_{\mathfrak P}(\xi)\ge0$ both valuations are nonnegative.
For a coefficient prime $\lambda\mid\ell$ with $\mathfrak P\nmid\ell$,
let $\mathscr H_{N,m,\lambda}$ be the effective rank-two hypergeometric sheaf
on $X=\mathbf P^1_{F_N}\setminus\{0,1,\infty\}$. Write
$s_\xi:\Spec L\to X$ for the point $t=\xi$. The pullback
$s_\xi^*\mathscr H_{N,m,\lambda}$ is a representation of $G_L$.
For $\xi\in F_N$ it is the restriction of $\rho^{\eff}_{N,m,\xi,\lambda}$
to $G_L$.
By \cite[Theorem~8.15]{GPRV} and Lemma~\ref{lem:GPRV-frob-convention},
the geometric Frobenius trace on the fibre at $\xi$ is
\[
\Tr\!\left(\Frob_{\mathfrak P}^{\geom}\mid s_\xi^*\mathscr H_{N,m,\lambda}\right)
=H_{\mathfrak P}(HD_{N,m};\xi).
\]
Define $A_{\mathfrak P,m}$ by reduction of $\mu_N$ in the residue
field at $\mathfrak P$, using the rule preceding \eqref{eq:finitefield-def}.
When this field is $\F_q$ and $A_{\mathfrak P,m}=\omega^h$,
$A_{\mathfrak P,m}^{-1}=\omega^k$, the specialized sum is
\begin{equation}\label{eq:gprv-specialized-sum}
H_{\mathfrak P}(HD_{N,m};\xi)
=-\frac1{q-1}\sum_{j=0}^{q-2}
\frac{g(\omega^{j+h})g(\omega^{j+k})g(\omega^{-j})^2}
{g(\omega^h)g(\omega^k)}\,\omega^j(\overline\xi).
\end{equation}

\item \textbf{Descent to the real cyclotomic field.}
For generic parameters with $a_{\mathrm{HG}}+b,c+d\in\Z$ satisfying
$(\mathbf{Irr})$, the motive descends to $F_N^H$, where $H$
stabilizes both parameter multisets. The coefficient field of every
specialization is contained in $F_N^H$ \cite[Theorem~9.2]{GPRV}.
Lemma~\ref{lem:GPRV-applicability} checks the hypotheses for this
family and gives $H=\{\pm1\}$ and $F_N^H=K_N$.
Proposition~\ref{prop:B-GPRV} compares the $K_N$-realization with the
quotient factor $B_{N,\xi}$ up to quadratic twist.

\item \textbf{Quotient involution and new-part genus.}
If $a_{\mathrm{HG}}+b=c+d=0$ and $-1\in H$, the Euler curve admits
the involution
\[
\iota_{-1}(x,U)=\left(\frac1{\xi x},U^{-1}\right),
\]
and the new part of the quotient has genus $\varphi(N)/2$
\cite[Proposition~9.5]{GPRV}.
\end{enumerate}
\end{theorem}

GPRV Theorem~7.4 computes the trace of $\Frob_{\mathfrak P}$ on the
$H^1_{\mathrm{\acute et}}$ eigenspace of the Euler curve. Theorem~8.15
uses the same operator for the normalized motive. The Legendre
calculation in GPRV Theorem~8.1 gives a check on the convention
\cite{GPRV}.
\begin{lemma}\label{lem:GPRV-frob-convention}
At a good finite prime $\mathfrak P$ of residue cardinality $q$ away
from the coefficient characteristic, the point-counting Frobenius
in GPRV Theorems~7.4 and~8.15 acts on first \`etale cohomology as
geometric Galois Frobenius $\Frob_{\mathfrak P}^{\geom}$.
\end{lemma}

\begin{proof}
Let $C/\F_q$ be the good reduction of the smooth proper Euler
curve. Write $F_q$ for the $q$-power endomorphism of $C$ after
base extension to $\overline{\F}_q$. Its $j$th power fixes
exactly the $\F_{q^j}$-points, each with multiplicity one because
the differential of $F_q$ is zero
\cite[Theorem~25.1 and \S27]{MilneEtale}.
The traces on $H^0$ and $H^2$ are $1$ and $q^j$, respectively,
since $C$ is geometrically connected and
$H^2(C_{\overline{\F}_q},\Q_\ell)=\Q_\ell(-1)$. Hence the trace
formula is
\[
 \#C(\F_{q^j})=q^j+1-
 \operatorname{Tr}\bigl((F_q^j)^*\mid H^1_{\mathrm{\acute et}}(C_{\overline{\F}_q},\Q_\ell)\bigr).
\]
The pullback $F_q^*$ on the special fibre is the action of
geometric Frobenius, the inverse of the field automorphism
$x\mapsto x^q$ \cite[\S27]{MilneEtale}. Smooth proper base change
identifies the cohomology of the geometric generic fibre with
that of the geometric special fibre and identifies their
unramified Frobenius actions
\cite[Theorem~20.2]{MilneEtale}.
In \cite[Theorem~7.4]{GPRV}, the fixed-point formula with deck
transformations gives the trace of this operator on the primitive
eigenspace. Theorem~8.15 of that paper uses the same Frobenius
with the Jacobi normalization.
\end{proof}

\subsubsection{Cluster pictures and potential toric reduction}

\begin{definition}\label{def:input-clusters}
Let $p$ be an odd prime and $K$ a finite extension of $\Q_p$.
Write $v_p$ for the valuation on $\overline K$ normalized by $v_p(p)=1$.
Let $\mathcal R\subset\overline K$ be the set of roots of a separable
polynomial over $K$. A \emph{cluster} is a nonempty set of the form
$D\cap\mathcal R$ for a closed $p$-adic disc $D$. A \emph{child} of a
cluster is a maximal proper subcluster. A cluster is \emph{odd} or
\emph{even} according to its cardinality, and an even cluster is
\emph{\"ubereven} if every child is even.
For a cluster $\mathfrak s$ with at least two elements, its depth
is $\min_{r\ne r'\in\mathfrak s}v_p(r-r')$. A cluster of size two
is called a twin.
\end{definition}

The two assertions are due to Dokchitser--Dokchitser--Maistret--Morgan
\cite[Theorem~1.9(7)--(8)]{DDMM}.
\begin{theorem}\label{thm:input-ddmm}
Let $C/K$ be a hyperelliptic curve $y^2=f(x)$ of genus $g\ge2$ over
a local field of odd residue characteristic, with root set
$\mathcal R$ in $\overline K$. The following assertions hold.
\begin{enumerate}[label=\textup{(D\arabic*)}]
\item The potential toric rank of $\Jac(C)$ equals the number of
even non-\"ubereven clusters other than $\mathcal R$, minus one if
$\mathcal R$ itself is \"ubereven.
\item $\Jac(C)$ has potentially totally toric reduction if and only
if every cluster has at most two odd children.
\end{enumerate}
\end{theorem}

In the terminology of DDMM, a proper cluster contains at least two
roots. Singleton roots can occur as children and count as odd
children. The clusters are formed in $\overline K$. In the
applications $g=(N-1)/2\ge2$. The smallest case is $N=5$, of genus
$2$.

\subsubsection{Raynaud uniformization and Mumford curves}

An abelian variety $B$ has \emph{potentially totally toric
reduction} if, after a finite extension, the identity component
of the N\'eron special fibre is a torus of dimension $\dim B$
\cite{NeronModels}.
Proposition~\ref{prop:DO} shows that this suffices for the nearly
ordinary condition of Definition~\ref{def:DO}.

For Raynaud uniformization of totally degenerate abelian varieties,
see Bosch--L\"utkebohmert
\cite{BoschLutkebohmert,BoschLutkebohmertDegenerating} and Raynaud's
account of $1$-motives and monodromy \cite{RaynaudMotifs}. For the
toric Tate filtration, including the prime equal to the residue
characteristic, see
\cite[Expos\'e~IX, (5.1.6)--(5.1.10), (5.5.7)--(5.5.8), and Proposition~5.6]{SGA7I}.
The rigid-analytic uniformization and its Tate-module sequence are
\cite[Expos\'e~IX, (14.1.7), p.~507, and (14.2.2), p.~510]{SGA7I}.
The semistable Tate-module filtration and its functoriality are
recorded in \cite[Expos\'e~IX, \S\S5.1, 7.2.6, 7.4.8, and~8.2]{SGA7I}.
Taking $p$-power torsion in the torus uniformization gives the
sequence directly, as in the argument following \eqref{eq:Raynaud}.
\begin{theorem}\label{thm:input-raynaud}
Let $K/\Q_p$ be finite and let $B/K$ be an abelian variety. Suppose that after a finite Galois extension $L/K$, $B$ has split totally toric reduction of dimension $d$.  Then there is a split torus $T/L$ of dimension $d$ and a period lattice $Y\simeq\Z^d$ such that, \emph{as $G_L$-representations}, the $p$-adic Tate module fits into a canonical exact sequence
\begin{equation}\label{eq:input-raynaud}
0\longrightarrow X_*(T)\otimes_\Z\Q_p(1)
\longrightarrow V_p(B)|_{G_L}
\longrightarrow Y\otimes_\Z\Q_p
\longrightarrow0.
\end{equation}
If $C$ is a Mumford curve over $L$, then its Jacobian has
split totally toric reduction over $L$.
\end{theorem}

\begin{remark}[The period lattice]
In the split totally toric case, $B_L^{\mathrm{an}}=T_L^{\mathrm{an}}/Y$.
Taking $p^n$-torsion gives an exact sequence with kernel $T[p^n]$
and quotient $Y/p^nY$. The inverse limit, tensored with $\Q_p$,
gives \eqref{eq:input-raynaud}. The descent to the original
local representation is proved in Lemma~\ref{lem:Raynaud-descent}.
\end{remark}

\subsubsection{Hilbert modular Galois representations and class field theory}

The existence of the compatible Galois representations is due to
Taylor \cite{TaylorHilbert}. For local--global compatibility away
from the coefficient characteristic, used in Section~\ref{sec:trace},
see Skinner \cite[Introduction, equation~(1), p.~242]{Skinner2009},
who attributes the result to Carayol, Wiles, Blasius--Rogawski, and
Taylor.
\begin{theorem}\label{thm:input-hilbert-galois}
Let $F$ be totally real and let $\Pi$ be a cuspidal Hilbert automorphic
representation of $\GL_2(\A_F)$ of parallel weight two and finite-order
central character $\omega_\Pi$. Let $r^{\art}_{\Pi,\lambda}$ be the
semisimple compatible system in the covariant normalization of
Section~\ref{sec:notation}. Put
\[
r^{\coh}_{\Pi,\lambda}=(r^{\art}_{\Pi,\lambda})^\vee.
\]
If $\lambda$ has residue characteristic $\ell$ and
$\mathfrak q\nmid\ell$ is a finite prime of $F$, local--global
compatibility after Frobenius semisimplification gives
\[
\operatorname{WD}\!\left(r^{\coh}_{\Pi,\lambda}|_{D_{\mathfrak q}}\right)^{\mathrm{Fr\text{-}ss}}
\simeq
\iota_\lambda\operatorname{Rec}_{\mathfrak q}\!\left(\Pi_{\mathfrak q}\otimes|\cdot|_{\mathfrak q}^{-1/2}\right),
\]
with local reciprocity normalized as in Skinner so that uniformizers correspond to geometric Frobenius.  The corresponding formula for $r^{\art}_{\Pi,\lambda}$ has the dual of the displayed right-hand side.  Consequently,
\[
r^{\coh}_{\Pi,\lambda}\text{ is unramified at }\mathfrak q
\quad\Longleftrightarrow\quad
\Pi_{\mathfrak q}\text{ is unramified}.
\]
The same equivalence holds with $r^{\art}_{\Pi,\lambda}$, since unramifiedness is unchanged by duality.  At an unramified place, arithmetic Frobenius on $r^{\art}_{\Pi,\lambda}$ and geometric Frobenius on $r^{\coh}_{\Pi,\lambda}$ both have characteristic polynomial
\[
X^2-a_{\mathfrak q}(\Pi)X+\omega_\Pi(\mathfrak q)\Nm\mathfrak q.
\]
The determinant of geometric Frobenius is therefore
$\omega_\Pi(\mathfrak q)\Nm\mathfrak q$ on the cohomological
realization and its inverse on the covariant realization.

If $\eta$ is a finite-order Hecke character, let $\nu_{\eta,\lambda}$
be its Galois character in the geometric reciprocity convention of
\cite{TripathiPrime}, so that
$\nu_{\eta,\lambda}(\Frob_{\mathfrak q}^{\geom})=\eta(\varpi_{\mathfrak q})$
at every unramified place.  Then
\[
r^{\coh}_{\Pi\otimes\eta,\lambda}\simeq
r^{\coh}_{\Pi,\lambda}\otimes\nu_{\eta,\lambda},
\qquad
r^{\art}_{\Pi\otimes\eta,\lambda}\simeq
r^{\art}_{\Pi,\lambda}\otimes\nu_{\eta,\lambda}^{-1}.
\]
In the covariant normalization the twist is by
$\chi_\eta=\nu_{\eta,\lambda}^{-1}$, as given by arithmetic reciprocity.
\end{theorem}

The unramifiedness assertion in
Theorem~\ref{thm:input-hilbert-galois} uses both parts of the
Weil--Deligne parameter. For residue characteristic different
from $\ell$, the Galois representation is unramified exactly
when the Weil action is trivial on inertia and the monodromy
operator is zero. Frobenius semisimplification preserves
these two conditions. Under the local Langlands
correspondence they characterize a spherical representation,
which gives the equivalence. At common unramified primes
twisting by $\eta$ multiplies both Satake eigenvalues by
$\eta(\varpi_{\mathfrak q})$ and twists the Galois Frobenius
by the same scalar. Equality on a dense set of Frobenius
classes gives the cohomological twist formula, and duality
gives its covariant version.

The finite-order case of global Artin reciprocity is used in the form
of \cite[Chapter~VI]{Neukirch}.
\begin{theorem}\label{thm:input-cft}
For a number field $F$, finite-order continuous characters $\nu$ of
$G_F^{\mathrm{ab}}$ correspond to finite-order Hecke characters $\eta$
by geometric reciprocity, with
$\eta(\varpi_{\mathfrak q})=\nu(\Frob_{\mathfrak q}^{\geom})$ at an
unramified prime.  An automorphic twist by $\eta$ induces a twist by
$\nu$ on the cohomological realization and by $\nu^{-1}$ on its
covariant dual.  In the quadratic case used in
Section~\ref{sec:promotion}, $\nu^{-1}=\nu$.
\end{theorem}

\subsubsection{Modularity lifting}
The version of Skinner--Wiles used below is stated in
Theorem~\ref{thm:SWquoted}, with the quotient character specified in
the nearly ordinary hypothesis.

\section{The quotient and residual representation}\label{sec:quotient-residual}

\subsection{Polynomial and normalized Euler models}\label{sec:gprv-geometry}

In the Euler equation of \cite[Definition~8.2, equations~(63)--(64)]{GPRV},
the exponents of $x,1-x,1-\xi x,\xi$ are respectively
$(d-b)N,(b+1-c)N,(1+a_{\mathrm{HG}}-d)N,(d-1)N$.
For $(a_{\mathrm{HG}},b;c,d)=(m/N,1-m/N;1,1)$ these are
$m,N-m,m,0$. Shifting the parameters by integers changes
the right-hand side by an $N$th power, which is absorbed
by rescaling $y$ \cite[Remark~8.3]{GPRV}. We therefore use
the polynomial Kummer model
\begin{equation}\label{eq:euler}
C_{N,m,\xi}:\qquad
y^N=x^m(1-x)^{N-m}(1-\xi x)^m.
\end{equation}
Its branch locus is
\[
0,\qquad 1,\qquad \xi^{-1},\qquad \infty,
\]
with exponents modulo $N$
\[
m,\qquad N-m,\qquad m,\qquad N-m.
\]
At infinity the order of the right-hand side of \eqref{eq:euler}
is $-(N+m)\equiv N-m\bmod N$. The orders at the other three
points are the displayed exponents. At a point where the
right-hand side has order $r$ prime to $N$, the equation forces
$v(y)=r/N$ in the valuation normalized on the base. The
ramification index is consequently divisible by $N$, and the
degree of the equation is $N$. This proves geometric
connectedness and total ramification at the four points.

For the quotient, use the coordinate
\begin{equation}\label{eq:normalized-u}
u=\frac{y}{1-x}.
\end{equation}
Then \eqref{eq:euler} becomes
\begin{equation}\label{eq:normalized-euler-m}
u^N=R_\xi(x)^m,
\qquad
R_\xi(x):=\frac{x(1-\xi x)}{1-x}.
\end{equation}
Since $m$ is a unit modulo $N$, choose integers $e,k$ with
\[
em=1+kN.
\]
Then
\[
U=\frac{u^e}{R_\xi(x)^k}
\]
satisfies
\begin{equation}\label{eq:base-euler}
\mathcal C_{N,\xi}:\qquad U^N=R_\xi(x).
\end{equation}
Indeed, $U^N=R_\xi^{\,em-kN}=R_\xi$, and
$U^m=u^{\,em}/R_\xi^{\,km}=u$ by \eqref{eq:normalized-euler-m}.
These substitutions give inverse isomorphisms of function fields
over the field of definition of $\xi$, hence of the smooth
projective curves.
Let $\sigma_u$ generate the deck group of $C_{N,m,\xi}$, with
$\sigma_u(u)=\zeta_Nu$, and let $\sigma_U$ generate the deck group of
\eqref{eq:base-euler}, with $\sigma_U(U)=\zeta_NU$. The change of
coordinates gives
\[
\sigma_u(U)=\zeta_N^eU=\sigma_U^e(U).
\]
If $\sigma_U^*$ acts on an eigenspace by $\zeta_N^j$, then
$\sigma_u^*$ acts on the corresponding space by $\zeta_N^{ej}$.
The equality $\zeta_N^{ej}=\zeta_N$ is equivalent to
$j\equiv m\bmod N$, since $em\equiv1\bmod N$.

\begin{proposition}\label{prop:euler}
The cover $\mathcal C_{N,\xi}\to\mathbf P^1$ is geometrically
connected and cyclic of degree $N$ over $F_N$. Its branch points
\[
0,\quad 1,\quad \xi^{-1},\quad \infty
\]
are totally ramified, with exponents
\[
1,\quad N-1,\quad 1,\quad N-1.
\]
Its deck transformation
\[
\sigma:(x,U)\longmapsto(x,\zeta_NU)
\]
has nontrivial eigenspaces on first cohomology indexed by
$1\le k<N$.
The primitive new eigenspaces are those with $k\in(\Z/N\Z)^\times$.
For $k=m$ the eigenspace realizes the numerator pair
$\{m/N,1-m/N\}$.
\end{proposition}

\begin{proof}
The function $R_\xi$ has simple zeros at $0,\xi^{-1}$ and simple
poles at $1,\infty$. The valuation argument for
\eqref{eq:euler} applies with orders $1,-1,1,-1$. At every other
point the function is a unit and the Kummer equation is
unramified, since $N$ is invertible. The transformations
$U\mapsto\zeta U$ for $\zeta\in\mu_N$ give $N$ distinct
automorphisms over $F_N$, so they are the full deck group.

Riemann--Hurwitz gives $2g(\mathcal C_{N,\xi})-2=-2N+4(N-1)$,
so $H^1$ has dimension $2N-2$. For a nonidentity deck
transformation $\sigma_\zeta$, the four ramification points
are its only fixed points. The action on a local parameter
$U$ at a zero of $R_\xi$ or $U^{-1}$ at a pole has derivative
$\zeta$ or $\zeta^{-1}$, respectively. Since each derivative
differs from $1$, each fixed point has multiplicity one.
Since the traces on
$H^0$ and $H^2$ are both $1$, the trace on $H^1$ is $-2$
\cite[Theorem~25.1]{MilneEtale}. The projector onto $\zeta_N^k$
therefore has trace
\[
\frac{1}{N}\left(2N-2-2\sum_{\zeta\in\mu_N,\ \zeta\ne1}\zeta^{-k}\right)
=2
\qquad (1\le k<N).
\]
The equality uses $\sum_{\zeta\in\mu_N}\zeta^{-k}=0$. The
character $\zeta\mapsto\zeta^k$ is primitive exactly when
$(k,N)=1$. In the Euler construction the two numerator exponents
are $k/N$ and $-k/N$ modulo $\Z$ \cite[Definition~8.2]{GPRV}.
For $k=m$ their representatives are $m/N$ and $1-m/N$.
\end{proof}

\subsection{The explicit hyperelliptic quotient}

Let $\mathscr D_N(Z)\in\Z[Z]$ be the Dickson--Chebyshev polynomial characterized by
\begin{equation}\label{eq:Dickson-def}
\mathscr D_N(U+U^{-1})=U^N+U^{-N}.
\end{equation}
Equivalently, $\mathscr D_0=2$, $\mathscr D_1=Z$, and
\[
\mathscr D_{j+1}=Z\mathscr D_j-\mathscr D_{j-1}.
\]

\begin{proposition}\label{prop:Dickson-quotient}
For odd $N$, the quotient of the normalized Euler curve \eqref{eq:base-euler} by $\iota_{-1}$ admits the hyperelliptic model
\begin{equation}\label{eq:Dickson-curve}
\mathcal D^-_{N,\xi}:\qquad
W^2=(Z-2)\bigl(\mathscr D_N(Z)+2-4\xi\bigr).
\end{equation}
For a nonsingular specialization its genus is $(N-1)/2$.  The real-cyclotomic factor $B_{N,\xi}$ of \cref{def:B} is an isogeny factor of $\Jac(\mathcal D^-_{N,\xi})$.
\end{proposition}

\begin{proof}
From $U^N=R_\xi(x)$ we obtain
\[
\xi x^2-(1+U^N)x+U^N=0.
\]
Put
\[
V=2\xi x-(1+U^N).
\]
Then
\[
V^2=U^{2N}+2(1-2\xi)U^N+1.
\]
Dividing the quadratic equation by $x$ gives
$U^N/x=1+U^N-\xi x$. Substituting this identity into
$2/x-(1+U^{-N})$, the image of $V$ under \eqref{eq:iota}, gives
\[
V\longmapsto-\frac{V}{U^N}.
\]
Put
\[
Z=U+U^{-1},
\qquad
W=\frac{V(U-1)}{U^{(N+1)/2}}.
\]
Both functions are invariant under $\iota_{-1}$. For $Z$ this follows
from $U\mapsto U^{-1}$. For $W$ use $V\mapsto -V/U^N$ and
$U^{-1}-1=-(U-1)/U$. Their relation follows from
\[
\frac{V^2}{U^N}=U^N+U^{-N}+2-4\xi
=\mathscr D_N(Z)+2-4\xi,
\]
and
\[
\frac{(U-1)^2}{U}=Z-2.
\]
These identities give \eqref{eq:Dickson-curve}. Over the field
generated by $Z,W$, the element $U$ satisfies $U^2-ZU+1=0$.
After adjoining $U$, one recovers
\[
V=\frac{WU^{(N+1)/2}}{U-1},\qquad
x=\frac{V+1+U^N}{2\xi}.
\]
The function-field extension has degree at most two. Since
$\iota_{-1}$ is nontrivial and sends $U$ to $U^{-1}$, the degree is
two and $K_N(Z,W)$ is the full $\iota_{-1}$-fixed field. The branch
polynomial has degree $N+1=2((N-1)/2)+2$.

Put $s=4\xi-2$ and $Q_\xi(Z)=\mathscr D_N(Z)-s$.
Differentiation of \eqref{eq:Dickson-def} gives
\[
\mathscr D_N'(u+u^{-1})
=N\frac{u^N-u^{-N}}{u-u^{-1}}\qquad (u\ne\pm1).
\]
Its zeros come from $u^{2N}=1$ with $u\ne\pm1$, paired by
inversion. These give $N-1$ distinct points, so all are simple
zeros of the derivative. At such a point the critical value
is $2u^N$. There are $(N-1)/2$ points of each sign because
$N$ is odd. The monic polynomial $Q_\xi$ has degree $N$ and
its derivative has leading coefficient $N$. Thus
$\operatorname{Res}(Q_\xi,Q_\xi')=N^N
(2-s)^{(N-1)/2}(-2-s)^{(N-1)/2}$. Multiplying by the
discriminant sign $(-1)^{N(N-1)/2}$ gives
\begin{equation}\label{eq:general-Dickson-discriminant}
\operatorname{Disc}\bigl(\mathscr D_N(Z)-s\bigr)
 =(-1)^{(N-1)/2}N^N(s^2-4)^{(N-1)/2}.
\end{equation}
Since $s^2-4=16\xi(\xi-1)\ne0$, the polynomial $Q_\xi$ is separable.
Also $\mathscr D_N(2)=2$, so
\[
Q_\xi(2)=4(1-\xi)\ne0,
\]
and $Z-2$ is coprime to $Q_\xi$. The double cover in
\eqref{eq:Dickson-curve} therefore has $N+1$ simple finite
branch points. There is no branch point at infinity because
the polynomial has even degree. Riemann--Hurwitz gives
$2g-2=-4+(N+1)$, so $g=(N-1)/2$.
Definition~\ref{def:B} takes $B_{N,\xi}$ to be the new factor
of the Jacobian of precisely this quotient.
\end{proof}

\goodbreak
\begin{remark}[Relation to the prime-level family]\label{rem:prime-level-geometry}
For $N=p\ge5$ the bound $2a+1$ becomes $3$, as in the
prime-level result of Tripathi--Goswami~\cite{TripathiPrime}.
Since $p$ is odd, $\mathscr D_p(-x)=-\mathscr D_p(x)$, and the two
models are related by
\[
\begin{aligned}
 &(Z-2)\bigl(\mathscr D_p(Z)+2-4\xi\bigr)\big|_{Z=-x}\\
 &\qquad=(x+2)\bigl(\mathscr D_p(x)+2-4(1-\xi)\bigr).
\end{aligned}
\]
Thus $\mathcal D^-_{p,\xi}\cong C_p^+(1-\xi)$.
With $t=1-2\xi$, the model on the right is the curve $C_2(t)$
of Darmon--Mestre, with $f=\mathscr D_p$ in
\cite[equation~(4)]{DarmonMestre}. Its Jacobian $J_2(t)$ is isogenous
to $J_2(-t)$ by \cite[Proposition~2.3]{DarmonMestre}.
\end{remark}

\begin{remark}[The previously known elliptic denominator $N=3$]\label{rem:elliptic-three}
For $N=3$ we have $K_3=\Q$, and the quotient
\[
E_{3,\xi}:\qquad W^2=(Z-2)\bigl(Z^3-3Z+2-4\xi\bigr)
\]
is smooth of genus one for $\xi\in\Q\setminus\{0,1\}$. It has the
rational point $(2,0)$ and hence is an elliptic curve over $\Q$,
modular by Breuil--Conrad--Diamond--Taylor \cite{BCDT}.
Proposition~\ref{prop:B-GPRV} gives the normalization of its
compatible system, including the quadratic descent twist.
The higher powers $N=3^a$ with $a\ge2$ are treated in \cref{sec:ternary}.
\end{remark}

\subsection{The fixed field and the quotient involution}

For the shifted parameters
\[
(a_{\mathrm{HG}},b;c,d)=\left(\frac mN,-\frac mN;0,0\right),
\]
multiplication by $j\in(\Z/N\Z)^\times$ stabilizes the numerator multiset $\{m,-m\}$ exactly when $j\equiv\pm1\pmod N$.  Hence
\begin{equation}\label{eq:Hpm}
H=\{\pm1\},
\qquad
F_N^H=K_N.
\end{equation}
Since $a_{\mathrm{HG}}+b=c+d=0$ and $(\mathbf{Irr})$ holds, Theorem~\ref{thm:input-gprv}(G3) descends the rank-two motive to $K_N$.

On the normalized curve \eqref{eq:base-euler},
\begin{equation}\label{eq:iota}
\iota_{-1}(x,U)=\left(\frac1{\xi x},\frac1U\right)
\end{equation}
preserves the curve, since
\[
R_\xi\!\left(\frac1{\xi x}\right)
=\frac{x-1}{x(\xi x-1)}
=\frac{1-x}{x(1-\xi x)}=R_\xi(x)^{-1}.
\]
Applying \eqref{eq:iota} twice fixes both $x$ and $U$.
In the polynomial model $u=U^m$ goes to $u^{-1}$. Hence
$y=(1-x)u$ is sent to $(1-1/(\xi x))u^{-1}$, and the
involution on $(x,y)$ is
\[
(x,y)\longmapsto
\left(
\frac1{\xi x},
\frac{(1-x)\left(1-\frac1{\xi x}\right)}{y}
\right).
\]

By Theorem~\ref{thm:input-gprv}(G4), the new part of the quotient
by \eqref{eq:iota} has genus
\[
d_N=\frac{\varphi(N)}2=[K_N:\Q].
\]

\begin{definition}[The real-cyclotomic quotient factor]\label{def:B}
Let $B_{N,\xi}$ denote, up to $K_N$-isogeny, the new Jacobian factor obtained from the quotient $\mathcal C_{N,\xi}/\langle\iota_{-1}\rangle$.  Then
\[
\dim B_{N,\xi}=d_N
\]
and
\[
K_N\hookrightarrow\End^0_{K_N}(B_{N,\xi}).
\]
In $V^B_{N,m,\xi}$ and $W^B_{N,m,\xi}$, the subscript $m$ denotes the
chosen embedding for the real-multiplication action.
\end{definition}

At a prime-power denominator, the old factor comes from the map
$(x,U)\mapsto (x,U^p)$ to the Euler curve of denominator $N/p$.
This map is the quotient by $\mu_p\subseteq\mu_N$ and is compatible
with $\iota_{-1}$ on both curves. On cohomology the old space
therefore consists of the characters with $p\mid k$, since those
are exactly the characters trivial on $\mu_p$. For $a=1$
the target has denominator one and is a rational curve. The
complement of the old space is the primitive space of the
characters with $p\nmid k$. The descended operator in
Proposition~\ref{prop:RM-algebraic} cuts out the corresponding
isogeny factor over $K_N$.
\goodbreak
\begin{proposition}\label{prop:RM-algebraic}
Let
\[
T=\sigma_*+\sigma_*^{-1}
\]
on $\Jac(\mathcal C_{N,\xi})$.  Then $T$ commutes with $\iota_{-1}$, descends to $K_N$, preserves the quotient/new factor, and satisfies
\[
\Q[T]\simeq\Q(\zeta_N+\zeta_N^{-1})=K_N
\]
on $B_{N,\xi}$.
\end{proposition}

\begin{proof}
Write $\iota=\iota_{-1}$. Acting on $(x,U)$, the composition
$\iota\sigma\iota^{-1}$ fixes $x$ and sends $U$ to $\zeta_N^{-1}U$.
Consequently
\[
\iota_{-1}\sigma\iota_{-1}^{-1}=\sigma^{-1},
\]
so conjugation by $\iota$ interchanges the two terms of $T$.
If $c$ is complex conjugation in $\Gal(F_N/K_N)$, then
\[
c\sigma c^{-1}=\sigma^{-1},
\qquad
c(T)=T,
\]
hence $T$ descends to $K_N$. On the quotient Jacobian the
operator is the correspondence $q_*\sigma_*q^*$, where $q$ is
the quotient map. Indeed, $q^*q_*=1+\iota_*$ on the Euler
Jacobian, so
\[
q^*(q_*\sigma_*q^*)
=(1+\iota_*)\sigma_*q^*
=(\sigma_*+\sigma_*^{-1})q^*.
\]
Here $\iota_*q^*=q^*$ because $q\circ\iota=q$. This
correspondence also descends to $K_N$.

Pull the quotient/new cohomology back to $\mathcal C_{N,\xi}$.  Over $F_N$,
\[
H^1(\mathcal C_{N,\xi})^{\mathrm{new}}
=
\bigoplus_{u\in(\Z/N\Z)^\times}H^1_u,
\]
and $\iota_{-1}$ exchanges $H^1_u$ and $H^1_{-u}$.  On the invariant contribution from
\[
H^1_u\oplus H^1_{-u},
\]
the operator $T$ acts by
\[
\zeta_N^u+\zeta_N^{-u}.
\]
Two sums $\zeta_N^u+\zeta_N^{-u}$ and $\zeta_N^v+\zeta_N^{-v}$
are equal exactly when $\zeta_N^u$ and $\zeta_N^v$ are roots of
the same quadratic $X^2-(\zeta_N^u+\zeta_N^{-u})X+1$. Thus
the labels coincide up to sign. In particular, primitive
eigenvalues are disjoint from the old eigenvalues, which come
from $p\mid u$. The rational minimal polynomial factors into
coprime polynomials for the two sets of eigenvalues. The
polynomial that is $1$ on the primitive eigenvalues and $0$
on the old ones, obtained by the Chinese remainder theorem,
gives the rational idempotent $e_N(T)$. Here one can test
the idempotent identity on rational first cohomology because
the endomorphism action is faithful. Over $\mathbf C$ an
endomorphism of the abelian variety is determined by its
action on the period lattice \cite[Chapter~I, \S2]{MilneAV}.
The image of $e_N(T)$ is the new
factor of Definition~\ref{def:B}. On that image the minimal
polynomial is the minimal polynomial of
$\zeta_N+\zeta_N^{-1}$, so $\Q[T]\simeq K_N$.
\end{proof}

\begin{remark}[Character projector and descent]\label{rem:m-labelled-projector}
Over $F_N$, after extending coefficients to a field containing
$\mu_N$, let $\sigma_\zeta$ denote the deck transformation
$U\mapsto\zeta U$ on $\mathcal C_{N,\xi}$, and put
$\chi_m(\zeta)=\zeta^m$.  On the primitive first cohomology, the
$m$-character projector is
\[
 e_m=\frac1N\sum_{\zeta\in\mu_N}
       \chi_m(\zeta)^{-1}\sigma_\zeta^*.
\]
On $H^1_j$ this operator acts by
$N^{-1}\sum_{\zeta\in\mu_N}\zeta^{j-m}$, which is $1$ for
$j=m\bmod N$ and $0$ otherwise. Its image is thus the
$m$-eigenspace $H^1_m$ for the chosen coefficient embedding.
The primitive factor $B_{N,\xi}$ is cut out by the
$K_N$-rational idempotent $e_N(T)$. Conjugating the deck
action by the nontrivial element of $\Gal(F_N/K_N)$ sends
$\sigma_\zeta$ to $\sigma_{\zeta^{-1}}$ and exchanges the
individual labels $m$ and $-m$.

Over $F_N$, the involution $\iota_{-1}$ identifies the invariant
graph inside $H^1_m\oplus H^1_{-m}$ with either summand by
projection.  The $m$-labelled rank-two quotient realization is
specified by the $K_N$-rational real-multiplication action of $T$
and a fixed coefficient embedding.  The comparison with the GPRV
realization is made over $G_{F_N}$. Proposition~\ref{prop:B-GPRV}
then treats the quadratic ambiguity for descent of the compatible
system to $G_{K_N}$.
\end{remark}

\begin{lemma}\label{lem:labelled-graph}
Let $E_\lambda$ contain the $N$th roots of unity, and fix
the coefficient embedding for which
$T=\sigma_*+\sigma_*^{-1}$ acts with eigenvalue
$\zeta_N^m+\zeta_N^{-m}$.  Let $q:\mathcal C_{N,\xi}\to
\mathcal D^-_{N,\xi}$ be the quotient map.  Over $F_N$, and on the
primitive $m$-labelled factor, pullback and character projection give
$G_{F_N}$-equivariant isomorphisms
\begin{equation}\label{eq:labelled-graph-chain}
\begin{aligned}
 W^B_{N,m,\xi,\lambda}|_{G_{F_N}}
 &\xrightarrow[\sim]{\ q^*\ }
 (H^1_m\oplus H^1_{-m})^{\langle\iota_{-1}\rangle}
 \\[-2pt]
 &\xrightarrow[\sim]{\ \mathrm{pr}_m\ }H^1_m
 =e_m H^1_{\mathrm{\acute et}}
   (\mathcal C_{N,\xi,\overline F_N},E_\lambda).
\end{aligned}
\end{equation}
The first identification is taken after applying the primitive
idempotent and selecting the indicated RM coefficient embedding.
Both $e_m$ and $\mathrm{pr}_m$ are $G_{F_N}$-equivariant.
\end{lemma}

\begin{proof}
On divisors the pushforward of a pullback under $q$ is
multiplication by $2$. The pullback of the image of a point
of $\mathcal C_{N,\xi}$ is the sum of that point and its image
under $\iota_{-1}$, counted with multiplicity two if it is fixed.
The corresponding transfer identities on rational cohomology
are $q_*q^*=2$ and $q^*q_*=1+\iota_{-1}^*$. Hence $q^*$ is
injective and its image is the invariant subspace, with
inverse $q_*/2$ there. By Proposition~\ref{prop:RM-algebraic},
the primitive idempotent and the $T^*$-eigenvalue
$\zeta_N^m+\zeta_N^{-m}$ select precisely $H^1_m\oplus H^1_{-m}$.
The relation
$\iota_{-1}\sigma_\zeta\iota_{-1}^{-1}=\sigma_\zeta^{-1}$
gives
\[
  \iota_{-1}^* e_m = e_{-m}\iota_{-1}^*.
\]
Thus the involution interchanges the two summands. Write
$J=\iota_{-1}^*:H^1_m\to H^1_{-m}$. The involution acts on a
pair $(v,w)$ by $(J^{-1}w,Jv)$, so the fixed pairs are
\[
 (H^1_m\oplus H^1_{-m})^{\langle\iota_{-1}\rangle}
   =\{(v,Jv):v\in H^1_m\}.
\]
Thus projection onto the character $m$ has inverse $v\mapsto(v,Jv)$.
The quotient map $q$, the deck transformations, and the involution
are defined over $F_N$. For $g\in G_{F_N}$ this gives
\[
 g^*q^*=q^*g^*,\qquad
 g^*e_m=e_mg^*,\qquad
 g^*J=Jg^*.
\]
This proves equivariance of both arrows in
\eqref{eq:labelled-graph-chain}. The idempotent $e_N(T)$ and the
eigenvalue of $T$ select the pair $\{m,-m\}$. With coefficients
containing $\mu_N$, the projector $e_m$ selects the specified
character over $G_{F_N}$. Descent to $G_{K_N}$ is considered in
\cref{prop:B-GPRV}.
\end{proof}

\subsection{Frobenius traces of the labelled quotient}\label{subsec:three-realizations}
The local argument and Skinner--Wiles
\cite[Theorem~A, \S4.5]{SkinnerWiles} apply to $B_{N,\xi}$.
Its labelled cohomology is compared with the effective GPRV
system by computing Frobenius traces.

\begin{lemma}\label{lem:B-irreducible}
For every nonsingular rational $\xi$ and every coefficient prime $\lambda$, the labelled cohomological factor $W^B_{N,m,\xi,\lambda}$ and its covariant dual $V^B_{N,m,\xi,\lambda}$ are absolutely irreducible over $G_{K_N}$.
\end{lemma}

\begin{proof}
It is enough to treat $W^B$.  This representation is a rank-two direct factor of
\[
H^1_{\mathrm{\acute et}}
   (B_{N,\xi,\overline K_N},\overline\Q_\ell).
\]
At every prime $\mathfrak q\nmid\ell$ of good reduction, smooth proper
base change identifies the Frobenius action on this cohomology with
that on the first cohomology of the reduction
\cite[Theorem~20.2 and \S27]{MilneEtale}.
The Weil bounds on first cohomology imply that every eigenvalue
of geometric Frobenius has complex absolute value
$(\Nm\mathfrak q)^{1/2}$ \cite[Th\'eor\`eme~(1.6)]{DeligneWeilI}.
The same holds on the direct factor $W^B$.

If $W^B$ were reducible over $\overline\Q_\ell$, the coordinates
of a generator of an invariant line would lie in some finite
coefficient extension. Let $\chi$ denote the character of that
line. It is unramified at the unramified places of $W^B$.
At the places above $\ell$, the first \`etale cohomology of
the smooth proper abelian variety is de Rham by the de Rham
comparison theorem \cite[Theorem~1.6]{ScholzeDeRham}.
The property passes to the labelled summand and the invariant line
\cite[Theorem~5.2.1(2), with $B=B_{\mathrm{dR}}$]{BrinonConrad}.
Since $K_N$ is totally real, Theorem~\ref{thm:input-rankone-global}
writes $\chi$ as a finite-order character times an integral power
of the cyclotomic character. In that theorem, the algebraic Hecke
character has exponents $n_\sigma$ at the real embeddings and its
algebraic part has finite image on the totally positive units.
Dirichlet's unit theorem forces $(n_\sigma)_\sigma$ to be parallel,
so the algebraic part is a power of the norm.
If $\chi=\nu\eps_\ell^n$ with $\nu$ of finite order, its value on
geometric Frobenius at a good place has complex absolute value
$(\Nm\mathfrak q)^{-n}$. This value cannot equal
$(\Nm\mathfrak q)^{1/2}$, since $\Nm\mathfrak q>1$ and $n$ is an
integer. Thus $W^B$ has no invariant line over
$\overline\Q_\ell$. A line in its dual would give a
one-dimensional quotient of $W^B$, whose kernel would be an
invariant line. Hence $V^B$ is absolutely irreducible as well.
\end{proof}

\begin{lemma}\label{lem:Euler-trace-direct}
Let $\mathfrak P\nmid N$ be a good prime of $F_N$ with residue field $\F_q$, let $t=\overline\xi\in\F_q\setminus\{0,1\}$, and let $A=A_{\mathfrak P,m}$ be the order-$N$ character corresponding to the label $m$.  For every coefficient prime $\lambda$ whose residue characteristic differs from that of $\mathfrak P$, one has
\begin{equation}\label{eq:integral-Euler-trace}
\Tr W^B_{N,m,\xi,\lambda}(\Frob_{\mathfrak P}^{\geom})
=-\sum_{\substack{x\in\F_q\\x\ne1}}
 A\!\left(\frac{x(1-tx)}{1-x}\right).
\end{equation}
The right-hand side equals the normalized sum
\eqref{eq:gprv-specialized-sum}.
\end{lemma}

\begin{proof}
By \cref{lem:labelled-graph}, the labelled quotient realization is
identified over $G_{F_N}$ with the $m$th Euler eigenspace. On
the complement of the four branch points, the $m$th
eigensheaf of the Kummer cover is the rank-one sheaf attached
to the function
\[
R_t(x)=\frac{x(1-tx)}{1-x}.
\]
The orders $1,-1,1,-1$ give nontrivial local characters
$\zeta\mapsto\zeta^{\pm m}$ at all four points. Equivalently,
at a branch point the pushforward to the $x$-line has one
geometric point in its fibre, on which the deck group acts
trivially, so its $m$th eigensheaf has zero stalk there.
This gives the compactly supported degree-one cohomology
description of the summand. We compute its trace by applying
the fixed-point formula to
$\sigma_\zeta\circ F_q$ for each $\zeta\in\mu_N$, where $F_q$
is the $q$-power Frobenius endomorphism on the reduction
\cite[Theorem~25.1]{MilneEtale}, \cite[Theorem~7.4]{GPRV}.
Every fixed point is simple because the composition has
zero differential.
Above an unramified $x\in\F_q$, a point is fixed exactly when
\[
U^{q-1}=\zeta^{-1}=R_t(x)^{(q-1)/N}.
\]
The last equality follows from $U^N=R_t(x)$ and $N\mid(q-1)$.
It determines a unique $\zeta$. For that $\zeta$, all $N$
points above $x$ are fixed, and their total projector weight
is $\zeta^{-m}=\chi_{\mathfrak P}(R_t(x))^m=A(R_t(x))$.
At a branch point there is exactly one point above $x$ and
it is fixed for every $\zeta$. Its total weight is
$N^{-1}\sum_\zeta\zeta^{-m}=0$. The deck transformations act
trivially on $H^0$ and $H^2$, so the same projector kills
these groups. The alternating trace in the fixed-point
formula is therefore the negative of the trace in degree one.
The terms at $x=0,t^{-1}$ are zero by the extension of $A$ to
$0$, while the poles $1,\infty$ are omitted from the sum.
This proves \eqref{eq:integral-Euler-trace}.

To compare the integral character sum with
\eqref{eq:gprv-specialized-sum}, define for every
$t\in\F_q^\times$
\[
S_A(t)=-\sum_{x\ne1}A(R_t(x)).
\]
For a multiplicative character $\psi$ of $\F_q^\times$, extended by $0$ at $0$, we fix the multiplicative Fourier convention
\[
\widehat S_A(\psi)
:=\sum_{t\in\F_q^\times}S_A(t)\overline\psi(t),
\qquad
S_A(t)=\frac1{q-1}\sum_{\psi}\widehat S_A(\psi)\psi(t).
\]
For $x\ne0,1$, put $y=tx$ in the sum defining
$\widehat S_A(\psi)$. The identity
$\overline\psi(y/x)=\overline\psi(y)\psi(x)$ gives
\[
\widehat S_A(\psi)
=-\sum_{x\ne0,1}(A\psi)(x)A^{-1}(1-x)
          \sum_{y\ne0}\overline\psi(y)A(1-y).
\]
The omitted terms vanish by the convention at zero. Hence
\[
\widehat S_A(\psi)
=-J(A\psi,A^{-1})J(\overline\psi,A).
\]
Here $J(B,C)=\sum_xB(x)C(1-x)$.
The order of $A(-1)$ divides both $2$ and $N$, so $A(-1)=1$.
Also $A^2$ is nontrivial since $N>1$ is odd.
For $\psi\notin\{\varepsilon,A,A^{-1}\}$, the two Jacobi
products are $\psi$ and $A\overline\psi$, both nontrivial.
The Gauss--Jacobi formula \cite[equation~(3.4)]{McCarthyFF} gives
\[
\widehat S_A(\psi)
=-\frac{g(A\psi)g(A^{-1})g(\overline\psi)g(A)}
        {g(\psi)g(A\overline\psi)}.
\]
Using the reflection formula
$g(\chi)g(\chi^{-1})=\chi(-1)q$ for $\chi\ne\varepsilon$
\cite[equation~(3.3)]{McCarthyFF}, the reciprocal of the
denominator is
$g(\overline\psi)g(A^{-1}\psi)/q^2$, since
$\psi(-1)(A\overline\psi)(-1)=A(-1)=1$. With
$g(A)g(A^{-1})=q$ this gives
\[
\widehat S_A(\psi)
=-\frac{g(A\psi)g(A^{-1}\psi)g(\overline\psi)^2}
        {g(A)g(A^{-1})}.
\]
For the exceptional characters, \cite[equation~(3.4)]{McCarthyFF}
gives $J(A,A^{-1})=J(A^{-1},A)=-1$. Also
$J(\varepsilon,B)=\sum_{x\ne0}B(1-x)=-1$ for nontrivial $B$,
because the full sum of $B$ is zero. Hence
\begin{align*}
\widehat S_A(\varepsilon)
  &=-J(A,A^{-1})J(\varepsilon,A)=-1,\\
\widehat S_A(A)
  &=-J(A^2,A^{-1})J(A^{-1},A)
    =\frac{g(A^2)g(A^{-1})}{g(A)},\\
\widehat S_A(A^{-1})
  &=-J(\varepsilon,A^{-1})J(A,A)
    =\frac{g(A)^2}{g(A^2)}.
\end{align*}
In the same order, the proposed Gauss expression gives
$-g(\varepsilon)^2=-1$,
$g(A^2)g(A^{-1})^2/q$, and $g(A^{-2})g(A)^2/q$.
These are the displayed values by $g(A)g(A^{-1})=q$ and
$g(A^2)g(A^{-2})=q$. The latter identity applies because
$A^2$ is nontrivial and $A^2(-1)=1$.

Fourier inversion therefore yields
\[
S_A(t)
=-\frac1{q-1}\sum_{\psi}
\frac{g(A\psi)g(A^{-1}\psi)g(\overline\psi)^2}
     {g(A)g(A^{-1})}\,\psi(t).
\]
Writing $\psi=\omega^j$ gives \eqref{eq:gprv-specialized-sum}.
For prime denominators, see also \cite[Lemma~2.5]{TripathiPrime}.
\end{proof}

\begin{lemma}\label{lem:odd-N-correction}
For the shifted parameters of \eqref{eq:shifted-parameters},
the Jacobi motive and the cyclotomic factor in
\cite[Definition~8.11]{GPRV} have trivial $\lambda$-adic
realizations over $F_N$ for every coefficient prime $\lambda$.
\end{lemma}
\begin{proof}
By \cite[Lemma~9.3]{GPRV}, the Jacobi factor at a prime
$\mathfrak P\nmid N$ of $F_N$ is $(\Nm\mathfrak P)^\delta$,
where $\delta=1$ if both $a_{\mathrm{HG}}$ and $c$ are
nonintegral, and $\delta=0$ otherwise. Here $c=0$, so the
Jacobi character takes the value $1$ at all such Frobenius
elements away from the coefficient characteristic. By Chebotarev
the character is trivial on $G_{F_N}$.
By \cite[Definition~8.8]{GPRV}, $\varkappa_N$ is the
character of $\Q(\zeta_{2N})/F_N$. For compatible choices of
roots of unity, $\zeta_{2N}=-\zeta_N^{(N+1)/2}$ since $N$ is
odd, so $\Q(\zeta_{2N})=F_N$. The exponent in
Definition~8.11 is $(d-b)N=(0+m/N)N=m$. Thus the second
factor is $\varkappa_N^{(d-b)N}=\varkappa_N^m=1$.
\end{proof}

\begin{proposition}\label{prop:B-GPRV}
Fix a nonsingular rational specialization $\xi$.  Let $V^B_{N,m,\xi}$ be the $m$-labelled rank-two covariant factor of $V_p(B_{N,\xi})$ and put $W^B_{N,m,\xi}=(V^B_{N,m,\xi})^\vee$.  Then, after a finite coefficient extension,
\begin{equation}\label{eq:B-GPRV-restriction}
\rho^{\eff}_{N,m,\xi,\lambda}
\simeq
\left.W^B_{N,m,\xi,\lambda}\right|_{G_{F_N}}
\end{equation}
for every coefficient prime $\lambda$.
At each good prime $\mathfrak P$ of $F_N$ away from the residue
characteristic of $\lambda$, the common geometric-Frobenius
polynomial is
\[
X^2-\mathcal F_{\mathfrak P}(HD_{N,m};\xi)X+\Nm\mathfrak P.
\]

Let $\{\rho^{\effK}_{N,m,\xi,\lambda}\}_\lambda$
be any compatible-system $K_N$-descent. After extending scalars
to a common coefficient field, there is an exponent $e\in\{0,1\}$
such that
\begin{equation}\label{eq:B-GPRV-comparison}
\rho^{\effK}_{N,m,\xi,\lambda}
\simeq
\delta_N^e\otimes W^B_{N,m,\xi,\lambda}
\end{equation}
for every $\lambda$, where $\delta_N$ is the quadratic compatible character of $F_N/K_N$.
\end{proposition}

\begin{proof}
The effective realization in \cite[Definition~8.11, equation~(67)]{GPRV}
is the primitive Euler eigenspace tensored by an inverse Jacobi
character and a cyclotomic correction. Lemma~\ref{lem:odd-N-correction}
proves that both characters are trivial over $F_N$ for the
parameters of \eqref{eq:shifted-parameters}. The Euler eigenspace
is a direct summand after extending coefficients to contain
$\mu_N$. Since the first cohomology of the curve is dual to
the rational Tate module of its Jacobian, Faltings's semisimplicity
theorem \cite[\S1, (a)]{Faltings} applies to this summand.

Fix a coefficient prime $\lambda$. At a good prime $\mathfrak P$
of $F_N$ of residue characteristic different from that of
$\lambda$, Lemmas~\ref{lem:labelled-graph} and
\ref{lem:Euler-trace-direct} give the trace of geometric Frobenius
on $W^B$ as \eqref{eq:gprv-specialized-sum}.
Theorem~\ref{thm:input-gprv}(G2) gives the same trace on the
effective system, with the convention of
Lemma~\ref{lem:GPRV-frob-convention}. The first part of the
proof of Lemma~\ref{lem:input-index-two}, applied to the
absolutely irreducible representation of
Lemma~\ref{lem:B-irreducible}, shows that its restriction to
$G_{F_N}$ is semisimple.
The characteristic-zero trace assertion of
Theorem~\ref{thm:input-CBN} proves \eqref{eq:B-GPRV-restriction}.

By the polarization in Lemma~\ref{lem:B-det}, the determinant
of $W^B$ is $\eps_\ell^{-1}$, where $\ell$ is the residue
characteristic of $\lambda$.  This character takes the value
$\Nm\mathfrak P$ on geometric Frobenius.  The trace is
$\mathcal F_{\mathfrak P}(HD_{N,m};\xi)$ by
Proposition~\ref{prop:normalization}.  The isomorphism
\eqref{eq:B-GPRV-restriction} thus gives the stated polynomial
for both realizations over $F_N$.

If the restriction of $W^B$ to $G_{F_N}$ is irreducible, so
is any descent having this restriction. If it is reducible,
the proof of Lemma~\ref{lem:input-index-two} expresses it as
two distinct characters exchanged by $G_{K_N}\setminus G_{F_N}$.
A $G_{K_N}$-stable line in a descent would then restrict to
a character fixed by conjugation, whereas neither constituent
is fixed. In either case the descent is absolutely irreducible.
Thus Lemma~\ref{lem:input-index-two} gives at a coefficient
prime $\lambda_0$
\[
\rho^{\effK}_{N,m,\xi,\lambda_0}
\simeq\delta_N^e\otimes W^B_{N,m,\xi,\lambda_0}
\]
for some $e\in\{0,1\}$.

For compatibility over $K_N$, take a number field $E$ containing
the coefficient field of the descent and the eigenvalues of
$T$ from Proposition~\ref{prop:RM-algebraic}. Use the fixed embeddings
for label $m$. Write $t_i=\zeta_N^i+\zeta_N^{-i}$, where $i$
runs through primitive labels modulo sign, and put
\[
P_m(X)=\prod_{[i]\ne[m]}\frac{X-t_i}{t_m-t_i}.
\]
The factors give $P_m(t_m)=1$ and $P_m(t_i)=0$ for $[i]\ne[m]$,
so $P_m(T^*)$ projects $H^1(B_{N,\xi})$ onto the labelled factor.
At a prime $\mathfrak q$ of good reduction, an integer multiple
of $T$ extends to the N\'eron model by its mapping property
\cite[Chapter~1, \S2]{NeronModels}. The reduced endomorphism
is defined over the residue field and so commutes with the
Frobenius endomorphism $\Phi_{\mathfrak q}$. The
characteristic polynomial of each integral endomorphism
$(\Phi_{\mathfrak q}^{\,j})(nT)^i$ is independent of the
coefficient prime away from the residue characteristic
\cite[Chapter~I, Proposition~10.20]{MilneAV}.
Taking its trace and dividing by $n^i$ gives the same
independence for $(\Phi_{\mathfrak q}^{\,j}T^i)^*$ on $H^1$.
Writing $P_m(X)=\sum_i b_i X^i$, the trace on the labelled
factor is the sum of these traces with coefficients $b_i$.
For $j=1,2$ the two resulting numbers are $\Tr F$ and
$\Tr(F^2)$, where $F$ is the labelled geometric Frobenius.
The identity $2\det F=(\Tr F)^2-\Tr(F^2)$ determines its
quadratic characteristic polynomial over $E$.

For any coefficient prime $\lambda$ of $E$, compare the Frobenius
polynomials outside the common finite exceptional set and away
from the residue characteristics of $\lambda$ and $\lambda_0$.
At $\lambda_0$ those of the descent and $\delta_N^e\otimes W^B$
agree. By compatibility they agree at $\lambda$ as well.
Chebotarev and Brauer--Nesbitt
(Theorem~\ref{thm:input-CBN}) give
\eqref{eq:B-GPRV-comparison} with this same $e$.
\end{proof}

\begin{remark}[Canonicity of the descent]\label{rem:descent-choice}
In \eqref{eq:B-GPRV-comparison} the exponent is common to the
entire compatible system. Modulo $p$ one has
$\overline\delta_N=\overline\eps_p|_{G_{K_N}}$ of order two.
Twisting the pair $\{\mathbf1,\bar\delta_N\}$ by $\bar\delta_N$
interchanges the summands. Thus Theorem~\ref{thm:intro-residual}
holds for either $K_N$-descent.
In characteristic zero the possible descents are $W^B$ and
$\delta_N\otimes W^B$, which may be isomorphic in the self-twist
case. Automorphy of either gives automorphy of its twist.
Both systems have the same restriction to $G_{F_N}$, hence the
same finite-field trace identity there.
\end{remark}

\subsection{Residual Galois representations}\label{sec:residual}

We compute the residual representation on the quotient
realization of \cref{prop:B-GPRV} and compare it with the
prime-denominator representation after semisimplification.

\subsubsection{Polarization and the determinant}

\begin{lemma}\label{lem:B-det}
The $K_N$-isogeny class $B_{N,\xi}$ admits a representative with a $K_N$-rational polarization whose Rosati involution fixes its real multiplication field.  For every coefficient prime $\lambda\mid\ell$ and every primitive label $m$,
\[
\det V^B_{N,m,\xi,\lambda}=\eps_\ell,
\qquad
\det W^B_{N,m,\xi,\lambda}=\eps_\ell^{-1}.
\]
In particular, complex conjugation has determinant $-1$ on either realization.
\end{lemma}

\begin{proof}
The deck transformation $\sigma$ is induced by an automorphism of
the curve, which preserves the canonical polarization of its
Jacobian. For a polarization-preserving automorphism the defining
identity of the Rosati adjoint is $\sigma^\dagger\sigma=1$
\cite[Chapter~I, \S14]{MilneAV}. Consequently
$T=\sigma+\sigma^{-1}$ is self-adjoint.
For the quotient map $q:\mathcal C_{N,\xi}\to\mathcal D^-_{N,\xi}$,
the correspondence $q_*\sigma q^*$ pulls back to
$\sigma+\sigma^{-1}$ on the invariant subspace.
Pullback and pushforward for a map of curves are adjoint
for the canonical polarizations. Thus the adjoint of this
correspondence is $q_*\sigma^{-1}q^*$. The relation
$\iota_{-1}\sigma\iota_{-1}^{-1}=\sigma^{-1}$ and
$q\circ\iota_{-1}=q$ identify the two correspondences.

Since $\sigma$ has finite order, $T$ is semisimple in characteristic
zero. Its eigenvalues on the deck-character spaces are
\[
\zeta_N^u+\zeta_N^{-u}.
\]
The primitive eigenvalues, with $u\in(\Z/N\Z)^\times/\{\pm1\}$,
form a Galois-stable set disjoint from those of lower conductor.
Applying the Chinese remainder theorem to the irreducible factors
of the minimal polynomial of $T$ gives a rational idempotent in
$\Q[T]$,
\[
e_N(T)^2=e_N(T)
\]
whose image is the primitive factor $B_{N,\xi}$ up to $K_N$-isogeny.
Both $T$ and $e_N(T)$ are defined over $K_N$. For a positive integer
$n$ clearing denominators, take $\operatorname{im}(n e_N(T))$ as
the representative of $B_{N,\xi}$. Restriction of the canonical
polarization gives a nondegenerate $K_N$-rational polarization
there. Since $T$ and its polynomials are self-adjoint, this holds
for $e_N(T)$, and the induced Rosati involution fixes the real
multiplication field.

Let $\langle\ ,\ \rangle$ be the Weil pairing on $V_\ell(B_{N,\xi})$
from this polarization \cite[Chapter~I, \S13]{MilneAV}.
For vectors $x,y$ in coefficient eigenspaces of $T$ with
eigenvalues $t_i,t_j$, self-adjointness gives
$t_i\langle x,y\rangle=\langle Tx,y\rangle
=\langle x,Ty\rangle=t_j\langle x,y\rangle$.
If $t_i\ne t_j$, their pairing is zero. Nondegeneracy on the
full Tate module then implies nondegeneracy on each eigenspace.
The resulting alternating pairing induces a Galois-equivariant
isomorphism $\bigwedge^2 V^B_{N,m,\xi,\lambda}\simeq
E_\lambda(1)$ after extending coefficients. This identifies
its determinant with $\eps_\ell$. The dual determinant is
$\eps_\ell^{-1}$, and complex conjugation acts by $-1$ on
both since it inverts the roots of unity.
\end{proof}

\subsubsection{An integral Euler trace and its reduction}

\begin{proposition}\label{prop:direct-residual}
For every
$\xi\in\Q\setminus\{0,1\}$ one has
\begin{equation}\label{eq:direct-residual}
\overline W^{B,\ssr}_{N,m,\xi}
\simeq\mathbf1\oplus\bar\delta_N,
\qquad
\overline V^{B,\ssr}_{N,m,\xi}
\simeq\mathbf1\oplus\bar\delta_N,
\quad \bar\delta_N=\overline\eps_p|_{G_{K_N}}.
\end{equation}
Reduction is at the coefficient prime above $p$, followed by
semisimplification and, if necessary, extension of the residue field.
\end{proposition}

\begin{proof}
Choose a finite $p$-adic coefficient field for $W^B$ and a
$G_{K_N}$-stable lattice. The valuation-ring span of
the translates of a basis is bounded by compactness of
the Galois image. It contains the original basis and is
stable under Galois, so it is a lattice. Trace and determinant of
the reduced representation are obtained by reducing the
trace and determinant on the lattice.

Let $\mathfrak P$ be a good prime of $F_N$ not above $p$, write $q=\Nm\mathfrak P$, and put $t=\overline\xi$.  By Lemma~\ref{lem:Euler-trace-direct},
\begin{equation*}
\Tr W^B_{N,m,\xi}(\Frob_{\mathfrak P}^{\geom})
=-\sum_{\substack{x\in\F_q\\x\ne1}}
 \chi^m\!\left(\frac{x(1-tx)}{1-x}\right),
\end{equation*}
where $\chi$ is the order-$N$ character compatible with $\mathfrak P$.

At a coefficient prime above $p$, each $p$-power root of unity
reduces to $1$. With the pole $x=1$ and the two zeros $x=0,t^{-1}$
omitted, \eqref{eq:integral-Euler-trace} has exactly $q-3$ nonzero
terms. Since $N\mid q-1$, one has $q\equiv1\pmod p$. The residual
trace is therefore
\[
-(q-3)\equiv-(1-3)=2\pmod p.
\]
By \cref{lem:B-det}, the determinant restricts to $1$ modulo $p$ on
$G_{F_N}$, because $F_N$ contains $\mu_p$. Hence the residual
characteristic polynomial is $(X-1)^2$ at every such Frobenius.
Only finitely many primes are omitted, so Chebotarev and
Brauer--Nesbitt in Theorem~\ref{thm:input-CBN} give
\[
\left(\overline W^B_{N,m,\xi}|_{G_{F_N}}\right)^{\ssr}
\simeq\mathbf1\oplus\mathbf1.
\]

Let $S$ be a simple constituent of the $G_{K_N}$-representation
$\overline W^{B,\ssr}_{N,m,\xi}$. Restriction to $G_{F_N}$ is
exact, so the composition factors of $S|_{G_{F_N}}$ are
among those of $\overline W^B|_{G_{F_N}}$ and are all trivial.
The first nonzero submodule in a composition series for
$S|_{G_{F_N}}$ is then a trivial line. In particular,
\[
S^{G_{F_N}}\ne0.
\]
Since $G_{F_N}$ is normal, for $h\in G_{F_N}$ and
$g\in G_{K_N}$ one has $h(gv)=g(g^{-1}hg)v=gv$ whenever
$v\in S^{G_{F_N}}$. Thus $S^{G_{F_N}}$ is $G_{K_N}$-stable
and simplicity gives $S^{G_{F_N}}=S$. The residual
semisimplification factors through $\Gal(F_N/K_N)$.
Because $p$ is odd, the nontrivial element of this quotient
is diagonalizable with eigenvalues in $\{1,-1\}$. Its
determinant is $-1$ by \cref{lem:B-det}, so one eigenvalue is
$1$ and the other is $-1$. This gives the characters $\mathbf1$
and $\bar\delta_N$.
When $\DO_{N,m}(\xi)$ holds, the $D_v$-stable quotient determines
the local ordering used in \cref{prop:DO,prop:SWcheck}.

The field $F_N$ contains $\zeta_p$, while the totally real
field $K_N$ does not contain the nonreal primitive $p$th
root $\zeta_p$. As $[F_N:K_N]=2$, this forces
$K_N(\zeta_p)=F_N$. The kernel of
$\overline\eps_p|_{G_{K_N}}$ fixes exactly $K_N(\zeta_p)$,
so this character is $\bar\delta_N$. Its inverse is itself.
The dual of the cohomological representation has the same
two residual characters because both $\mathbf1$ and
$\bar\delta_N$ are self-inverse.
\end{proof}

\begin{remark}[Prime level]\label{rem:prime-level-twists}
At $a=1$, Proposition~\ref{prop:direct-residual} gives the prime-level
residual statement directly on the quotient for every nonsingular
rational specialization.
\end{remark}

\begin{remark}[Direct residual comparison between denominators]\label{rem:lowering}
Let $a\ge2$ and let $m_0\in\{1,\ldots,p-1\}$ be congruent to $m$ modulo $p$.  Theorem~\ref{thm:intro-residual} at denominators $p^a$ and $p$ gives, after restriction to $G_{K_{p^a}}$,
\[
\overline\rho^{\effK,\ssr}_{p^a,m,\xi,p}
\simeq
\left.\overline\rho^{\mathrm{eff},K_p,\ssr}_{p,m_0,\xi,p}\right|_{G_{K_{p^a}}},
\]
since both sides have semisimplification $\mathbf1\oplus\bar\delta_{p^a}$
on $G_{K_{p^a}}$. The isomorphism concerns these semisimplifications.
The rational parameters themselves satisfy, for $a\ge2$,
\[
 v_p\!\left(\frac{m}{p^a}-\frac{m_0}{p}\right)=-a,
\]
because $m-p^{a-1}m_0$ is a $p$-adic unit.
\end{remark}

\goodbreak
\begin{lemma}\label{lem:ratio-field}
For every $a\ge1$,
\begin{equation}\label{eq:ratio-field}
K_{p^a}(\zeta_p)=F_{p^a}.
\end{equation}
The restriction of $\overline\eps_p$ to $G_{K_{p^a}}$ has order two, and
its restriction to the unique decomposition group above $p$ also has order two.
\end{lemma}

\begin{proof}
The field identity was proved in \cref{prop:direct-residual}.
By Lemma~\ref{lem:cyclotomic-local-facts}, the local degrees
over $\Q_p$ of the completions of $F_{p^a}$ and $K_{p^a}$
are $\varphi(p^a)$ and $\varphi(p^a)/2$, respectively. Their
ratio is $2$. Hence the decomposition group maps onto the
quadratic quotient $\Gal(F_{p^a}/K_{p^a})$, and the residual
cyclotomic character has order two on that decomposition group.
\end{proof}

\begin{proof}[Proof of \cref{thm:intro-residual}]
Proposition~\ref{prop:direct-residual} gives the decomposition on the
quotient descent. For every other descent, the quadratic twist in
Proposition~\ref{prop:B-GPRV} merely exchanges the two residual
characters, as in Remark~\ref{rem:descent-choice}.
Lemma~\ref{lem:ratio-field} identifies their ratio field.
\end{proof}

\section{Deep-cusp reduction and ordinarity}\label{sec:deep-cusp}

The clusters of the branch polynomial in \eqref{eq:Dickson-curve}
give potentially totally toric reduction under the depth bounds
of \cref{thm:intro-finitefield}. The toric filtration then gives a
weight-zero quotient on each labelled summand.

\subsection{Cyclotomic centres and their separations}

Fix $N=p^a$ and write $\zeta=\zeta_N$.  For $1\le j\le (N-1)/2$ put
\[
c_j^-=-\left(\zeta^j+\zeta^{-j}\right),
\qquad
c_j^+=\zeta^j+\zeta^{-j}.
\]
For odd $N$, equation \eqref{eq:Dickson-def} gives
$\mathscr D_N(u+u^{-1})\mp 2=(u^N\mp1)^2/u^N$.
At $u=\pm1$, the change of variable $u\mapsto u+u^{-1}$
has ramification index two, so the corresponding root in $Z$
is simple. At every other solution of $u^N=\pm1$ that change
of variable is unramified, giving double roots.
Pairing $u$ with $u^{-1}$ and using monicity yields
\begin{align}
\mathscr D_N(Z)+2
&=(Z+2)\prod_{j=1}^{(N-1)/2}(Z-c_j^-)^2,\label{eq:Dplus-factor}\\
\mathscr D_N(Z)-2
&=(Z-2)\prod_{j=1}^{(N-1)/2}(Z-c_j^+)^2.\label{eq:Dminus-factor}
\end{align}

\begin{lemma}\label{lem:center-bounds}
Let
\[
b_p=\frac{2}{p-1}.
\]
For either sign set
\[
e_j=v_p(c_j^-+2)=v_p(c_j^+-2)
=2v_p(1-\zeta^j).
\]
Then
\[
0<e_j\le b_p.
\]
If $j\ne k$, then
\begin{equation}\label{eq:center-distance}
v_p(c_j^\pm-c_k^\pm)
=v_p(1-\zeta^{j-k})+v_p(1-\zeta^{j+k})
\le b_p.
\end{equation}
\end{lemma}

\begin{proof}
If $j=p^b j_0$ with $p\nmid j_0$, then $\zeta^j$ has order $p^{a-b}$ and Lemma~\ref{lem:cyclotomic-local-facts} gives
\[
v_p(1-\zeta^j)=\frac{1}{p^{a-b-1}(p-1)}\le\frac1{p-1}.
\]
The identity
\[
2-\zeta^j-\zeta^{-j}=(1-\zeta^j)(1-\zeta^{-j})
\]
gives the first assertion because $1-\zeta^{-j}
=-\zeta^{-j}(1-\zeta^j)$ and roots of unity are units.
For distinct centres modulo the identification $j\sim-j$,
\[
(\zeta^j+\zeta^{-j})-(\zeta^k+\zeta^{-k})
=(\zeta^j-\zeta^k)(1-\zeta^{-j-k}),
\]
and $\zeta^j-\zeta^k=\zeta^k(\zeta^{j-k}-1)$. Neither exponent
$j-k$ nor $j+k$ is divisible by $N$ in the stated index range.
The orders of the two corresponding roots of unity are therefore
positive powers of $p$, and each valuation is at most
$1/(p-1)$ by \eqref{eq:root-unity-valuation}.
\end{proof}

\goodbreak
\begin{lemma}\label{lem:quadratic-coeff}
Let $c=c_j^-$ and write
\[
\mathscr D_N(Z)+2=(Z-c)^2H_c^-(Z).
\]
Likewise, for $c=c_j^+$ write
\[
\mathscr D_N(Z)-2=(Z-c)^2H_c^+(Z).
\]
Then
\begin{equation}\label{eq:H-valuation}
v_p\bigl(H_c^\pm(c)\bigr)=2a-e_j.
\end{equation}
\end{lemma}

\begin{proof}
Write $c=u+u^{-1}$ with $u=-\zeta^j$ at $c_j^-$ and
$u=\zeta^j$ at $c_j^+$. Then $u^N=\pm1$ and
$\mathscr D_N'(c)=0$. Differentiating \eqref{eq:Dickson-def}
twice gives, at $u$,
\[
\mathscr D_N''(c)(1-u^{-2})^2
=N(N-1)u^{N-2}+N(N+1)u^{-N-2}
=2N^2u^N/u^2.
\]
Since $u^2(1-u^{-2})^2=(u-u^{-1})^2=c^2-4$, we obtain
\[
\mathscr D_N''(c)=\pm\frac{2N^2}{c^2-4}.
\]
Since $H_c^\pm(c)=\mathscr D_N''(c)/2$, it suffices to find
$v_p(c^2-4)$. For $c=c_j^-$ one has $v_p(c+2)=e_j$ and
$v_p(c-2)=0$. For $c=c_j^+$ one has $v_p(c-2)=e_j$ and
$v_p(c+2)=0$. Thus in either case $v_p(c^2-4)=e_j$, and
\[
v_p(H_c^\pm(c))=v_p(N^2)-e_j=2a-e_j.
\]
\end{proof}

\subsection{\texorpdfstring{Deep-cusp reduction for $p\ge5$}{Deep-cusp reduction for p >= 5}}

Let
\[
k=v_p(\xi),
\qquad
Q_\xi(Z)=\mathscr D_N(Z)+2-4\xi.
\]

\begin{proposition}\label{prop:twin-splitting-zero}
Assume $p\ge5$ and $k\ge2a+1$.  For each $c_j^-$ there are exactly two roots $a_j^+,a_j^-$ of $Q_\xi$ in a disc centred at $c_j^-$, and
\begin{equation}\label{eq:twin-depth}
v_p(a_j^\pm-c_j^-)
=v_p(a_j^+-a_j^-)
=s_j:=\frac{k-2a+e_j}{2}>b_p.
\end{equation}
The remaining root $a_0$ of $Q_\xi$ satisfies
\begin{equation}\label{eq:simple-root-depth}
v_p(a_0+2)=k-2a\ge1>b_p.
\end{equation}
\end{proposition}

\begin{proof}
Fix $c=c_j^-$ and put $H=H_c^-$.  After a finite extension choose $\beta$ with
\[
\beta^2=\frac{4\xi}{H(c)}.
\]
By \cref{lem:quadratic-coeff},
\[
v_p(\beta)=\frac{k-2a+e_j}{2}.
\]
Since $k\ge2a+1$, $e_j>0$, and $p\ge5$,
\[
v_p(\beta)>\frac12\ge b_p.
\]
By \eqref{eq:Dplus-factor} and \cref{lem:center-bounds}, the zeros
$d$ of $H$ satisfy $v_p(c-d)\le b_p$. Hence each factor
$1+\beta X/(c-d)$ of $H(c+\beta X)/H(c)$ has integral coefficients
and reduces to $1$. The polynomial
\[
F_c(X):=\frac{Q_\xi(c+\beta X)}{4\xi}
=X^2\frac{H(c+\beta X)}{H(c)}-1
\]
is integral and satisfies
\[
F_c(X)\equiv X^2-1\pmod{\mathfrak m}.
\]
The derivative of $X^2-1$ is nonzero at both roots because
$p\ne2$. Theorem~\ref{thm:input-hensel} lifts each uniquely to
$X_\pm\equiv\pm1$. Any integral root over a finite extension
must reduce to one of these values and is the same unique
lift there. Hence
$a_j^\pm=c+\beta X_\pm$ are the two roots in the disc
$v_p(Z-c)\ge v_p(\beta)$. The difference $X_+-X_-$ is a unit,
which gives \eqref{eq:twin-depth}.

For the remaining simple root write
\[
G_-(Z)=\prod_{j=1}^{(N-1)/2}(Z-c_j^-),
\qquad
\mathscr D_N(Z)+2=(Z+2)G_-(Z)^2.
\]
The derivative identity
\[
\mathscr D_N'(U+U^{-1})
=N\frac{U^N-U^{-N}}{U-U^{-1}}
\]
has limit $N^2$ at $U=-1$: the derivatives of the numerator
and denominator of the fraction are $2N$ and $2$ there.
As $\mathscr D_N(Z)+2=(Z+2)G_-(Z)^2$, this gives
$G_-(-2)^2=N^2$. Put
\[
\gamma=\frac{4\xi}{G_-(-2)^2},
\qquad
v_p(\gamma)=k-2a\ge1.
\]
Each factor in the ratio of the two values of $G_-$ is
$1+\gamma X/(-2-c_j^-)$, with $v_p(\gamma)>e_j$ by
\cref{lem:center-bounds}. Therefore
\[
\frac{G_-(-2+\gamma X)}{G_-(-2)}\equiv1\pmod{\mathfrak m}.
\]
After substituting $Z=-2+\gamma X$ and dividing by $4\xi$,
the expression is
$X(G_-(-2+\gamma X)/G_-(-2))^2-1$. Its reduction is $X-1$.
Theorem~\ref{thm:input-hensel} gives the unique root in the
rescaled disc, with $X\equiv1$. Thus $v_p(a_0+2)=v_p(\gamma)$.
The discs near the double centres are disjoint from each other
and from this disc because their depth is greater than $b_p$
and the centre differences have valuation at most $b_p$.
The resulting $2\cdot(N-1)/2+1=N$ roots exhaust $Q_\xi$.
\end{proof}

\begin{lemma}\label{lem:pair-cluster-parity}
Suppose a finite root set is partitioned into twin clusters of depth
strictly greater than $\delta$ and at most two singleton blocks.
If the difference of any two roots in distinct blocks has valuation
at most $\delta$, every cluster has at most two odd children.
\end{lemma}

\begin{proof}
Singleton clusters have no children. For the other clusters
use the depth of Definition~\ref{def:input-clusters}.
A cluster of depth $>\delta$ lies in one block, because
two roots in different blocks have difference of valuation
at most $\delta$. Such a cluster has at most two singleton
children. For a cluster of depth $\le\delta$, a disc of
that depth centred at any of its roots cuts out the cluster.
If it contains one root of a twin, it contains the other
because their difference has valuation $>\delta$. A singleton inside
such a twin cannot be a maximal proper subcluster, since
the whole twin is a proper subcluster of the parent. Thus
each child of this parent is a union of whole twins and
exceptional singleton roots. Any odd child contains one of
the exceptional roots. There are at most two such children,
since distinct children are disjoint.
\end{proof}

\begin{theorem}\label{thm:deep-toric}
Let $N=p^a$, $p\ge5$, and let $\xi\in\Q\setminus\{0,1\}$.  If
\begin{equation}\label{eq:deep-toric-condition}
v_p(\xi)\ge2a+1
\qquad\text{or}\qquad
v_p(1-\xi)\ge2a+1,
\end{equation}
then $\Jac(\mathcal D^-_{N,\xi})$ has potentially totally toric reduction at $p$.  Consequently the new real-cyclotomic factor $B_{N,\xi}$ has potentially totally toric reduction.
\end{theorem}

\begin{proof}
Assume first $v_p(\xi)=k\ge2a+1$.  By \cref{prop:twin-splitting-zero}, the $N$ roots of $Q_\xi$ consist of the isolated twins
\[
T_j=\{a_j^+,a_j^-\},
\qquad 1\le j\le\frac{N-1}{2},
\]
and the singleton $a_0$. The branch polynomial in
\eqref{eq:Dickson-curve} has the additional singleton $2$.
Its degree $N+1=2g+2$ accounts for all branch points.
For $j\ne j'$, the difference of a root in $T_j$ and a root
in $T_{j'}$ equals $c_j^--c_{j'}^-$ plus two terms of valuation
greater than $b_p$. Its valuation is therefore
$v_p(c_j^--c_{j'}^-)\le b_p$
by \cref{lem:center-bounds,prop:twin-splitting-zero}.
Also
\[
v_p(a_0-c_j^-)=v_p((-2)-c_j^-)=e_j\le b_p,
\]
since $v_p(a_0+2)>b_p$ and $v_p(c_j^-+2)=e_j\le b_p$.
As $v_p(a_j^\pm-c_j^-)>b_p$, it follows that
$v_p(a_0-a_j^\pm)=e_j$. Every root of $Q_\xi$ reduces to $-2$
because each $c_j^-$ reduces to $-2$ and all displacements
have positive valuation. Its difference from the fixed root
$2$ is therefore a unit. This proves the separation required in
\cref{lem:pair-cluster-parity}.

Now suppose $\xi_1=1-\xi$ satisfies $v_p(\xi_1)\ge2a+1$.  Then
\[
\mathscr D_N(Z)+2-4\xi
=\mathscr D_N(Z)-2+4\xi_1.
\]
For $c=c_j^+$ write $\mathscr D_N(Z)-2=(Z-c)^2H_c^+(Z)$ as in \cref{lem:quadratic-coeff}, and choose $\beta$ in a finite extension with
\[
\beta^2=-\frac{4\xi_1}{H_c^+(c)}.
\]
Then
\[
\frac{\mathscr D_N(c+\beta X)-2+4\xi_1}{4\xi_1}
=1-X^2\frac{H_c^+(c+\beta X)}{H_c^+(c)}
\equiv 1-X^2\pmod{\mathfrak m}.
\]
Every factor of the ratio in this expression is congruent
to $1$ because $v_p(\beta)=(v_p(\xi_1)-2a+e_j)/2>b_p$ and
all other centres have differences of valuation at most
$b_p$ from $c$. Hensel's lemma lifts $X=\pm1$ and their
difference is a unit. The resulting twin has depth $v_p(\beta)$.
For the simple root use the oddness of $\mathscr D_N$:
$\mathscr D_N(Z)-2+4\xi_1=-Q_{\xi_1}(-Z)$. The root $b_0$
is the negative of the simple root of $Q_{\xi_1}$ near $-2$,
whose valuation is computed in
\cref{prop:twin-splitting-zero}. Hence
\[
v_p(b_0-2)=v_p(\xi_1)-2a>b_p,
\]
so together with the fixed branch root $2$ it forms one further twin.  For every cyclotomic centre $c_j^+$,
\[
v_p(c_j^+-2)=e_j\le b_p,
\]
and the differences from $c_j^+$ to the two roots have valuations
greater than $b_p$. Thus the distance valuation from its twin to
$\{2,b_0\}$ is $e_j$. Between distinct cyclotomic twins, the
valuations are at most $b_p$ by the centre bounds. The partition
into twins again satisfies \cref{lem:pair-cluster-parity}.

Every cluster thus has at most two odd children. By
Theorem~\ref{thm:input-ddmm}(D2), $\Jac(\mathcal D^-_{N,\xi})$
has potentially totally toric reduction. Lemma~\ref{lem:toric-factor}
gives the same conclusion for its isogeny factor $B_{N,\xi}$.
\end{proof}

\begin{remark}[Depth bound]
For $p\ge5$, the uniform twin-separation estimate gives the sufficient
depth $2a+1$. At $a=1$ it gives depth three, in agreement with the
companion prime-level stable-model theorem. At $p=3$ and depth
$k=2a+1$, the order-$3$ centre has $e_j=1$ and $s_j=1=b_3$.
The strict separation required in \cref{prop:twin-splitting-zero}
therefore fails at this depth in the ternary case.
\end{remark}

\subsection{\texorpdfstring{Deep-cusp reduction for $N=3^a$, $a\ge2$}{Higher ternary deep-cusp reduction}}\label{sec:ternary}

Let $N=3^a$ with $a\ge2$, and normalize $v_3(3)=1$.
The case $N=3$ is discussed in \cref{rem:elliptic-three}.
Differences between distinct double centres have valuation at most
$2/3$. The difference from the unique order-$3$ centre to the
exceptional simple root, $-2$ at cusp $0$ and $2$ at cusp $1$,
has valuation $b_3=1$. The bound $k\ge2a+2$ suffices to make
every twin deeper than $1$.

\begin{lemma}\label{lem:ternary-centers}
Let $a\ge1$, $N=3^a$, and $\zeta=\zeta_N$.  For $1\le j\le(N-1)/2$ write
\[
c_j^-=-\bigl(\zeta^j+\zeta^{-j}\bigr),\quad
c_j^+=\zeta^j+\zeta^{-j},\quad
e_j=2v_3(1-\zeta^j).
\]
Then $0<e_j\le1$, and for all distinct $j,k$ one has
\[
v_3(c_j^\pm-c_k^\pm)
=v_3(1-\zeta^{j-k})+v_3(1-\zeta^{j+k})
\le\frac23\qquad(a\ge2).
\]
The equality $e_j=1$ holds only at the order-$3$ centre
$j=3^{a-1}$, where it is the valuation of the difference from the
exceptional point $-2$ for $c_j^-$ and $2$ for $c_j^+$.
At either cyclotomic double centre, if
$\mathscr D_N(Z)\pm2=(Z-c)^2H_c(Z)$, then
\[
v_3\bigl(H_c(c)\bigr)=2a-e_j.
\]
\end{lemma}
\begin{proof}
Write $j=3^bj_0$ with $3\nmid j_0$.  The order of $\zeta^j$ is $3^{a-b}$, so
$ v_3(1-\zeta^j)=1/(2\cdot3^{a-b-1}) $.  The formula for the centres and their differences is the product identity
proved in \cref{lem:center-bounds} for odd primes. For $a\ge2$,
if $3^{a-1}$ divided both $j-k$ and $j+k$, it would divide
$j$ and $k$. The interval $1\le j,k\le(3^a-1)/2$ contains only
one such index. Hence one valuation is at most $1/6$ and the
other at most $1/2$, giving $1/6+1/2=2/3$.
The equality $e_j=2v_3(1-\zeta^j)=1$ is equivalent to
$3^{a-1}\mid j$. For the quadratic coefficient, the identities
\[
(c^2-4)\mathscr D_N''(c)=\pm2N^2,
\qquad H_c(c)=\tfrac12\mathscr D_N''(c),
\]
give the valuation in \cref{lem:quadratic-coeff}, since the
other factor of $c^2-4$ is a $3$-adic unit.
\end{proof}

\goodbreak
\begin{remark}[The four cyclotomic centres at $N=9$]\label{rem:N9-centers}
Put $\zeta=\zeta_9$.  The complete list of double centres of
$\mathscr D_9(Z)+2$ and their distances from the exceptional centre
$-2$ is
\[
\begin{array}{c|c|c}
 j & c_j^-=-(\zeta^j+\zeta^{-j}) & v_3(c_j^-+2)\\\hline
 1 & -(\zeta+\zeta^{-1}) & \frac13\\
 2 & -(\zeta^2+\zeta^{-2}) & \frac13\\
 3 & -(\zeta^3+\zeta^{-3})=1 & 1\\
 4 & -(\zeta^4+\zeta^{-4}) & \frac13
\end{array}
\]
Indeed $c_j^-+2=-(\zeta^j-1)^2/\zeta^j$.
For the six unordered pairs of distinct centres one obtains
\[
\begin{array}{c|cccccc}
\{j,k\}&\{1,2\}&\{1,3\}&\{1,4\}&\{2,3\}&\{2,4\}&\{3,4\}\\\hline
v_3(c_j^--c_k^-)&\frac23&\frac13&\frac23&\frac13&\frac23&\frac13
\end{array}
\]
by $v_3(c_j^--c_k^-)=v_3(1-\zeta^{j-k})+v_3(1-\zeta^{j+k})$.
The unique order-three centre is $j=3$, with distance valuation
$1$ from the exceptional centre.
The same valuations hold at the other cusp after replacing
$c_j^-$ by $c_j^+$ and $-2$ by $2$.
\end{remark}

\begin{proposition}\label{prop:ternary-twins}
Assume the notation of \cref{lem:ternary-centers}.
\begin{enumerate}[label=\textup{(\alph*)}]
\item If $k=v_3(\xi)\ge2a+2$, the $N$ roots of
$Q_\xi(Z)=\mathscr D_N(Z)+2-4\xi$ consist of one simple root $a_0$ and $(N-1)/2$ pairs $\{a_j^+,a_j^-\}$, each centred at $c_j^-$.  Their depths satisfy
\[
v_3(a_j^\pm-c_j^-)
=v_3(a_j^+-a_j^-)
=s_j=\frac{k-2a+e_j}{2}>1,\qquad
v_3(a_0+2)=k-2a\ge2.
\]
The root $2$ of the full branch polynomial is a separate singleton.
\item If $k=v_3(1-\xi)\ge2a+2$, the $N$ roots of
$\mathscr D_N(Z)-2+4(1-\xi)$ consist of a simple root $b_0$ and $(N-1)/2$ pairs $\{b_j^+,b_j^-\}$ centred at $c_j^+$.  Their depths satisfy
\[
v_3(b_j^\pm-c_j^+)
=v_3(b_j^+-b_j^-)
=s_j=\frac{k-2a+e_j}{2}>1,\qquad
v_3(b_0-2)=k-2a\ge2.
\]
The simple root $b_0$ pairs with the fixed branch root $2$ to give a further isolated twin.
\end{enumerate}
In both cases every distance between elements of distinct designated blocks has valuation at most $1$.
\end{proposition}
\begin{proof}
At the cusp $0$, factor
\[
\mathscr D_N(Z)+2=(Z+2)\prod_j(Z-c_j^-)^2.
\]
Fix a double centre $c=c_j^-$ and write
$\mathscr D_N(Z)+2=(Z-c)^2H_c(Z)$.  Choose $\beta$ after a finite extension with $\beta^2=4\xi/H_c(c)$.  Then
\[
v_3(\beta)=s_j=\frac{k-2a+e_j}{2}\ge1+\frac{e_j}{2}>1.
\]
Every zero of $H_c$ is a distinct cyclotomic centre or the simple centre $-2$.  By \cref{lem:ternary-centers}, every centre-distance valuation is at most $1$.  Consequently the polynomial
\[
\frac{H_c(c+\beta X)}{H_c(c)}
=\prod_{d:\ H_c(d)=0}\left(1+\frac{\beta X}{c-d}\right)^{\!\operatorname{mult}_d H_c}
\]
has integral coefficients and reduces to $1$ for $X$ integral.  The equation for roots of $Q_\xi$ in this disc reduces to
\[
\frac{Q_\xi(c+\beta X)}{4\xi}
=X^2\frac{H_c(c+\beta X)}{H_c(c)}-1
\equiv X^2-1\pmod{\mathfrak m}.
\]
Theorem~\ref{thm:input-hensel} lifts the two simple roots of
$X^2-1$ to $X_\pm\equiv\pm1$. Each $X_\pm$ and their
difference are units, so the valuations of the two
displacements and their difference are $s_j$. The discs are
disjoint since $s_j>1$ and distinct centres have differences
of valuation at most $1$. This gives $N-1$ roots.

For the simple root, take $G_-$ as in the proof of
\cref{prop:twin-splitting-zero}, and put
$\gamma=4\xi/\mathscr D_N'(-2)=4\xi/N^2$.
Then $v_3(\gamma)=k-2a\ge2$. Since
$v_3(-2-c_j^-)\le1$, the quotient
$G_-(-2+\gamma X)/G_-(-2)$ reduces to $1$. Therefore
$Q_\xi(-2+\gamma X)/(4\xi)$ reduces to $X-1$. Its unique
lift reduces to $1$, giving the remaining root $a_0$ with
\[
v_3(a_0+2)=k-2a\ge2.
\]
Its difference from either root of the $j$th twin has valuation
$e_j$, because the difference $-2-c_j^-$ has that valuation
and both displacements have valuation greater than $1$.
All roots just obtained are congruent to $-2$ in the
residue field, so their differences from the fixed root $2$
are units. This proves (a).

At the cusp $1$ put $\xi_1=1-\xi$, so that
$Q_\xi=\mathscr D_N-2+4\xi_1$.  For each $c_j^+$, write
$\mathscr D_N(Z)-2=(Z-c_j^+)^2H_c(Z)$ and choose
$\beta^2=-4\xi_1/H_c(c)$. The valuation of $\beta$ is $s_j>1$
by Lemma~\ref{lem:ternary-centers}. The ratios
$H_c(c+\beta X)/H_c(c)$ reduce to $1$ by the same factor
test as at cusp $0$, since $v_3(c-d)\le1$ for every other
centre $d$. Consequently
$Q_\xi(c+\beta X)/(4\xi_1)$ reduces to $1-X^2$.
Hensel's lemma lifts its roots $\pm1$, giving a twin of
depth $s_j$ at each $c_j^+$. To find
the simple root near $2$, use $\mathscr D_N'(2)=N^2=3^{2a}$ to write
\[
\mathscr D_N(2+h)-2+4\xi_1
  =3^{2a}h+4\xi_1+\sum_{j\ge2}a_jh^j.
\]
The remaining zeros of $\mathscr D_N(Z)-2$ are the double centres $c_j^+$,
with $v_3(c_j^+-2)=e_j\le1$.  Thus the local factorization at $2$ is
\[
\mathscr D_N(2+h)-2=h\prod_j(2+h-c_j^+)^2.
\]
For $v_3(h)>1$, every factor $(2+h-c_j^+)/(2-c_j^+)$ is a $3$-adic
unit congruent to $1$ modulo the maximal ideal. The factor
multiplying $h$ has constant valuation $2a$ on the disc.
Set $\gamma_+=-4\xi_1/3^{2a}$ and substitute $h=\gamma_+X$.
Since $v_3(\gamma_+)=k-2a\ge2$, the normalized equation
$Q_\xi(2+\gamma_+X)/(4\xi_1)$ reduces to $1-X$. Hensel's
lemma gives a solution with $X\equiv1$, hence the unique
root $b_0$ in the rescaled disc has
\[
v_3(b_0-2)=k-2a\ge2.
\]
It forms a twin of depth $k-2a>1$ with the fixed root $2$.
Since $v_3(c_j^+-2)=e_j\le1$ and the displacements of the twin
roots from $c_j^+$ have valuation greater than $1$, the difference
of a root in the $j$th twin and a root in the distinguished pair
has valuation $e_j$. Together with the bounds for distinct
centres this proves (b) and the separation assertion.
\end{proof}

\begin{theorem}\label{thm:ternary-toric}
For $N=3^a$ with $a\ge2$ and $\xi\in\Q\setminus\{0,1\}$ satisfying \eqref{eq:ternary-cusp}, the Jacobian of the quotient curve
\[
\mathcal D^-_{N,\xi}:\qquad W^2=(Z-2)\bigl(\mathscr D_N(Z)+2-4\xi\bigr)
\]
has potentially totally toric reduction at $3$.  The primitive real-multiplication factor $B_{N,\xi}$ also has potentially totally toric reduction.
\end{theorem}
\begin{proof}
Since $a\ge2$, one has $g=(N-1)/2\ge4$ and
\cref{thm:input-ddmm} applies. The disjoint root sets from
\cref{prop:ternary-twins} give a separable polynomial of degree
$N+1=2g+2$, with all branch points finite. At cusp $0$ the branch
points are the $(N-1)/2$ twins and the singletons $2,a_0$. At cusp
$1$ there are $(N+1)/2$ twins, including $\{2,b_0\}$. In either
case the twin depths exceed $1$ and differences between roots in
distinct blocks have valuation at most $1$. By
\cref{lem:pair-cluster-parity}, each cluster has at most two odd
children. Theorem~\ref{thm:input-ddmm}(D2) gives potentially
totally toric Jacobian reduction. It passes to $B_{N,\xi}$ by
\cref{lem:toric-factor}.
\end{proof}

Appendix~\ref{app:ternary-NP} records exact Newton-polygon
calculations at the ternary boundary.

\subsection{Raynaud uniformization and local ordinarity}\label{sec:raynaud}

When the real-multiplication factor has potentially totally toric
reduction, its toric filtration supplies the local quotient for
Skinner--Wiles \cite[Theorem~A, \S4.5]{SkinnerWiles}.

\begin{lemma}\label{lem:toric-factor}
Let $L$ be a nonarchimedean local field and let $J/L$ be an abelian
variety with totally toric semistable reduction. An abelian
subquotient $B$ of $J$ up to isogeny has totally toric reduction
after a finite extension of $L$. Its torus splits over a further
finite extension.
\end{lemma}

\begin{proof}
By Theorem~\ref{thm:input-poincare-toric}, after finite extension there is an abelian variety $B'$ and an isogeny
\[
B\times B'\longrightarrow J.
\]
The semistable reduction theorem allows us to extend further
so that $B$ and $B'$ have semistable reduction
\cite[Expos\'e~IX, Th\'eor\`eme~3.6]{SGA7I}.
Toric rank $t(A)$ is the dimension of the torus
in the identity component of the N\'eron special fibre.
It is invariant under isogeny and additive under products
by Theorem~\ref{thm:input-poincare-toric}. Hence
\[
\dim J=t(J)=t(B)+t(B')
\le\dim B+\dim B'=\dim J,
\]
so $t(B)=\dim B$ and $t(B')=\dim B'$. In particular the
abelian part of the reduction of $B$ has dimension zero.
The torus splits over a finite residue-field extension,
which can be lifted to a finite unramified extension of the
local field.
\end{proof}

\goodbreak
\begin{corollary}[Toric reduction of the quotient factor]\label{cor:B-toric}
If the normalized Euler curve $\mathcal C_{N,\xi}$ becomes a Mumford curve after a finite extension of $K_{N,v}$, then $B_{N,\xi}$ has potentially totally toric reduction.
\end{corollary}

\begin{proof}
The Jacobian of a Mumford curve has split totally toric reduction
by Theorem~\ref{thm:input-raynaud}. Apply \cref{lem:toric-factor}
to the factor $B_{N,\xi}$ of $\Jac(\mathcal C_{N,\xi})$.
\end{proof}

\paragraph{The Raynaud exact sequence}

Let $K=K_{N,v}$ and $B=B_{N,\xi}$, and suppose $B$ has potentially
totally toric reduction. Choose a finite Galois extension $L/K$
over which the reduction is split totally toric.
Theorem~\ref{thm:input-raynaud} gives the canonical
$G_L$-equivariant sequence
\begin{equation}\label{eq:Raynaud}
0\longrightarrow X_*(T)\otimes_\Z\Q_p(1)
\longrightarrow V_p(B)
\longrightarrow Y\otimes_\Z\Q_p
\longrightarrow0,
\end{equation}
where $T/L$ is a split torus of dimension $d_N$ and $Y$ is a
period lattice of rank $d_N$. The action on $V_p(B)$ is restricted
to $G_L$. After enlarging $L$ if necessary, one has
$B_L^{\mathrm{an}}\simeq T_L^{\mathrm{an}}/Y$ with $Y$ a full,
discrete $L$-rational lattice. If $P\in B[p^n](\overline L)$
is represented by $t\in T(\overline L)$, then $t^{p^n}$ lies
in $Y$. Its class in $Y/p^nY$ is independent of the lift $t$.
Every class is obtained by choosing a $p^n$th root in $T$ of
a lattice element. A class is zero exactly when the lift can
be multiplied by a lattice element to lie in $T[p^n]$.
Since $Y$ is torsion-free, this gives the exact sequence
$0\to T[p^n]\to B[p^n]\to Y/p^nY\to0$. The transition maps
are surjective on the kernels and on the quotients. Taking
inverse limits and tensoring with $\Q_p$ gives
\eqref{eq:Raynaud}, using
$T_p(T)=X_*(T)\otimes_\Z\Z_p(1)$ for the split torus.
These constructions are equivariant and functorial in the
uniformization \cite[Expos\'e~IX, (14.2.2)]{SGA7I}.
Put
\[
Y_{\Q_p}=Y\otimes_\Z\Q_p.
\]

\begin{lemma}\label{lem:Raynaud-descent}
Sequence \eqref{eq:Raynaud} descends to a $G_K$-equivariant exact
sequence on $V_p(B)$. The action of $K_N$ by algebraic
endomorphisms of $B$ preserves the subspace and acts on the
quotient. On the quotient the action of $G_L$ has finite image
and becomes trivial over a further finite extension.
\end{lemma}

\begin{proof}
Enlarge $L$ to a finite Galois extension over which $T$ is split
and the period lattice is fixed. In \eqref{eq:Raynaud} the toric
subspace restricts to $\Q_p(1)^{d_N}$ and the quotient to
$\Q_p^{d_N}$. Write $V=V_p(B)$. After twisting by $\Q_p(-1)$,
the toric subspace is trivial on $G_L$ and the quotient
$\Q_p(-1)^{d_N}$ has zero $G_L$-invariants. Indeed the
degrees $[\Q_p(\mu_{p^n}):\Q_p]=p^{n-1}(p-1)$ are unbounded
by Lemma~\ref{lem:cyclotomic-local-facts}, whereas $L$ is finite.
Taking invariants in the twisted exact sequence therefore
identifies the toric subspace with
\[
V^t=(V(-1))^{G_L}\otimes\Q_p(1)\subset V.
\]
For $g\in G_K$, normality gives $g^{-1}G_Lg=G_L$, so $g$
preserves the invariant subspace in this formula. The
real-multiplication endomorphisms of $B$ are defined over
$K_N$ (Proposition~\ref{prop:RM-algebraic}), and hence act
on the Tate module by maps commuting with $G_K$. Those
maps preserve the same invariants and act on $V/V^t$.
The Galois action on this quotient factors
through $\Gal(L/K)$ because its restriction to $G_L$ is the
trivial period representation. If two possible fields $L$ are
used, the respective subspaces both embed in the corresponding
invariant subspace over their composite. They have the same
dimension $d_N$, so they coincide.
\end{proof}

\begin{lemma}\label{lem:Y-rankone}
If $B_{N,\xi}$ has potentially totally toric reduction, then
\[
\dim_{K_{N,v}}Y_{\Q_p}=1.
\]
\end{lemma}

\begin{proof}
For totally toric reduction,
\[
\dim_{\Q_p}Y_{\Q_p}
=\rank_\Z Y
=\dim B_{N,\xi}
=d_N.
\]
Since $p$ is totally ramified,
\[
d_N=[K_{N,v}:\Q_p].
\]
The field action on $V_p(B)$ preserves the filtration by
Lemma~\ref{lem:Raynaud-descent}. Its induced action on the
nonzero quotient is unital and is therefore faithful. Thus
$Y_{\Q_p}$ is a vector space over
$K_N\otimes_\Q\Q_p=K_{N,v}$, and
\[
\dim_{\Q_p}Y_{\Q_p}
=[K_{N,v}:\Q_p]\,\dim_{K_{N,v}}Y_{\Q_p}.
\]
Both $\dim_{\Q_p}Y_{\Q_p}$ and $[K_{N,v}:\Q_p]$ equal $d_N$,
so $\dim_{K_{N,v}}Y_{\Q_p}=1$. For each primitive embedding
$\iota_m:K_{N,v}\hookrightarrow\overline\Q_p$, scalar extension
along $\iota_m$ gives the one-dimensional quotient of the
corresponding labelled rank-two summand.
\end{proof}

\begin{lemma}\label{lem:Y-HT0}
The $G_K$-representation $Y_{\Q_p}$ has finite image. In
particular its inertia image is finite and it is de Rham with
all labelled Hodge--Tate weights zero.
\end{lemma}

\begin{proof}
By Lemma~\ref{lem:Raynaud-descent}, the quotient is trivial on
$G_L$ and the action therefore factors through the finite
group $\Gal(L/K)$. Over $L$ its de Rham module is
$L\otimes_{\Q_p}Y_{\Q_p}$ with filtration concentrated
in degree zero. Over $K$ the de Rham module is the
$\Gal(L/K)$-invariant subspace of that filtered space.
Galois descent recovers the same rank over $K$ and the
same degree-zero filtration after extension to $L$.
Thus the quotient is de Rham and all its labelled
Hodge--Tate weights are zero
\cite[\S6.3 and Proposition~2.4.6]{BrinonConrad}.
\end{proof}

\begin{proposition}\label{prop:DO}
If $B_{N,\xi}$ has potentially totally toric reduction at $v\mid p$, then
\[
\DO_{N,m}(\xi)
\]
holds for every label $m$ prime to $p$.  In particular, potential Mumford reduction of $\mathcal C_{N,\xi}$ implies $\DO_{N,m}(\xi)$.
\end{proposition}

\begin{proof}
By Lemma~\ref{lem:Raynaud-descent}, the map
$V_p(B)\to V_p(B)/V^t$ is $D_v$-equivariant and $K_{N,v}$-linear.
The quotient has dimension one over $K_{N,v}$ by
Lemma~\ref{lem:Y-rankone} and all labelled weights zero by
Lemma~\ref{lem:Y-HT0}. Extending scalars through $\iota_m$
carries the kernel, module, and quotient to the three terms
of \eqref{eq:DO-seq}, since extension of scalars over a field
is exact. This proves $\DO_{N,m}(\xi)$.
If the Euler curve has potential Mumford reduction,
\cref{cor:B-toric} supplies the potential total toricity of
$B_{N,\xi}$ required for the same argument.
\end{proof}

\begin{remark}[Cohomological ordinary line]
Dualizing the covariant weight-zero quotient gives a weight-zero
subrepresentation of the cohomological factor. A finite-order
descent twist preserves its Hodge--Tate weight.
\end{remark}

\begin{corollary}[Deep-cusp ordinary locus]\label{cor:deep-DO}
Under either \eqref{eq:intro-deep-cusp} or \eqref{eq:ternary-cusp},
$B_{N,\xi}$ has potentially totally toric reduction at the unique
place above $p$ and $\DO_{N,m}(\xi)$ holds for every $m$ prime to $p$.
\end{corollary}

\begin{proof}
Theorem~\ref{thm:deep-toric} gives potential total toricity for
$p\ge5$, and Theorem~\ref{thm:ternary-toric} gives it for
$p=3$, $a\ge2$. Apply Proposition~\ref{prop:DO} in both cases.
\end{proof}

\section{Hilbert modularity and Hecke traces}\label{sec:modularity}

\subsection{Skinner--Wiles and its hypotheses}\label{sec:sw}

Lemma~\ref{lem:B-irreducible} gives absolute irreducibility of
$V^B_{N,m,\xi}$ at every nonsingular specialization. The lifting
theorem is Skinner--Wiles Theorem~A
\cite[Theorem~A, \S4.5, pp.~74--75]{SkinnerWiles}. In condition~(iv),
the character is that of the lower-right quotient, as in the
formulation of \cite[Theorem~2.3]{AnniSiksek}.

\begin{theorem}\label{thm:SWquoted}
Let $F/\Q$ be real abelian, let $p$ be odd, and let $E/\Q_p$ be a finite extension.  Let
\[
\rho:G_F\longrightarrow\GL_2(E)
\]
be continuous, absolutely irreducible, and unramified away from
finitely many places, with reducible residual semisimplification
$\bar\rho^{\ssr}=\bar\chi_1\oplus\bar\chi_2$. Suppose the following
conditions hold.
\begin{enumerate}[label=\textup{(\roman*)}]
\item The field cut out by $\bar\chi_1\bar\chi_2^{-1}$ is abelian over $\Q$.
\item $(\bar\chi_1\bar\chi_2^{-1})(c)=-1$ for every complex conjugation $c$.
\item $\bar\chi_1\bar\chi_2^{-1}$ is nontrivial on every decomposition group above $p$.
\item There is a single ordering $(\bar\chi_1,\bar\chi_2)$ of the
residual characters for which, at every $w\mid p$,
\[
\rho|_{D_w}\sim
\begin{pmatrix}
\phi_1^{(w)}\widetilde{\bar\chi}_1&*\\
0&\phi_2^{(w)}\widetilde{\bar\chi}_2
\end{pmatrix},
\]
where $\phi_2^{(w)}$ factors through a pro-$p$ extension and
$\phi_2^{(w)}|_{I_w}$ has finite order.
\item $\det\rho=\psi\eps_p^{k-1}$ with $\psi$ of finite order and
$k$ an integer at least $2$.
\end{enumerate}
Then $\rho$ is associated to a Hilbert modular newform.
\end{theorem}

\begin{remark}[Ramification and degree]\label{rem:SW-no-unramified}
Theorem~\ref{thm:SWquoted} allows ramification at $p$ and either
parity of $[F:\Q]$. The local condition on the residual ratio is
nontriviality on each decomposition group above $p$.
\end{remark}

\begin{lemma}\label{lem:local-weightzero}
Let $K/\Q_p$ be finite and let $\chi:G_K\to L^\times$ be a rank-one de Rham character.  If every labelled Hodge--Tate weight of $\chi$ is zero, then $\chi|_{I_K}$ has finite image.
\end{lemma}

\begin{proof}
By \cref{thm:input-rankone-derham}, local reciprocity expresses
$\chi$ on an open subgroup of $\mathcal O_K^\times$ as the
algebraic character determined by its labelled weights, up
to a finite-order character. All the exponents in the
algebraic character are zero. Thus an open subgroup of
$\mathcal O_K^\times$ lies in its kernel. Local reciprocity
identifies the image of the unit group with abelian inertia.
The unit group is compact, so the open kernel has finite
index and $\chi(I_K)$ is finite
\cite[Chapter~III, \S1.1, Proposition~2]{SerreAbelian}.
\end{proof}

\begin{lemma}\label{lem:pro-p-removal}
Let $E/\Q_p$ be finite with ring of integers $\mathcal O_E$ and
maximal ideal $\mathfrak m_E$. Let $D$ be a local decomposition
group, and let $\Psi:D\to\mathcal O_E^\times$ be a continuous
character with finite inertia image. Suppose that its residual
character $\overline\Psi:D\to k_E^\times$ is the restriction
of a fixed finite-order global character $\overline\chi$.
After extending $E$ to contain its Teichm\"uller values, put
\[
\phi:=\Psi\,\widetilde{\overline\chi}^{\,-1}.
\]
Then $\phi(D)\subseteq1+\mathfrak m_E$. The character $\phi$
factors through a pro-$p$ quotient of $D$ and $\phi(I_D)$ is finite.
\end{lemma}
\begin{proof}
The Teichm\"uller lift chooses, for each element of $k_E^\times$,
the unique root of unity of order prime to $p$ with that
reduction. On $D$ it has the same reduction as $\Psi$, so
$\phi$ has image in $1+\mathfrak m_E$. For each $i\ge1$,
the quotient $(1+\mathfrak m_E^i)/(1+\mathfrak m_E^{i+1})$
is the additive group of $\mathfrak m_E^i/\mathfrak m_E^{i+1}$,
by $1+x\mapsto x$. These quotients have $p$-power order,
so $1+\mathfrak m_E$ is pro-$p$. The image of $\phi$ is
closed by compactness and is a pro-$p$ quotient of $D$.
On inertia it is contained in the product of the finite
images of $\Psi$ and $\widetilde{\overline\chi}^{-1}$, so it
is finite.
\end{proof}

\begin{lemma}\label{lem:lattice-ordinary-ordering}
Let $G$ be a profinite group, $D\subseteq G$ a closed subgroup,
$E/\Q_p$ a finite extension, and $V$ a two-dimensional $E$-representation
with a $G$-stable $\mathcal O_E$-lattice $\Lambda$.
Suppose $V|_D$ has a $D$-equivariant one-dimensional quotient
$q:V\twoheadrightarrow E(\Psi)$, and suppose
$(\Lambda/\mathfrak m_E\Lambda)^{\ssr}=\bar\chi_1\oplus\bar\chi_2$
with $\bar\chi_1|_D\ne\bar\chi_2|_D$.
Then, after possibly enlarging $E$, the image $q(\Lambda)$ is a
$D$-stable lattice in $E(\Psi)$, and its reduction gives a
$D$-equivariant quotient of $\Lambda/\mathfrak m_E\Lambda$.
Its character is one of $\bar\chi_1|_D,\bar\chi_2|_D$.
This determines the lower-right residual character from the
characteristic-zero quotient.
\end{lemma}
\begin{proof}
The image $\Lambda^-=q(\Lambda)$ is finitely generated because
$\Lambda$ is finitely generated, and torsion-free because it
lies in the $E$-line $E(\Psi)$. It spans that line because
$\Lambda$ spans $V$ and $q$ is surjective. Thus $\Lambda^-$
is free of rank one. A lift of a generator of $\Lambda^-$
splits $0\to\Lambda^+\to\Lambda\to\Lambda^-\to0$ as
$\mathcal O_E$-modules, where $\Lambda^+=\ker(q|_\Lambda)$.
The sequence therefore remains exact after reduction:
\[
\begin{array}{ccccccccc}
0&\longrightarrow&\Lambda^+&\longrightarrow&\Lambda
 &\longrightarrow&\Lambda^-&\longrightarrow&0\\
&&&&\big\downarrow&&\big\downarrow&&\\[-3pt]
&&&&\Lambda/\mathfrak m_E\Lambda&\twoheadrightarrow&
\Lambda^-/\mathfrak m_E\Lambda^-&\longrightarrow&0.
\end{array}
\]
Since $\Lambda$ is $D$-stable and $q$ is equivariant, the
bottom arrow is $D$-equivariant. Restricting a composition
series of $\Lambda/\mathfrak m_E\Lambda$ to $D$ gives
successive quotients $\bar\chi_1|_D$ and $\bar\chi_2|_D$.
The bottom quotient must be one of these characters.
Their distinctness determines the ordering in which the
specified quotient is the lower-right character.
\end{proof}

\begin{proposition}\label{prop:SWcheck}
Assume $\DO_{N,m}(\xi)$.  Then $V^B_{N,m,\xi}$ satisfies Theorem~\ref{thm:SWquoted} with $F=K_N$ and $k=2$.
\end{proposition}

\begin{proof}
The base $K_N$ is the fixed field of complex conjugation in
the abelian extension $\Q(\zeta_N)/\Q$, so it is real abelian.
The representation $V^B_{N,m,\xi}$ is a labelled factor of
the continuous action on $V_p(B_{N,\xi})$. An abelian variety
over a number field has good reduction away from finitely
many primes, and smooth proper base change shows that its Tate
module is unramified at those good primes away from $p$
\cite[Theorem~20.2]{MilneEtale}. Absolute irreducibility
is Lemma~\ref{lem:B-irreducible}.

By Proposition~\ref{prop:direct-residual},
\[
(\overline V^B_{N,m,\xi})^{\ssr}\simeq \mathbf1\oplus\overline\eps_p.
\]
Since $\bar\delta_N^2=1$, either ordering gives residual
ratio $\bar\delta_N$. Lemma~\ref{lem:ratio-field} identifies
the fixed field of its kernel as $F_N$, abelian over $\Q$,
which is condition~(i). Every complex conjugation acts
nontrivially on $F_N/K_N$, so the ratio takes the value $-1$,
as required in condition~(ii). The local degree of
$F_N/K_N$ at $p$ is two by the same lemma. Thus the ratio
has order two on the unique decomposition group above $p$,
verifying condition~(iii).

By $\DO_{N,m}(\xi)$ the original $D_v$-representation
$V^B_{N,m,\xi}$ has a rank-one quotient with all labelled
Hodge--Tate weights zero. Take a finite extension $E/\Q_p$
over which the labelled representation and this quotient are
defined. Choose a $G_{K_N}$-stable $\mathcal O_E$-lattice
$\Lambda\subset V^B_{N,m,\xi}$, with $\mathcal O_E$ the valuation
ring of $E$. By Lemma~\ref{lem:lattice-ordinary-ordering} the
image of $\Lambda$ in the quotient gives a residual quotient.
The Jordan--H\"older characters $\mathbf1$ and $\overline\eps_p$
are distinct on $D_v$, so this determines the lower-right
character $\bar\chi_2|_{D_v}$. Since $v$ is the only place above
$p$, this order suffices for condition~(iv). Thus
\[
V^B_{N,m,\xi}|_{D_v}\sim
\begin{pmatrix}\Psi_1&*\\0&\Psi_2\end{pmatrix},
\qquad
\HT_\tau(\Psi_2)=0,
\qquad
\overline{\Psi}_2=\bar\chi_2|_{D_v}.
\]
The quotient of Definition~\ref{def:DO} is de Rham because
the category of de Rham representations is closed under
quotients \cite[Theorem~5.2.1(2)]{BrinonConrad}.
Its inertia image is finite by Lemma~\ref{lem:local-weightzero}.
The same lattice
$\Lambda$ gives the global residual semisimplification and the
local quotient $\bar\chi_2|_{D_v}$. Apply
Lemma~\ref{lem:pro-p-removal} with $D=D_v$ and $\bar\chi=\bar\chi_2$
to see that
\[
\phi_2=\Psi_2\widetilde{\bar\chi}_2^{-1}
\]
has finite inertia image and, by reduction modulo $\mathfrak m_E$,
factors through a pro-$p$ quotient. In the upper-left
entry take $\phi_1=\Psi_1/\widetilde{\bar\chi}_1$.
The matrix therefore has the precise form in condition~(iv).

Finally Lemma~\ref{lem:B-det} gives the exact determinant
\[
\det V^B_{N,m,\xi}=\eps_p,
\]
so condition~(v) holds with $\psi=1$ and $k=2$.
\end{proof}

\begin{corollary}[Automorphy under ordinarity]\label{cor:V-auto}
If $\DO_{N,m}(\xi)$ holds, then $V^B_{N,m,\xi}$ is attached, in the covariant normalization, to a parallel-weight-two cuspidal Hilbert eigenform over $K_N$.
\end{corollary}

\begin{proof}
Proposition~\ref{prop:SWcheck} and Theorem~\ref{thm:SWquoted} give
a Hilbert modular newform attached to $V^B_{N,m,\xi}$. At every
labelled embedding $\tau$, the weights of this summand lie in
$\{0,-1\}$ by the Hodge--Tate decomposition of the full Tate
module. Their sum is $-1$ because $\det V^B_{N,m,\xi}=\eps_p$ by
Lemma~\ref{lem:B-det}. Thus the pair is $\{0,-1\}$ at every
$\tau$. For the attached Hilbert newform, the two labelled
weights differ by $k_\tau-1$, where $k_\tau$ is its weight at the
corresponding real embedding \cite[Theorem~1, p.~242]{Skinner2009}.
Here that difference is $0-(-1)=1$, so $k_\tau=2$ at
every embedding.
\end{proof}

\subsection{Automorphy of the compatible system}\label{sec:promotion}

Assume $\DO_{N,m}(\xi)$ and let $\Pi^B_{N,m,\xi}$ be the
parallel-weight-two cuspidal Hilbert automorphic representation
given by Corollary~\ref{cor:V-auto} for the covariant quotient
factor. For a chosen descent, take $e$ from
Proposition~\ref{prop:B-GPRV}. Let $\eta_N$ be the quadratic
Hecke character corresponding to $\delta_N$ under
Theorem~\ref{thm:input-cft}, and put
\begin{equation}\label{eq:automorphic-quadratic-twist}
\Pi_{N,m,\xi}:=\Pi^B_{N,m,\xi}\otimes\eta_N^e.
\end{equation}
The twist multiplies cusp forms by $\eta_N^e\circ\det$ and
preserves cuspidality because this character is trivial on
unipotent subgroups. At a real place it is also trivial on
the rotation group, so the weight remains two.
Take $E$ to be the compositum of the images of $K_N$, the
coefficient field of the descent, and the two Hecke fields
under their chosen embeddings into $\overline\Q_p$.
Let $\lambda_0\mid p$ be the place induced by this
embedding, with the label selected in the lifting isomorphism
and Proposition~\ref{prop:B-GPRV}.
After extending scalars, the lifting isomorphism and its dual are
\[
r^{\art}_{\Pi^B_{N,m,\xi},\lambda_0}\simeq V^B_{N,m,\xi,\lambda_0},
\qquad
r^{\coh}_{\Pi^B_{N,m,\xi},\lambda_0}\simeq W^B_{N,m,\xi,\lambda_0}.
\]
Theorem~\ref{thm:input-hilbert-galois} gives the twist of
the cohomological representation by $\delta_N^e$, because
the chosen reciprocal character of $\eta_N$ is $\delta_N$.
Thus
\[
r^{\coh}_{\Pi_{N,m,\xi},\lambda_0}
\simeq\delta_N^e\otimes W^B_{N,m,\xi,\lambda_0}
\simeq\rho^{\effK}_{N,m,\xi,\lambda_0}.
\]
\begin{lemma}\label{lem:promotion}
Let $\{\rho_\lambda\}$ be a semisimple compatible system and suppose that, for one coefficient prime $\lambda_0$,
\[
\rho_{\lambda_0}\simeq r^{\coh}_{\Pi,\lambda_0}
\]
for a Hilbert cuspidal automorphic representation $\Pi$.  If the Frobenius polynomials of both systems are defined over the same algebraic coefficient field, then
\[
\rho_\lambda\simeq r^{\coh}_{\Pi,\lambda}
\]
for every coefficient prime $\lambda$.
\end{lemma}

\begin{proof}
Fix $\lambda$. Omit the finite exceptional sets of the two
systems and primes of residue characteristic equal to those
of $\lambda$ or $\lambda_0$. For a remaining prime $\mathfrak q$,
let $P_{\mathfrak q},P'_{\mathfrak q}\in E[X]$ be the
Frobenius polynomials of the two systems. The isomorphism at
$\lambda_0$ identifies their images in $E_{\lambda_0}[X]$.
The embedding $E\hookrightarrow E_{\lambda_0}$ is injective,
so $P_{\mathfrak q}=P'_{\mathfrak q}$ in $E[X]$ and hence
their images in $E_\lambda[X]$ also agree. The remaining
Frobenius classes are Chebotarev dense. Both representations
are semisimple, so Theorem~\ref{thm:input-CBN} gives the
isomorphism at $\lambda$.
\end{proof}

\begin{proposition}\label{prop:full-auto}
Assume $\DO_{N,m}(\xi)$.  For every chosen compatible-system $K_N$-descent of the effective system there exists a parallel-weight-two cuspidal Hilbert automorphic representation $\Pi_{N,m,\xi}$ over $K_N$ such that
\[
\rho^{\effK}_{N,m,\xi,\lambda}\simeq r^{\coh}_{\Pi_{N,m,\xi},\lambda}
\]
for every coefficient prime $\lambda$ of the common field $E$.
The descent classes are represented by the quotient system and its
quadratic twist, as in Remark~\ref{rem:descent-choice}.
\end{proposition}

\begin{proof}
For the exponent of the chosen descent, take $\Pi_{N,m,\xi}$ as
in \eqref{eq:automorphic-quadratic-twist}. The preceding comparison
gives the isomorphism at $\lambda_0\mid p$ over the common
coefficient field. Lemma~\ref{lem:promotion} gives the assertion
at all coefficient primes.
\end{proof}

\subsection{Proof of the main theorem}\label{sec:trace}

\begin{proof}[Proof of \cref{thm:intro-finitefield}]
Under either depth bound, Corollary~\ref{cor:deep-DO} gives
$\DO_{N,m}(\xi)$. For the chosen descent, take the common coefficient
field $E$ and the representation $\Pi$ from
Proposition~\ref{prop:full-auto} and its construction. This gives
\eqref{eq:intro-autoeq} for every coefficient prime of $E$.

Let $\mathfrak P\nmid p$ be a prime of $F_N$ satisfying
\begin{equation}\label{eq:good-prime}
v_{\mathfrak P}(\xi)=v_{\mathfrak P}(1-\xi)=0.
\end{equation}
At a coefficient prime of residue characteristic different from
that of $\mathfrak P$, the geometric Frobenius trace on the
specialized cohomological motive is the sum in
Theorem~\ref{thm:input-gprv}(G2), with the convention of
Lemma~\ref{lem:GPRV-frob-convention}. By \cref{prop:normalization}
this is McCarthy's value \eqref{eq:finitefield-def}. The
$K_N$-representation of \cref{prop:full-auto} restricts to the
GPRV realization over $F_N$, so its trace at $\mathfrak P$ is
this value.

Let $\mathfrak q$ be the prime of $K_N$ below $\mathfrak P$.
If the residue characteristic were $2$, a rational unit
$\xi$ would reduce to the sole element of $\F_2^\times$, so
$1-\xi$ would reduce to zero. This contradicts
\eqref{eq:good-prime}, hence the residue characteristic is odd.

Put $Q_\xi(Z)=\mathscr D_N(Z)+2-4\xi$ and
$P_\xi(Z)=(Z-2)Q_\xi(Z)$. The product formula for the
discriminant gives
$\operatorname{Disc}(P_\xi)=\operatorname{Disc}(Q_\xi)Q_\xi(2)^2$,
since the resultant with $Z-2$ is $Q_\xi(2)$ up to sign.
In \eqref{eq:general-Dickson-discriminant}, both $N$ and
$s^2-4=16\xi(\xi-1)$ are units at $\mathfrak q$.
The value $Q_\xi(2)=4(1-\xi)$ is also a unit. Thus $P_\xi$
has squarefree reduction. The chart $W^2=P_\xi(Z)$ is
smooth because $2$ is invertible and the two partial
derivatives can vanish together only at a multiple root.
The chart at infinity is
\[
W_\infty^2=Z_\infty^{N+1}P_\xi(1/Z_\infty),
\qquad Z_\infty=1/Z,\quad W_\infty=WZ_\infty^{(N+1)/2}.
\]
At $Z_\infty=0$ its right-hand side is $1$ by monicity,
so $2W_\infty$ is a unit at both points at infinity.
These two charts give a smooth model finite over the
projective line, hence proper. Smooth proper base change
makes the first cohomology, and consequently the labelled
factor $W^B$, unramified at $\mathfrak q$ for coefficient
characteristic different from the residue characteristic
\cite[Theorem~20.2]{MilneEtale}. By
Lemma~\ref{lem:cyclotomic-local-facts}, the character
$\delta_N$ is unramified at $\mathfrak q\nmid p$.
The comparison \eqref{eq:B-GPRV-comparison} now gives
unramifiedness of the chosen descent there.

Use the coefficient prime $\lambda_0\mid p$ of the
Skinner--Wiles argument. As $\mathfrak q\nmid p$,
Theorem~\ref{thm:input-hilbert-galois} applies at $\mathfrak q$.
The isomorphism \eqref{eq:intro-autoeq} identifies
$r^{\coh}_{\Pi,\lambda_0}$ with the descent just proved
unramified. Its Weil--Deligne representation has trivial
inertia and zero monodromy. By local--global compatibility,
the local Langlands parameter of $\Pi_{\mathfrak q}$ has
these same properties, so $\Pi_{\mathfrak q}$ is unramified.
Since $F_N/K_N$ is quadratic and unramified at $\mathfrak q$,
\[
f=f(\mathfrak P/\mathfrak q)\in\{1,2\}.
\]
Twisting a rank-two representation by $\delta_N^e$ multiplies
its determinant by $(\delta_N^e)^2=1$. Lemma~\ref{lem:B-det}
therefore gives determinant $\eps_\ell^{-1}$ on the descended
cohomological realization. Its value at geometric Frobenius
is $\Nm\mathfrak q$, so the constant term
$\delta_{\mathfrak q}(\Pi_{N,m,\xi})$ of the Hecke polynomial
has this value.
For any coefficient prime $\lambda\mid\ell$ away from the
residue characteristic of $\mathfrak q$, the unramified
Hecke polynomial is
\[
\det\!\left(X-r^{\coh}_{\Pi_{N,m,\xi},\lambda}(\Frob_{\mathfrak q}^{\geom})\right)
=(X-\alpha_{\mathfrak q})(X-\beta_{\mathfrak q})
=X^2-a_{\mathfrak q}(\Pi_{N,m,\xi})X+\Nm\mathfrak q.
\]
The roots $\alpha_{\mathfrak q},\beta_{\mathfrak q}$ are those
of geometric Frobenius in the GPRV cohomological convention.
On the residue field, arithmetic Frobenius at $\mathfrak P$
raises elements to $(\Nm\mathfrak q)^f$, so it is the $f$th
power of arithmetic Frobenius at $\mathfrak q$. Taking
inverses and acting on an unramified representation gives
\[
\Frob_{\mathfrak P}^{\geom}\sim(\Frob_{\mathfrak q}^{\geom})^{f}
\quad\text{on unramified representations}.
\]
Over an algebraic closure of the coefficient field the
Frobenius matrix can be put in upper triangular form with
diagonal entries $\alpha_{\mathfrak q},\beta_{\mathfrak q}$.
Its $f$th power has diagonal entries
$\alpha_{\mathfrak q}^f,\beta_{\mathfrak q}^f$. Taking the
trace after restriction gives
$\mathcal F_{\mathfrak P}(HD_{N,m};\xi)
=\alpha_{\mathfrak q}^{f}+\beta_{\mathfrak q}^{f}$.
For $f=1$ the sum is $a_{\mathfrak q}(\Pi)$. For $f=2$ it
is $(\alpha_{\mathfrak q}+\beta_{\mathfrak q})^2
-2\alpha_{\mathfrak q}\beta_{\mathfrak q}$, which equals
$a_{\mathfrak q}(\Pi)^2-2\Nm\mathfrak q$ by the Hecke
polynomial. These are the two cases of \eqref{eq:intro-trace}.
\end{proof}

\section{Examples and boundary behavior}\label{sec:examples}

\subsection{A Hecke trace in relative residue degree two}\label{sec:example-inert}
Take $N=9$, $m=1$, and $\xi=729=3^6$. As
$v_3(\xi)=6=2\cdot2+2$, condition \eqref{eq:ternary-cusp}
holds. The specialization $1-3^6$ satisfies it at the other cusp.
Since $17\equiv-1\bmod9$,
the prime $17$ splits completely in $K_9$, and its primes there
are inert in $F_9/K_9$. The reduction $t=15$ is distinct from
$0$ and $1$. The element $3$ is a nonsquare in $\F_{17}$,
since $3^8=-1$ in that field. Thus
$k=\F_{17}[u]/(u^2-3)$ has $17^2$ elements. In the basis
$1,u$, multiplication is
\[
(a+bu)(c+du)=(ac+3bd)+(ad+bc)u,
\]
with coefficients reduced modulo $17$. For $g=1+2u$ this
gives $g^{144}=-1$ and $g^{96}=8+2u$. Since $288=2^5 3^2$
and neither power is $1$, the order of $g$ is $288$.
Choose the prime $\mathfrak P$ of $F_9$ at which $\zeta_9$
reduces to $g^{32}$, so $A_{\mathfrak P,1}(g^j)=\zeta_9^j$
by the definition using $(17^2-1)/9=32$.
For the count, enumerate $g^0,\ldots,g^{287}$ using the
multiplication above. The inverse of a nonzero element $d$
is $d^{287}$. For each $x=a+bu$ other than $0,1,t^{-1}$,
compute $x(1-tx)(1-x)^{287}$ and find its exponent of $g$.
The multiplicities of its exponent modulo $9$, equivalently of
$A_{\mathfrak P,1}(R_t(x))=\zeta_9^j$, in order from
$j=0$ to $j=8$, are
\[
(40,36,31,36,20,20,36,31,36).
\]
The entries sum to $286=17^2-3$. Let
$w=\zeta_9+\zeta_9^{-1}$, so $w^3-3w=-1$ because
$\zeta_9^3$ is a primitive cube root of unity.
Pairing the exponents $j$ and $9-j$, the character sum
with the sign in \eqref{eq:integral-Euler-trace} is
\[
-40-36w-31(w^2-2)-36(w^3-3w)-20(w^4-4w^2+2).
\]
Substituting $w^3=3w-1$ and $w^4=3w^2-w$ gives
\[
\mathcal F_{\mathfrak P}(HD_{9,1};729)=18-16w-11w^2.
\]

The map $U\mapsto U^3$ between the Euler curves descends
to the Dickson quotients and identifies the cohomology of
$\mathcal D^-_{3,729}$ with the old part of
$H^1(\mathcal D^-_{9,729})$, by the old-space description
following Definition~\ref{def:B}. For $n=3,9$, evaluate
$P_n(z)=(z-2)(\mathscr D_n(z)+2-4\cdot15)$ at each element of
the indicated field, using the Dickson recurrence. For a fixed
$z$, there is one possible value of $W$ when
$P_n(z)=0$, two when it is a nonzero square, and zero
otherwise. The count of zeros is one for each polynomial
in each field. For $n=9,3$ the respective counts of nonzero
squares are $12,6$ over $\F_{17}$ and $162,156$ over $k$.
Adding two points at infinity, since both branch polynomials
are monic of even degree, gives the totals in Table~\ref{tab:inert-counts}.

\begin{table}[!htbp]
\centering
\caption{Point counts on the Dickson quotient curves at $\xi=729$.}
\label{tab:inert-counts}
\begin{tabular}{lrr}
\toprule
 &$\F_{17}$ &$\F_{17^2}$\\
\midrule
$\#\mathcal D^-_{9,729}$ & 27 & 327\\
$\#\mathcal D^-_{3,729}$ & 15 & 315\\
\bottomrule
\end{tabular}
\end{table}

The trace on first cohomology is the field size plus one
minus the point count \cite[\S27]{MilneEtale}. Removing the
old trace therefore gives $15-27=-12$ over $\F_{17}$ and
$315-327=-12$ over $\F_{17^2}$ for the primitive trace.
Let $\mathfrak q$ be the prime of $K_9$ below $\mathfrak P$,
and let $b$ be its labelled trace on the quotient realization.
The RM projectors in the proof of Proposition~\ref{prop:B-GPRV}
have coefficients in $K_9$ and are conjugate over $\Q$, so
$b\in K_9$ and the three labels give its three conjugates.
At $\mathfrak P$ the Frobenius operator is the square of
that at $\mathfrak q$, whose determinant is $17$ by
Lemma~\ref{lem:B-det}. Thus
$b^2-34=18-16w-11w^2$. Squaring $-8+3w+2w^2$ and reducing
with $w^3=3w-1$ gives $52-16w-11w^2$, so the only two
possibilities are $\pm(-8+3w+2w^2)$. The polynomial
$X^3-3X+1$ gives $\Tr_{K_9/\Q}(w)=0$ and
$\Tr_{K_9/\Q}(w^2)=6$. Therefore
$\Tr_{K_9/\Q}(-8+3w+2w^2)=-24+12=-12$, the primitive trace
over $\F_{17}$. This selects $b=-8+3w+2w^2$.
The quadratic twist has trace $-b$ at
$\mathfrak q$. At $\mathfrak P$ both traces give $b^2-34$, as in
Theorem~\ref{thm:intro-finitefield}.

\subsection{\texorpdfstring{Two depths at $N=25$}{Two depths at N=25}}\label{sec:N25-depths}
For $\xi=5^5$ one has $v_5(\xi)=5=2\cdot2+1$.
The conclusions of \cref{thm:deep-toric,cor:deep-DO} hold, and
\cref{thm:intro-finitefield} applies to every primitive label $m$.

Write $t_{\mathrm D}=1-\xi$ for the parameter in Darmon's
$X+2$ convention. Substituting $Z=-X$ in \eqref{eq:Dickson-curve}
and using $\mathscr D_N(-X)=-\mathscr D_N(X)$ for odd $N$ gives
\[
  W^2=(X+2)\bigl(\mathscr D_N(X)+2-4t_{\mathrm D}\bigr).
\]
At prime denominator $r$, Darmon's polynomial is
$Xg_r(X^2-2)$, where $g_r$ is the minimal
polynomial of $-(\zeta_r+\zeta_r^{-1})$
\cite[\S3, Example~3]{DarmonFibres}. Indeed, for $X=U+U^{-1}$,
\[
  g_r(X^2-2)
  =U^{1-r}\prod_{j=1}^{r-1}(U^2+\zeta_r^j)
  =U^{1-r}\frac{U^{2r}+1}{U^2+1}.
\]
Multiplication by $X$ gives $U^r+U^{-r}=\mathscr D_r(X)$.
At $N=25$ the curve has genus $12$ and its primitive Jacobian factor
$B_{25,\xi}$ has dimension $10$. For each $m$ prime to $5$, the
corresponding eigenspace in its first cohomology realizes the effective
system over $F_{25}=\Q(\zeta_{25})$
(Definition~\ref{def:B} and Proposition~\ref{prop:B-GPRV}).

In his closing remark, Darmon lists the specializations for which
$n$ divides the numerator of $t_{\mathrm D}-1$ in lowest terms
as ordinary at the odd primes dividing $n$
\cite[\S5, p.~1085]{DarmonFibres}. Here $n$, the least common multiple
of the three semisimple monodromy orders, is $25$. At $\xi=5^4$
we have $t_{\mathrm D}=-624$ and $t_{\mathrm D}-1=-625$, so the
divisibility holds. The calculation in Appendix~\ref{app:N25} gives
potential toric rank $2$ for the full Jacobian. The primitive factor
$B_{25,5^4}$ acquires good supersingular reduction with all Newton
slopes equal to $1/2$. Thus Darmon's divisibility condition holds in
this example, while for every $m$ prime to $5$ the labelled Tate
representation has no ordinary quotient as in Definition~\ref{def:DO}.
The calculation leaves open the Hilbert modularity of this fibre.

\subsection{Further questions}\label{sec:conclusion}
It remains to determine the full ordinary locus, including
specializations with potentially good reduction. Let $\mathfrak P$
be a good prime of $F_N$ above $\mathfrak q$ in $K_N$. At a split
prime, \eqref{eq:intro-trace} gives $a_{\mathfrak q}(\Pi)$.
At an inert prime it determines only the square
$a_{\mathfrak q}(\Pi)^2=\mathcal F_{\mathfrak P}(HD_{N,m};\xi)
+2\Nm\mathfrak q$. The quadratic twist of the descent replaces
$a_{\mathfrak q}(\Pi)$ by $-a_{\mathfrak q}(\Pi)$ there. Determining the conductors
would specify the levels of these forms.

\appendix

\section{Sources for the main arguments}\label{app:final-dependencies}
The labelled comparison over $G_{F_N}$ is given in
\cref{lem:labelled-graph} and descent to $G_{K_N}$ in
\cref{prop:B-GPRV}. For descent and the trace formula see
\cite[Theorems~8.15 and~9.2]{GPRV}. The local arguments use the
cluster criterion \cite[Theorem~1.9(7)--(8)]{DDMM} and Raynaud
uniformization \cite{SGA7I,BoschLutkebohmert}. The lifting theorem is
\cite[Theorem~A, \S4.5]{SkinnerWiles}.

\begin{center}
\small
\begin{tabular}{>{\raggedright\arraybackslash}p{0.33\linewidth}
                >{\raggedright\arraybackslash}p{0.56\linewidth}}
\toprule
Result & Proof and sources\\
\midrule
Hypergeometric system and quotient factor agree over $F_N$ &
Lemma~\ref{lem:labelled-graph}, the Fourier calculation in
Lemma~\ref{lem:Euler-trace-direct}, and Lemma~\ref{lem:odd-N-correction}.
Proposition~\ref{prop:B-GPRV} uses (G2) and Faltings's
semisimplicity theorem \cite{Faltings}.\\
Global residual semisimplification over $K_N$ &
Proposition~\ref{prop:direct-residual}, using invariants under
$G_{F_N}$ and the determinant given by the polarization.\\
Deep-cusp potential total toricity &
Theorems~\ref{thm:deep-toric} and \ref{thm:ternary-toric} in
Section~\ref{sec:deep-cusp}, using Theorem~\ref{thm:input-ddmm}(D2).\\
Original $D_v$-stable weight-zero quotient &
Raynaud uniformization Theorem~\ref{thm:input-raynaud} and
Lemmas~\ref{lem:Raynaud-descent}, \ref{lem:Y-rankone},
\ref{lem:Y-HT0}\\
Residual ordering and the pro-$p$ local character &
Lemmas~\ref{lem:lattice-ordinary-ordering},
\ref{lem:local-weightzero}, and \ref{lem:pro-p-removal}, applied in
Proposition~\ref{prop:SWcheck}.\\
Automorphy of the compatible system &
Skinner--Wiles Theorem~\ref{thm:SWquoted},
Corollary~\ref{cor:V-auto}, and Lemma~\ref{lem:promotion}\\
Hecke trace of the finite hypergeometric sum &
GPRV input (G2), Lemma~\ref{lem:GPRV-frob-convention},
Proposition~\ref{prop:full-auto}, and the residue-degree
calculation of Section~\ref{sec:trace}\\
\bottomrule
\end{tabular}
\end{center}

\paragraph{Normalization and source version.}
For the normalized Euler model
\(U^N=x(1-\xi x)/(1-x)\), the involution and the character
projection with label $m$ are given in
\cref{prop:Dickson-quotient,lem:Euler-trace-direct}.
References to GPRV use
\emph{On rank $2$ hypergeometric motives}, arXiv:2603.17978v1
(18 March 2026) \cite{GPRV}. Proposition~\ref{prop:B-GPRV} gives
the comparison over $F_N$ and determines the quadratic ambiguity
in descent. The termwise comparison of McCarthy's normalization
\cite[Definition~1.4]{McCarthyFF} with the GPRV sum is in
\cref{prop:normalization}.

\subsection{Auxiliary results}\label{app:classical-tools}

\subsubsection{\texorpdfstring{Elementary $p$-adic and representation-theoretic tools}{Elementary p-adic and representation-theoretic tools}}

\begin{theorem}\label{thm:input-hensel}
Over a complete discretely valued field, each simple root
of the reduction of a polynomial with integral coefficients
lifts uniquely to an integral root \cite[Chapter~II, Proposition~7]{SerreLocalFields}.
\end{theorem}

\begin{theorem}\label{thm:input-newton}
A segment of slope $-s$ and horizontal length $h$ in the
lower Newton polygon gives $h$ roots of valuation $s$ in an
algebraic closure, counted with multiplicity \cite[Chapter~VI, \S3]{CasselsLocalFields}.
\end{theorem}

\begin{theorem}\label{thm:input-CBN}
Let two continuous semisimple representations of the absolute
Galois group of a number field have the same coefficient field,
either $\ell$-adic or finite. Suppose they are unramified outside
finitely many primes. They are isomorphic if their Frobenius
characteristic polynomials agree on a Chebotarev-dense set
\cite{Chebotarev,BrauerNesbitt}. In characteristic zero traces
suffice. In residual dimension two, trace and determinant give
the full polynomial $X^2-\Tr(\bar\rho(g))X+\det(\bar\rho(g))$.
\end{theorem}

Continuity of the characteristic-polynomial coefficients
extends equality on dense Frobenius classes to equality on
all group elements. Brauer--Nesbitt then identifies the
semisimplifications. In characteristic zero the traces of
all powers recover the characteristic polynomial by the
Newton identities, which explains why equality of traces
alone suffices there.

\goodbreak
\begin{lemma}\label{lem:input-index-two}
Let $H\triangleleft G$ be normal of index two, with quotient character $\delta:G\to\{\pm1\}$.  Let $E$ be a characteristic-zero field and let $\rho_1,\rho_2$ be absolutely irreducible two-dimensional $E$-representations of $G$ such that $\rho_1|_H\simeq\rho_2|_H$.  After extending scalars to an algebraic closure of $E$, there are at most two isomorphism classes of such extensions, represented by
\[
\rho_1\qquad\text{and}\qquad \rho_1\otimes\delta.
\]
These two representatives may be isomorphic.

If the common restriction is irreducible, then $\rho_2\simeq\rho_1$
or $\rho_1\otimes\delta$. A reducible common restriction is the sum
of two conjugate characters. The extension is then induced from
either one and $\rho_1\otimes\delta\simeq\rho_1$.
\end{lemma}

\begin{proof}
Extend scalars to an algebraic closure of $E$ and take
$g\in G\setminus H$. Suppose a representation irreducible
over $G$ has an $H$-stable line $L$. Then $gL$ is $H$-stable
by normality. If $gL=L$, the line is $G$-stable, a
contradiction. Thus $L$ and $gL$ span the representation,
with characters $\chi$ and $\chi^g$. If those characters
coincided, $H$ would act by scalars, so an eigenline for
$g$ would be $G$-stable. The characters are therefore
distinct. In particular every restriction under
consideration is semisimple.

If the common restriction is irreducible,
$\Hom_H(\rho_1,\rho_2)$ is a one-dimensional space by Schur's
lemma. The action $f\mapsto \rho_2(g)f\rho_1(g)^{-1}$ on it
factors through $G/H$, and hence has character $1$ or
$\delta$. For a nonzero $f$ this says
$\rho_2(g)f=\delta(g)^e f\rho_1(g)$ for $e=0$ or $1$,
so $f$ intertwines $\rho_1\otimes\delta^e$ with $\rho_2$.
If the common restriction is reducible, the map from
$\operatorname{Ind}_H^G\chi$ that sends the two coset
generators to a vector on $L$ and its translate on $gL$
is an isomorphism. This identifies both extensions with
the same induced representation. Twisting it by $\delta$
replaces the inducing character by
$\chi\cdot\delta|_H=\chi$, giving the claimed self-twist.
\end{proof}

For Poincar\'e complete reducibility see \cite[\S19]{MumfordAbelian}.
The assertions about toric rank follow from the nonarchimedean
uniformization of Bosch--L\"utkebohmert
\cite[\S1]{BoschLutkebohmert}.
\begin{theorem}\label{thm:input-poincare-toric}
If $B$ is an abelian subvariety or quotient of an abelian variety $J$ over a field, then after isogeny there is an abelian variety $B'$ with $B\times B'\sim J$.  Over a nonarchimedean local field, toric rank is invariant under isogeny and additive under products.  Therefore an isogeny factor of an abelian variety with totally toric semistable reduction also has totally toric semistable reduction after a finite extension.
\end{theorem}

For the description of abelian $p$-adic characters under local
reciprocity, see
\cite[Chapter~III, \S1.1, Proposition~2, and \S1.2]{SerreAbelian}
and \cite[Chapter~XIII]{SerreLocalFields}.
\begin{theorem}\label{thm:input-rankone-derham}
Let $K/\Q_p$ and $L/\Q_p$ be finite. A rank-one de Rham character
$\chi:G_K\to L^\times$ is locally algebraic under local class field
theory. On an open subgroup of $\mathcal O_K^\times$, its
reciprocity character is the product of the algebraic character
given by the labelled Hodge--Tate weights and a finite-order
character. When all the labelled weights are zero,
$\chi|_{I_K}$ has finite image.
\end{theorem}

The global statement follows from Tate's local criterion
\cite[Chapter~III, \S1.1, Proposition~2, and \S1.2, p.~III-7]{SerreAbelian},
Dirichlet's unit theorem, and finiteness of the ray class groups.

\goodbreak
\begin{theorem}\label{thm:input-rankone-global}
Let $F$ be totally real and let $\chi:G_F\to L^\times$ be a continuous rank-one $\ell$-adic representation which is finitely ramified and de Rham at the places over $\ell$.  After a finite extension of $L$, $\chi$ is the $\ell$-adic realization of an algebraic Hecke character.  Consequently, over a totally real field,
\[
\chi=\nu\,\eps_\ell^{n}
\]
for a finite-order character $\nu$ and an integer $n$. At an
unramified prime the complex absolute value of the Frobenius
eigenvalue is thus an integral power of the residue-field norm.
\end{theorem}

\begin{proof}
By Tate's local criterion, at every $v\mid\ell$ the reciprocity
character on an open subgroup of $\mathcal O_{F_v}^{\times}$ is
algebraic, with integral exponents indexed by the embeddings
$F_v\hookrightarrow\overline\Q_\ell$.  At a finite place
$v\nmid\ell$ of residue characteristic $s$, the local units contain
an open pro-$s$ subgroup. Its intersection with the inverse
image of $1+\mathfrak m_L$ is open. The image of that
intersection is both pro-$s$ and pro-$\ell$, so it is
trivial because $s\ne\ell$. It follows that inertia has
finite image away from $\ell$.

Choose a finite-index subgroup of the totally positive global
units whose local components lie in the kernels away from $\ell$
and in the algebraic neighborhoods at $\ell$. Only finitely many
conditions are imposed, since $\chi$ is finitely ramified.
The product of the local reciprocity images of a principal
id\`ele is trivial. The positive archimedean components
contribute trivially, and the specified kernels kill the
components away from $\ell$. Thus global reciprocity gives
\[
\prod_{\tau:F\hookrightarrow\overline\Q_\ell}\tau(u)^{n_\tau}=1
\]
on that subgroup. Choose an embedding into $\mathbf C$ of the
algebraic numbers in this equality. The absolute values of the
embeddings of $u$ are indexed by the real places because $F$ is
totally real. Taking logarithms gives a linear form with
coefficients $n_\tau$ that vanishes on the logarithm vectors
of the units. By Dirichlet's unit theorem these vectors span
the hyperplane with coordinate sum zero, and a finite-index
subgroup spans the same hyperplane \cite[Chapter~I, \S7]{Neukirch}.
Thus the coefficient vector is a multiple of the all-ones
vector and the labelled weights are parallel.

Twist by the integral power of $\eps_\ell$ that makes every
labelled weight zero. The twisted character kills an open
subgroup of local units at each place over $\ell$ by the
local criterion, and at the other ramified places by the
preceding argument. Choose a modulus whose unit congruence
subgroups lie in those kernels, including real places when
needed. Global reciprocity then factors the character
through the finite ray class group for that modulus
\cite[Chapter~III, \S2.2, Propositions~1--2]{SerreAbelian}.
It is therefore finite order. Reversing the twist gives
$\chi=\nu\eps_\ell^n$. The corresponding Hecke character
is algebraic because it is a finite-order character times
an integral power of the norm character. At an unramified
prime $\mathfrak q$, the two factors on geometric Frobenius
have absolute values $1$ and $(\Nm\mathfrak q)^{-n}$,
respectively.
\end{proof}

\section{Supplementary root-separation inequalities}
\label{app:root-separation-summary}
The separation inequalities used at the two cusps are consequences
of the calculations in Section~\ref{sec:deep-cusp}.

\begin{proposition}
\label{prop:terminal-strict-audit}
For $p\ge5$, the bound $v_p(\xi)\ge2a+1$ gives twin depth
$s_j=(v_p(\xi)-2a+e_j)/2$ with $s_j>2/(p-1)$. For $p=3$ and
$a\ge2$, the bound $v_3(\xi)\ge2a+2$ gives $s_j>1$.
The same assertions hold with $\xi$ replaced by $1-\xi$.
\end{proposition}
\begin{proof}
By Lemma~\ref{lem:center-bounds}, $e_j>0$ and
$e_j\le2/(p-1)$. If $p\ge5$ then
\[
  s_j\ge\frac{1+e_j}{2}>
  \frac12\ge\frac{2}{p-1}.
\]
For $p=3$ the separate centre bounds in Section~\ref{sec:ternary}
give $s_j\ge1+e_j/2>1$. The two cusp calculations use the
factorizations $\mathscr D_N(Z)\pm2$ and give the same estimate.
\end{proof}

\section{\texorpdfstring{Boundary calculations at $p=5$, $N=25$}{Boundary calculations at p=5, N=25}}\label{app:N25}

For $N=25$ the two depths considered are four and five.
Theorem~\ref{thm:deep-toric} applies at depth five. At depth
four the quotient Jacobian has potential toric rank $2$,
and its primitive real-multiplication factor has potentially
good supersingular reduction.

First take
\[
p=5,\qquad a=2,\qquad N=25,\qquad \xi=5^5.
\]
The Dickson polynomial defined by $\mathscr D_{25}(U+U^{-1})=U^{25}+U^{-25}$ is
\begin{align*}
\mathscr D_{25}(Z)={}&Z^{25}-25Z^{23}+275Z^{21}-1750Z^{19}+7125Z^{17}-19380Z^{15}\\
&+35700Z^{13}-44200Z^{11}+35750Z^9-17875Z^7+5005Z^5-650Z^3+25Z.
\end{align*}
Put
\[
Q(Z)=\mathscr D_{25}(Z)+2-4\cdot5^5.
\]
For the twelve cyclotomic double centres at the cusp $0$ one has
\[
e_j=2v_5(1-\zeta_{25}^j)=
\begin{cases}
\frac1{10},&5\nmid j,\\[2mm]
\frac12,&j=5,10.
\end{cases}
\]
Indeed, the order of $\zeta_{25}^j$ is $25$ if $5\nmid j$
and $5$ for $j=5,10$. Substitution into
\eqref{eq:root-unity-valuation} gives the two rows.
For $k=5$, formula \eqref{eq:twin-depth} gives
\[
s_j=\frac{k-2a+e_j}{2}=
\begin{cases}
\frac{11}{20},&5\nmid j,\\[2mm]
\frac34,&j=5,10.
\end{cases}
\]
Both values exceed
\[
b_5=\frac2{5-1}=\frac12,
\]
the upper bound for valuations of differences between distinct
centres.

After translating by $Z=-2+h$, the lower Newton polygon of
$Q(-2+h)$ has vertices
\[
(0,5),\qquad(1,4),\qquad(5,2),\qquad(25,0),
\]
with slopes $-1,-\frac12,-\frac1{10}$. Table~\ref{tab:N25-depth-five}
gives the valuations of $h=Z+2$ and their multiplicities.
Since each valuation is positive, every root $Z$ reduces to $-2$
and hence satisfies $v_5(Z)=0$.

\begin{table}[!htbp]
\centering
\caption{Valuations of $Z+2$ at the roots of $Q(Z)$ for $\xi=5^5$.}
\label{tab:N25-depth-five}
\begin{tabular}{cr}
\toprule
$v_5(Z+2)$ & Number of roots\\
\midrule
$1$ & 1\\
$1/2$ & 4\\
$1/10$ & 20\\
\bottomrule
\end{tabular}
\end{table}

These are the simple root, the two twins with $e_j=1/2$, and the
ten twins with $e_j=1/10$.

For the pair $j=5,k=10$, both $j-k$ and $j+k$ are nonzero
multiples of $5$ modulo $25$, giving
$v_5(c_j^--c_k^-)=1/4+1/4=1/2$ by \eqref{eq:center-distance}.
Among nonmultiples of $5$ there are five indices in each of
the two residue classes up to sign, $\{\pm1\}$ and
$\{\pm2\}$ modulo $5$. For indices in the same class up to
sign, exactly one of $j-k,j+k$ is divisible by $5$.
These $2\binom52=20$ pairs have valuation $1/4+1/20=3/10$.
For the remaining $\binom{12}{2}-21=45$ pairs neither
exponent is divisible by $5$, giving valuation $1/10$.
The pairs within twins contribute
\[
10\cdot\frac{11}{20}+2\cdot\frac34=7,
\]
to the sum of valuations of differences. Pairs in distinct twins
contribute
\[
4\left(45\cdot\frac1{10}+20\cdot\frac3{10}+\frac12\right)=44,
\]
and the distinguished simple root contributes
\[
2\left(10\cdot\frac1{10}+2\cdot\frac12\right)=4.
\]
Because $Q$ is monic, its discriminant is the product of
the squares of all differences between distinct roots.
Therefore
\[
\sum_{i<j}v_5(\alpha_i-\alpha_j)=55,
\qquad
v_5(\operatorname{Disc} Q)=110.
\]
The Sylvester determinant for $\operatorname{Res}(Q,Q')$ gives
\[
\operatorname{Disc} Q=2^{72}5^{110}11^{12}71^{12},
\]
in agreement with the sum at $v_5(\xi)=2a+1=5$.
Indeed \eqref{eq:general-Dickson-discriminant} gives
$25^{25}(16\cdot5^5(5^5-1))^{12}$. Since
$5^5-1=4\cdot11\cdot71$, collecting factors gives the displayed
discriminant.

\subsection*{\texorpdfstring{The depth-four case $v_5(\xi)=2a$}{The depth-four case v5(xi)=2a}}
Take now $\xi=5^4$ and put
\[
Q_4(Z)=\mathscr D_{25}(Z)+2-4\cdot5^4,
\qquad h=Z+2.
\]
The lower Newton polygon of $Q_4(-2+h)$ has vertices
\[
(0,4),\qquad (5,2),\qquad (25,0).
\]
Hence five roots satisfy $v_5(h)=2/5$ and twenty roots satisfy $v_5(h)=1/10$.
Write $\mathscr D_{25}(Z)=\sum_{j=0}^{25}d_j Z^j$ with the
coefficients displayed above, and put $Q_5=Q$. The binomial
theorem gives the coefficients of $Q_k(-2+h)$ as
\[
c_{k,i}=\sum_{j=i}^{25}d_j\binom ji(-2)^{j-i}
       +(2-4\cdot5^k)\,\mathbf 1_{i=0}\qquad(k=4,5).
\]
Dividing each coefficient by successive powers of $5$ gives the
valuations in Table~\ref{tab:N25-coefficients}.

\begin{table}[!htbp]
\centering
\caption{Coefficient valuations of $Q_k(-2+h)$ for $k=4,5$.}
\label{tab:N25-coefficients}
\small
\begin{tabular}{c|rrrrrrrrrrrrr}
\toprule
$i$&0&1&2&3&4&5&6&7&8&9&10&11&12\\
\midrule
$v_5(c_{4,i})$&4&4&4&3&3&2&4&4&3&3&2&4&4\\
$v_5(c_{5,i})$&5&4&4&3&3&2&4&4&3&3&2&4&4\\
\midrule
$i$&13&14&15&16&17&18&19&20&21&22&23&24&25\\
\midrule
$v_5(c_{4,i})$&2&2&1&3&3&2&2&1&3&3&2&2&0\\
$v_5(c_{5,i})$&2&2&1&3&3&2&2&1&3&3&2&2&0\\
\bottomrule
\end{tabular}
\end{table}

The lower hull has vertices $(0,4),(5,2),(25,0)$ for $k=4$
and $(0,5),(1,4),(5,2),(25,0)$ for $k=5$. The file
\texttt{PaperII\_N25\_checks.py} computes the coefficient valuations
and the discriminant.

For the twenty roots of valuation $1/10$, take $\pi$ with
$\pi^{20}=5$ and put $h=\pi^2X$. The term with index $i$
has $\pi$-order $20v_5(c_{4,i})+2i$. The minimum is $50$,
attained at $i=5,15,25$. After division by $\pi^{50}$, their
coefficients reduce to $1,2,1$, respectively. The reduction is
\[
X^5(X^{10}+1)^2=X^5(X^2+1)^{10}
\qquad\text{over }\overline{\mathbf F}_5.
\]
The roots with $v_5(h)=2/5$ reduce to $X=0$, and the
other residue values are $2,3$, each of multiplicity ten.
Thus the cluster of twenty-five roots has children of
sizes $5,10,10$. To read root counts from the further
rescalings below, one can factor the normalized polynomial
over a splitting field. Each nonintegral root $r$ contributes
a factor $1-X/r$ after taking out the scalar $-r$, and this
factor reduces to $1$. Each integral root contributes the
linear factor $X-\bar r$. The remaining overall scalar is
a unit because the polynomial was divided by its content.
Consequently the multiplicities in the reduction count
the integral roots with each residue.

In the branch $X\equiv2$, make the substitutions
\[
X=2+\pi^2 Z_1,\qquad Z_1=3+\pi W,
\]
and after division by the lowest power of $\pi$ the residual equation is
\[
1+2W^{10}=0.
\]
Over $\overline{\mathbf F}_5$ one has $1+2W^{10}=2(W^2-2)^5$.
The two distinct residual values of $W$, each of multiplicity
five, give two children of five roots each. For $X\equiv3$ use
$X=3+\pi^2Z_1$ and $Z_1=3+\pi W$. Here the reduction is
$1+3W^{10}=3(W^2-3)^5$, again with two values of multiplicity five.
In either branch $h=\pi^2 X$ and $X=j+3\pi^2+\pi^3 W$,
where $j=2$ or $3$. A difference of roots in the two
distinct $W$ residue classes has the form $\pi^5(W_1-W_2)$
with $W_1-W_2$ a unit. Its valuation is $5/20=1/4$.
Differences within a residue class have strictly larger
valuation. This gives depth $1/4$ for each ten-root
cluster and identifies its two five-root children.

For the substitutions with $\pi^{20}=5$, Table~\ref{tab:N25-rescalings}
gives the least exponent of $\pi$ in the substituted polynomial
and the reduction after division by that power.

\begin{table}[!htbp]
\centering
\caption{Rescalings of $Q_4(-2+h)$ with $\pi^{20}=5$.}
\label{tab:N25-rescalings}
\small
\begin{tabular}{p{0.43\linewidth}cp{0.28\linewidth}}
\toprule
Substitution for $h=Z+2$ & $\pi$-order & Residual polynomial\\
\midrule
$\pi^2X$ & $50$ & $X^5(X^{10}+1)^2$\\
$\pi^2(2+\pi^2 Z_1)$ & $70$ & $2(Z_1+2)^{10}$\\
$\pi^2(3+\pi^2 Z_1)$ & $70$ & $-2(Z_1+2)^{10}$\\
$2\pi^2+3\pi^4+\pi^5W$ & $80$ & $1+2W^{10}$\\
$3\pi^2+3\pi^4+\pi^5W$ & $80$ & $1+3W^{10}$\\
\bottomrule
\end{tabular}
\end{table}

The reductions are over $\overline{\F}_5$. To compute any
row, expand $\sum_i c_{4,i}h^i$ using the indicated
substitution and replace $\pi^{20}$ by $5$. Collect the
coefficient of each power of the new variable in the basis
$1,\pi,\ldots,\pi^{19}$. A nonzero term $b\pi^r$ in that
basis has order $20v_5(b)+r$, and distinct values of $r$
have distinct orders modulo $20$. Divide by the least
order and retain the corresponding coefficients modulo $5$.
The calculations are carried out in
\texttt{PaperII\_N25\_checks.py}.

It remains to determine the internal structure of the five-root children.  The Dickson polynomials satisfy the composition identity
\[
\mathscr D_{ab}=\mathscr D_a\circ\mathscr D_b,
\]
as is seen by putting $Z=U+U^{-1}$. In particular,
\[
\mathscr D_{25}=\mathscr D_5\circ\mathscr D_5.
\]
The roots of $Q_4$ therefore lie in fibres of five points under
$\mathscr D_5$, over the roots of $\mathscr D_5(Y)+2-4\cdot5^4=0$.
At $Z=-2$, write $h=Z+2$ and put
\[
F(h)=\mathscr D_5(-2+h)+2
=h^5-10h^4+35h^3-50h^2+25h.
\]
On each fibre $F(h)$ is constant. For a root $u$ in the fibre,
the other four are $u+T$ with $T$ a nonzero root of
\[
G_u(T)=\frac{F(u+T)-F(u)}{T}.
\]
For $s=v_5(h)$ the term valuations of $F(h)$ in ascending
powers of $h$ are $2+s,2+2s,1+3s,1+4s,5s$. Substituting
$s=2/5$ or $s=1/10$ shows that $5s$ is the unique
minimum in each case. Thus $v_5(F(h))$ is respectively
$2$ or $1/2$. The outer polynomial
$\mathscr D_5(Y)+2-4\cdot5^4$ in the variable $Y+2$ has
lower Newton polygon vertices $(0,4),(1,2),(5,0)$.
It has one root with $v_5(Y+2)=2$ and four with
$v_5(Y+2)=1/2$. As $Y+2=F(h)$, the five roots of $Q_4$
with $v_5(h)=2/5$ form the fibre over the first outer root.
To compute the differences in a fibre, expand:
\begin{align*}
G_u(T)={}&25-100u+105u^2-40u^3+5u^4\\
 &+(-50+105u-60u^2+10u^3)T\\
 &+(35-40u+10u^2)T^2+(-10+5u)T^3+T^4.
\end{align*}
At both values of $v_5(u)$, the unique terms of least
valuation in the successive coefficients are
$105u^2,\ 105u,\ 35,\ -10,\ 1$. Their valuations give the
two lists below without cancellation.

For $v_5(u)=2/5$, the coefficient valuations of $G_u$,
from constant term to leading term, are
\[
\frac95,\quad\frac75,\quad1,\quad1,\quad0.
\]
The polygon consists of the segment from $(0,9/5)$ to $(4,0)$,
and the four nonzero differences have valuation $9/20$. The
intermediate coefficient points lie strictly above the segment.
After scaling, the reduction in characteristic $5$ is therefore
$c_0+c_4T^4$ with $c_0c_4\ne0$. Its derivative $4c_4T^3$ is
coprime to it. The four distinct residues and the chosen root
give five singleton children.

In each of the four remaining fibres, $v_5(u)=1/10$ and the
corresponding coefficient valuations are
\[
\frac65,\quad\frac{11}{10},\quad1,\quad1,\quad0.
\]
Again the Newton polygon is a single segment, giving pairwise
difference valuation $3/10$. The scaled residual quartic has
the form $c_0+c_4T^4$ with $c_0c_4\ne0$ and is separable
by the same derivative calculation. Roots in different outer
five-root clusters have distance valuation at most $1/4$
by the ramified rescalings. Since $3/10>1/4$, each outer
fibre is contained in one five-root cluster. Both have five
roots, so they coincide. Each outer five-root cluster thus
has five singleton children.

There are five principal clusters of five roots, each with five
odd singleton children. The scaled coordinate $h/\pi^2$ is integral at
all $25$ roots of $Q_4$ and has residues $0,2,3$. Thus the least
valuation of a difference of two distinct roots is $v_5(\pi^2)=1/10$,
the depth of the cluster of all $25$ roots.
Table~\ref{tab:N25-clusters} lists the proper clusters of $Q_4$
in the sense of \cite[Definition~1.1]{DDMM}.

\begin{table}[!htbp]
\centering
\caption{Clusters of $Q_4$ containing at least two roots.}
\label{tab:N25-clusters}
\begin{tabular}{p{0.27\linewidth}p{0.36\linewidth}p{0.25\linewidth}}
\toprule
Cluster type & Immediate children & DDMM role\\
\midrule
All $25$ roots & Clusters of sizes $5,10,10$ & Odd, with one odd child\\
Two ten-root clusters & Two five-root clusters each & Even, non-\"ubereven\\
Five five-root clusters & Five singleton roots each & Five odd children\\
\bottomrule
\end{tabular}
\end{table}

The fixed branch point $Z=2$ has $h=4$, of valuation zero,
so the full cluster $\mathcal R$ has children of sizes
$25$ and $1$. It is therefore not \"ubereven.
The two ten-root clusters have odd children of size five,
so they are even and non-\"ubereven. The $25$-root cluster is odd,
and each five-root cluster has only singleton children. Thus the two
ten-root clusters are the only even non-\"ubereven clusters other
than $\mathcal R$. Theorem~\ref{thm:input-ddmm}(D1) therefore
gives potential toric rank $2$, with no subtraction for
$\mathcal R$. The five odd children of each five-root
cluster also violate the total-toricity test in (D2).
The genus is $12$, so the potential abelian part has
dimension $12-2=10$.

The dimension of the primitive factor is
\[
\dim B_{25,5^4}=\frac{\varphi(25)}2=10,
\]
and Poincar\'e reducibility gives an isogeny
$B_{25,5^4}\times B'\to J$, where $J=\Jac(\mathcal D^-_{25,5^4})$
is the Jacobian of the genus-$12$ quotient and $\dim B'=2$.
After a common finite extension, toric rank is invariant under
isogeny and additive on products, as in Lemma~\ref{lem:toric-factor}.
Hence
\[
t_{\mathrm{pot}}\bigl(B_{25,5^4}\bigr)
\le t_{\mathrm{pot}}(J)=2<10.
\]
Let $T_B$ be the torus in the connected N\'eron special fibre of
$B_{25,5^4}$ after the semistable extension. An endomorphism
extends to the N\'eron model and preserves the torus, since
a homomorphism from that torus to the abelian quotient is
zero. Clearing denominators extends this action to rational
endomorphisms and then to rational cocharacters. Thus real
multiplication induces the unital action
\[
K_{25}\longrightarrow
\End_{\Q}\!\left(X_*(T_B)\otimes_{\Z}\Q\right).
\]
If this space were nonzero, it would be a vector space over the
field $K_{25}$, with rational dimension a positive multiple of
$[K_{25}:\Q]=10$. This contradicts the bound $2$. Hence
\[
t_{\mathrm{pot}}(B_{25,5^4})=0,
\qquad B_{25,5^4}\text{ has potentially good reduction}.
\]
In the semistable extension the connected N\'eron fibre
is an abelian variety of dimension $10$, giving good
reduction \cite[Expos\'e~IX, \S3]{SGA7I}.
The rank equality $t(J)=t(B_{25,5^4})+t(B')$
then gives $t(B')=2=\dim B'$, so $B'$ has totally toric
reduction there.

\paragraph{Ordinarity at depth four}
Work over a common finite extension where the quotient curve is
semistable, $B_{25,5^4}$ has good reduction, and $B'$ has totally
toric reduction. Choose one root $u$
in each five-root cluster and use the rescaled coordinate of the
difference polynomial $G_u$.  In that coordinate, the five
singleton children reduce to $T=0$ and the four distinct roots of
$c_0+c_4T^4$, with $c_0c_4\ne0$.  The component formula of DDMM
\cite[Theorem~1.11]{DDMM} gives a normalized component with equation
$Y^2=cT(c_0+c_4T^4)$ for some $c\ne0$.  Over $\overline{\F}_5$,
choose $b$ with $b^4=-c_0/c_4$ and substitute $T=bX$.
The right-hand side becomes $cc_4b^5(X^5-X)$. Since
$cc_4b^5\ne0$, dividing $Y$ by a square root of that scalar
identifies each of these genus-two components with
\[
C\colon Y^2=X^5-X.
\]
The abelian quotient of the connected N\'eron special fibre of $J$
is the product of the Jacobians of the normalized components
\cite[Section~2.2 and equation~(2.4)]{DDMM}. The five genus-two
components account for its dimension $10$. Choose a reverse
isogeny to $B_{25,5^4}\times B'\to J$ so that the two composites
are multiplication by the same positive integer. Both maps
extend to the N\'eron models. They preserve the tori on the
connected special fibres and induce isogenies on the abelian
quotients, since their composites there are multiplication by
that integer. The abelian quotient of $B'$ is zero. The good
special fibre of $B_{25,5^4}$ is therefore isogenous over
$\overline{\F}_5$ to $\Jac(C)^5$.

Over $\F_5$ the curve $C$ has the five affine points $(x,0)$
and one point at infinity.  For $x\in\F_{25}\setminus\F_5$,
put $d=x^5-x$. Then $d^5=x^{25}-x^5=-d$ and $d\ne0$ because
$x\notin\F_5$. Hence $d^{12}=(d^4)^3=-1$, and $d$ is a
nonsquare in the cyclic group $\F_{25}^\times$ of order $24$.
No additional affine points occur over $\F_{25}$.
Thus $\#C(\F_5)=\#C(\F_{25})=6$. By the trace formula
\cite[\S27]{MilneEtale}, the traces of Frobenius and its
square are $5+1-6=0$ and $25+1-6=20$. The second elementary
symmetric function of the four eigenvalues is
$(0^2-20)/2=-10$. Poincar\'e duality pairs eigenvalues
$\alpha$ and $5/\alpha$ and gives determinant $5^2$,
so the coefficient of $X$ is $-5$ times the first
elementary symmetric function and therefore vanishes.
The Frobenius polynomial is
\[
X^4-10X^2+25=(X^2-5)^2.
\]
Its roots satisfy $\alpha^2=5$, so all have $5$-adic
valuation $1/2$. The polynomial is also the polynomial
on crystalline first cohomology
\cite[Theorem~1]{KatzMessing}. The isogeny with
$\Jac(C)^5$ therefore gives all Newton slopes $1/2$
for the good reduction of $B_{25,5^4}$, which is
supersingularity.

Suppose there were a quotient as in Definition~\ref{def:DO}.
By Lemma~\ref{lem:local-weightzero} the character has finite
inertia image. An open subgroup of the decomposition group
meets inertia inside its kernel, so over the corresponding
finite extension it is unramified. Enlarge the extension to
include the field of good reduction, and call the resulting
field $L$. Write $k_L$ for its residue field and $f=[k_L:\F_5]$.
On $D_{\mathrm{cris}}$, the $f$th power of crystalline Frobenius
$\varphi$ is linear over $L_0=W(k_L)[1/5]$, where $W(k_L)$ is
the ring of Witt vectors of $k_L$. An eigenvalue $\alpha$ of
$\varphi^f$ has slope $v_5(\alpha)/f$, with $v_5(5)=1$.
The unramified quotient is crystalline of slope zero, since its
Frobenius value is a unit. Crystalline comparison
identifies $D_{\mathrm{cris}}$ of first \`etale cohomology with
the crystalline cohomology of the good special fibre
\cite[good-reduction case]{TsujiComparison}. The slopes
on the covariant Tate module, which is dual to this
cohomological representation, are all $-1/2$.
The functor $D_{\mathrm{cris}}$ is exact on crystalline
representations and preserves direct factors and duality
\cite[Theorem~5.2.1(2) and \S9.1]{BrinonConrad}.
Thus a quotient of a labelled crystalline factor has
eigenvalues of $\varphi^f$ among those of that factor. None
has slope zero, which rules out the proposed quotient.
Hence $\DO_{25,m}(5^4)$ fails for every $m$ prime to $5$.

\section{Newton polygons in the ternary examples}\label{app:ternary-NP}
The following Newton polygons give a check on the valuations
in \cref{sec:ternary}, where \cref{thm:ternary-toric} is proved
for all $a\ge2$. Use the Dickson recurrence
\[
\mathscr D_0(Z)=2,\qquad \mathscr D_1(Z)=Z,\qquad
\mathscr D_{j+1}(Z)=Z\mathscr D_j(Z)-\mathscr D_{j-1}(Z).
\]
For $a\ge1$, including $N=3$, put $N=3^a$, $\xi=3^{2a+2}$, and expand
\[
P_a(X)=\mathscr D_{3^a}(X-2)+2-4\cdot3^{2a+2}
       =\sum_{i=0}^{3^a}c_{a,i}X^i\in\Z[X].
\]
For the coefficient calculation set
$d_{j,i}=[X^i]\mathscr D_j(X-2)$. Start with
$\mathscr D_0(X-2)=2$ and $\mathscr D_1(X-2)=X-2$, and
use $d_{j+1,i}=d_{j,i-1}-2d_{j,i}-d_{j-1,i}$, interpreting
out-of-range indices as zero. In the last row add
$2-4\cdot3^{2a+2}$ to the constant term. For example,
$P_1(X)=X^3-6X^2+9X-324$ has coefficient valuations
$4,2,1,0$ in ascending order. The point $(2,1)$ is on the
line from $(1,2)$ to $(3,0)$ and gives no additional
vertex. Applying the same recurrence and taking the
lower convex hull for $a=2,3,4$ gives
\[
\begin{array}{c|c|l}
 a&N&\text{vertices of the lower Newton polygon}\\\hline
 1&3&(0,4),(1,2),(3,0)\\
 2&9&(0,6),(1,4),(3,2),(9,0)\\
 3&27&(0,8),(1,6),(3,4),(9,2),(27,0)\\
 4&81&(0,10),(1,8),(3,6),(9,4),(27,2),(81,0)
\end{array}
\]
At $a=3$ the root valuations are $2,1,1/3,1/9$, with respective
multiplicities $1,2,6,18$. At $a=4$ the slopes are
$-2,-1,-1/3,-1/9,-1/27$, with horizontal lengths
$1,2,6,18,54$, respectively.  The resulting valuations of the
roots of $P_4$ are $2,1,1/3,1/9,1/27$ with those multiplicities.
The polygons give the valuations of roots. The distances within
twins are computed in \cref{prop:ternary-twins}.

\section*{Data and Code Availability}

Appendices~\ref{app:N25} and~\ref{app:ternary-NP}
give the boundary calculations.
The supplementary Python code used to verify the
coefficient valuations, Newton polygons, discriminants,
and ramified reductions in Appendix~\ref{app:N25}
is publicly available at\\
\url{https://github.com/MT200024/Hilbert-Modularity-Python-Verification}.

\enlargethispage{2\baselineskip}
\end{document}